\documentclass[11pt]{article}

\usepackage[margin=1in]{geometry}
\usepackage{amsmath, amssymb, amsthm, mathtools}
\usepackage{mathrsfs}
\usepackage{bbm}
\usepackage{enumitem}
\usepackage{graphicx}
\usepackage{booktabs}
\usepackage{float}
\usepackage{xcolor}

\usepackage{hyperref}
\hypersetup{
    colorlinks=true,
    linkcolor=blue!60!black,
    citecolor=blue!60!black,
    urlcolor=blue!60!black
}

\theoremstyle{plain}
\newtheorem{theorem}{Theorem}[section]
\newtheorem{proposition}[theorem]{Proposition}
\newtheorem{lemma}[theorem]{Lemma}

\theoremstyle{definition}

\newtheorem{assumption}[theorem]{Assumption}

\theoremstyle{remark}
\newtheorem{remark}[theorem]{Remark}

\numberwithin{equation}{section}

\newcommand{\T}{\mathbb{T}}

\newcommand{\dd}{\,\mathrm{d}}
\newcommand{\dx}{\,\mathrm{d}x}
\newcommand{\dy}{\,\mathrm{d}y}
\newcommand{\dt}{\,\mathrm{d}t}
\newcommand{\ds}{\,\mathrm{d}s}
\newcommand{\dxi}{\,\mathrm{d}\xi}

\newcommand{\grad}{\nabla}

\newcommand{\norm}[1]{\left\lVert #1 \right\rVert}
\newcommand{\abs}[1]{\left\lvert #1 \right\rvert}

\newcommand{\esssup}{\operatorname{ess\, sup}}
\newcommand{\Span}{\operatorname{span}}

\title{\vspace{-1cm}
Multi-species nonlocal advection-diffusion systems coupled via spatial memory: regularity, boundedness, and positivity
}

\author{
Yurij Salmaniw and Jonathan R. Potts\\[0.5em]
\small School of Mathematical and Physical Sciences\\
\small University of Sheffield\\
\small Hicks Building, Hounsfield Road\\
\small Sheffield S3 7RH, United Kingdom\\[0.3em]
\small \texttt{y.salmaniw@sheffield.ac.uk}\\
\small \texttt{j.potts@sheffield.ac.uk}
}

\date{}

\begin{document}

\maketitle

\begin{abstract}
We investigate the well-posedness, regularity, positivity, and boundedness of multi-species nonlocal advection-diffusion systems coupled via spatial memory maps, generalising models of biological movement involving memory or stigmergy. We prove the local existence and uniqueness of nonnegative weak and classical solutions on the $d$-dimensional torus, and provide conditions for strict positivity. Global classical solutions exist when the uptake functions of the spatial map(s) are bounded by the corresponding decay functions multiplied by a growth factor of order $\delta<2/d$, including $\delta=2/d$ when the decay functions grow at most linearly. Uniform-in-time boundedness holds when uptake is bounded by a constant multiple of decay. These results apply to models of territoriality, chase-and-run dynamics, and chemotaxis. For a scalar power-law model with constant decay and cosine interaction kernel, we establish a critical exponent $\delta=3$ for nonconstant stationary states in one dimension. Together with numerical observations, this motivates a conjecture that $\delta=1+2/d$ governs global existence and uniform-in-time boundedness in the scalar setting.
\end{abstract}

\noindent\textbf{Keywords:} Nonlocal advection-diffusion, spatial memory, global well-posedness, regularity, critical growth, stationary states.

\smallskip

\noindent\textbf{MSC 2020:} Primary 35K55, 35Q92; Secondary 35B45, 35B60, 35B65.

\section{Introduction}

We are interested in proving the global well-posedness of the following system
\begin{align}\label{eq:main_model_unmodified}
    \begin{cases}
        \partial_t u_i = D_i \Delta u_i + \grad \cdot \left( u_i  \sum_{j=1}^n \grad (W_{ij} * k_j ) \right), & t>0,\,  x \in \mathbb{T}^d , \cr 
        \partial_t k_i = g_i (\mathbf{u}) - h_i(\mathbf{u}) k_i , & t>0,  \,x \in \mathbb{T}^d , \cr
        u_{i}(0,x) = u_{i0}(x) \geq 0, \qquad k_i(0,x) = k_{i0} (x) \geq 0, &\quad x \in \T^d,
    \end{cases}
\end{align}
where $\mathbf{u}(t,x):= (u_1(t,x),\ldots, u_n(t,x))$ describes the evolution of the densities of $n$ populations (or, alternatively, the probability densities of $n$ agents) and $\mathbf{k}(t,x) := (k_1(t,x),\ldots, k_n(t,x))$ are spatial maps that evolve according to the interplay between uptake and decay rates $g_i,\, h_i : \mathbb{R}^n \mapsto \mathbb{R}$, respectively. Here, $D_i>0$ are diffusion coefficients, $W_{ij}(x)$ are interaction kernels describing the nonlocal influence of $k_j$ on species $i$, and $*$ denotes a spatial convolution for each $t>0$:
\begin{align}
    W_{ij} * k_j(t,x) := \int_\mathbb{\T^d} W_{ij} (x-y)\, k_j(t,y) \dy .
\end{align}
This modelling framework is motivated by two closely-related biological phenomena: memory and stigmergy \cite{pottslewis2019, potts2022beyond, wangsalmaniw2022}. When modelling memory, we can either think of $u_i$ as a population of motile organisms and $k_i$ as some form of socially-transmitted collective memory, or think of $u_i$ as the probability density function of a single individual and $k_i$ as the individual's memory map. Typically, $k_i$ encodes the spatial location of areas that $u_i$ has visited in the past and/or places where $u_i$ has interacted with $u_j$ in the past \cite{pottslewis2016}.
Stigmergy, on the other hand, is the process by which the landscape is modified by individuals who leave marks (chemical, visual, or olfactory),  signalling their recent presence in that part of the landscape, so that other individuals might alter their movement in response to those marks \cite{theraulaz1999brief,giuggioli2013stigmergy,potts2022beyond}. In this situation, we think of $k_i$ as the density of such marks \cite{potts2016territorial}.

Equation (\ref{eq:main_model_unmodified}) either generalises or is closely related to a number of models in the literature \cite{painter2023biological, wangsalmaniw2022, chen2020mathematical}. It is a direct generalisation of various models used to describe territorial dynamics  \cite{potts2016territorial,pottslewis2016, salmaniw2026dynamics} and biological aggregations \cite{liu2025biological}, as well as the multi-species models described in \cite{pottslewis2019}. As well as being of mathematical interest, this class of equations have been applied in various ecological case studies to address questions around social spacing \cite{ellison2024combining}, kin selection \cite{ellison2020mechanistic}, and predator-prey dynamics \cite{arnoldetal2026}.

Equation (\ref{eq:main_model_unmodified}) can also be viewed as a multi-species extension of the aggregation-diffusion equation \cite{carrillo2019aggregation}, which in turn is a mean-field version of the McKean-Vlasov equation \cite{mckean1966class, carrillo2020long}. Specifically, a multi-species generalisation of the aggregation-diffusion equation with linear diffusion is 
\begin{align}\label{eq:main_model_quasieq}
        \partial_t u_i = D_i \Delta u_i + \grad \cdot \left( u_i  \sum_{j=1}^n \grad (W_{ij} * u_j ) \right), \qquad t>0, \quad x \in \mathbb{T}^d,
\end{align}
and this can be obtained formally from Equation (\ref{eq:main_model_unmodified}) by setting $g_i({\bf u})=u_i$ and $h_i({\bf u})=1$, introducing a fast-relaxation parameter $\varepsilon>0$ via $\varepsilon\partial_t k_i=u_i-k_i$, and taking the quasi-equilibrium limit $\varepsilon\rightarrow0$.

Various regularity results for Equation (\ref{eq:main_model_quasieq}) have been established for different conditions on the functional form of $W_{ij}$ and the spatial dimension, $d$ \cite{giunta2022local,giuntaetal2026positivity,jungel2022nonlocal}. The present work can be seen as an extension of these results away from this quasi-equilibrium situation.

The model in Equation (\ref{eq:main_model_quasieq}) has itself been studied in a variety of specific biological situations \cite{painter2023biological}. These include aggregation phenomena for $n=1$ \cite{armstrongetal2009, topaz2006nonlocal, carrillo2019aggregation}; for $n=2$, there are models of segregation in cells, wild animal populations, and human gangs \cite{BDFS18, ellefsen2021equilibrium,carrillo2019adhesion}, as well as chase-and-run dynamics inspired by cell biology and animal ecology \cite{painter2024variations, jewell2025chase}. However, in all these situations, the models assume that each population advects in response to the spatial presence of others, whereas often this process is mediated by either memory or stigmergent processes. For example, wild animals often signal presence through scent or ritualised displays \cite{hurd2001threat}, human gangs signal through graffiti markings \cite{smithetal2012}, and cells through chemical signals \cite{theveneau2013chase}. Our model, in Equation (\ref{eq:main_model_unmodified}), explicitly models these processes, bringing us one step closer to the underlying biology than Equation (\ref{eq:main_model_quasieq}) allows.

Finally, there are concrete relationships between our model (Equation \ref{eq:main_model_unmodified}) and multi-species generalisations of chemotaxis \cite{Hillen2009} and Cahn-Hilliard models \cite{novickcohen2008}. Chemotaxis models can be obtained by incorporating diffusion into the $k_i$-equation, and in Remark \ref{remark} we note the extent to which our results can be extended to this situation. Cahn-Hilliard-type models emerge if we assume that the first spatial moments of $W_{ij}$ vanish and then perform a second-order moment expansion of the convolution terms, as in \cite{FBC24,potts2025aggregation}.

\medskip

Existence results for our system (Equation \ref{eq:main_model_unmodified}) have already been established by~\cite{liu2025biological} in the case $n=1$ and $d=1$. There, the authors prove the existence of H{\"o}lder continuous weak solutions under a boundedness condition on the uptake and decay functions of the spatial map. In particular, if $W$ is of bounded variation and there exists a constant $M>0$ such that there holds
\[
g(z) \leq M h(z), \qquad \forall z \geq 0,
\]
then a global solution exists in the sense that for any $T>0$, there exists a unique nonnegative weak solution defined on $Q_T := (0,T) \times \mathbb{T}$. Whilst the solution is global in the sense that the time $T$ can be chosen arbitrarily large, those results do not rule out blowup in infinite time. Furthemore, although the model of \cite{liu2025biological} does allow for dynamics in the total size of the populations -- i.e. there is an $f({\bf u})$ term on the right-hand side of~\eqref{eq:main_model_modified} for $u_i$ -- the proof is also valid for $f \equiv 0$. 
Our work can be viewed as extending the results of \cite{liu2025biological} to the more general $n$-species, $d$-dimensional model of Equation~\eqref{eq:main_model_unmodified}.

\medskip

Beyond extending these results to multiple species and arbitrary spatial dimensions, we seek to understand how the growth of the uptake and decay functions influences the global existence and boundedness of classical solutions. A particular difficulty here is that, unlike the population densities, the spatial maps possess no intrinsic mechanism for spatial regularisation. Therefore, their spatial regularity must be indirectly inherited from the population densities themselves, which in turn advect in response to the spatial maps. We first establish existence of a maximal nonnegative weak solution under general polynomial growth conditions on the uptake and decay functions, and subsequently exploit the interplay in regularity between the densities and the spatial maps to obtain classical solutions and establish their positivity.

To establish global existence, we derive coupled $L^p$--$L^q$ estimates for the population densities and spatial maps, respectively. By allowing the exponents $p$ and $q$ to differ, we are able to balance the growth of the spatial maps against the diffusion-induced dissipation in the population equations. In particular, if the uptake and decay functions satisfy
\[
g_i(\mathbf{z})\leq M h_i(\mathbf{z})(1+\abs{\mathbf{z}}_1^\delta), \qquad h_i(\mathbf{z})\leq A(1+\abs{\mathbf{z}}_1^\eta),
\]
for some constants $M,A>0$ and exponents $\delta,\eta\geq0$, then global existence is established whenever $\delta<2/d$, or whenever $\delta=2/d$ and $\eta\leq1$. Under the stronger condition $g_i\leq Mh_i$, we further establish that the classical solutions are uniformly bounded in time. In particular, neither result requires a strictly positive lower bound on the decay functions.

Finally, we investigate the optimality of these growth conditions in a scalar model with power-law uptake and constant decay. Numerical experiments in one spatial dimension suggest that $\delta=3$ constitutes a critical exponent which separates qualitatively different dynamical regimes. We further show analytically that this exponent constitutes a precise threshold for the existence of nonconstant stationary states for the attractive cosine interaction kernel whenever the homogeneous state is linearly unstable. These results motivate a conjecture regarding the critical growth rates for global existence and uniform-in-time boundedness in arbitrary spatial dimensions.

\section{Preliminaries}

\subsection{A modified system}

To establish our results, we take the approach of, e.g.~\cite{GiuntaHillenLewisPotts_2025}, and work with the following modified version of Equation (\ref{eq:main_model_unmodified}):
\begin{align}\label{eq:main_model_modified}
    \begin{cases}
        \partial_t u_i = D_i \Delta u_i + \grad \cdot \left( u_i^+  \sum_{j=1}^n \grad (W_{ij} * k_j ) \right), & x \in \mathbb{T}^d , \,  t>0, \cr 
        \partial_t k_i = g_i (\mathbf{u}^+) - h_i(\mathbf{u}^+) k_i , & x \in \mathbb{T}^d,\, t>0.
    \end{cases}
\end{align}
Here, we write $f^+ := \max\{f,0\}$ so that $\mathbf{u}^+ := (u_1^+, \ldots, u_n^+)$ to denote the positive part of each component. This simplifies the mathematical treatment since we do not know that the solution is nonnegative a priori.

\subsection{Function Spaces}

Denote $Q_T := (0,T) \times \mathbb{T}^d$. Denote by $L^2_{\textup{per}}(\mathbb{T})$ the space of periodic functions on $\mathbb{T}$ belonging to $L^2(\mathbb{T})$. Denote by $W^{k,p}(\mathbb{T})$ the Sobolev space consisting of all functions $k$-times weakly differentiable ($k \in \mathbb{N}\cup\{ 0 \}$), with each derivative belonging to $L^p(\mathbb{T})$. When $p=2$, we denote the Hilbert space $H^k (\mathbb{T}) := W^{k,2}(\mathbb{T})$.

We denote by $L^q(0,T;X)$ the set of functions 
$u(x,t)$ equipped with the norm
\[
\norm{u}_{L^q(0,T; X)} := \left( \int_0^T \norm{u(t,\cdot)}_X^q \dt \right)^{1/q},
\]
for $1\leq q < \infty$ and
\[
\norm{u}_{L^\infty(0,T; X)} := \esssup_{t \in (0,T)} \norm{u(t,\cdot)}_X,
\]
when $q=\infty$. In this situation, we typically have $X = L^p(\mathbb{T})$ for some $p\geq2$. 

For $T>0$ fixed, we define the Banach space
\begin{align}
    X_T^p := \left( C( [0,T] ; L^p(\mathbb{T}^d)) \right)^n
\end{align}
equipped with the norm
\begin{align}
    \norm{\mathbf u}_{X_T^p} := \max_{1\leq i\leq n} \norm{u_i}_{L^\infty(0,T; L^p(\mathbb{T}^d))}.
\end{align}
We denote the closed ball of radius $R>0$ in $X_T^p$ by
\[
B_R(T) := \left\{ \mathbf u \in X_T^p : \norm{\mathbf u}_{X_T^p} \leq R \right\}.
\]

Denote by $S_i(t) := e^{D_i \Delta t}$ the heat semigroup on $\mathbb{T}^d$. We use the following regularising property of the heat kernel~\cite[Ch. 15]{taylorIII}:
\begin{align}\label{eq:regularizing_property_estimate}
    \norm{S_i(t) \grad \cdot F}_{L^p(\mathbb{T}^d)} \leq C_{p,d,D_i} t^{-1/2} \norm{F}_{L^p(\mathbb{T})},
\end{align}
for any $F \in \left( L^p(\mathbb{T}^d) \right)^d$. This regularising property is valid in any spatial dimension.

\subsection{Assumptions}

Here we collect some standing assumptions used throughout the manuscript. We begin with the regularity assumptions on the kernels.

\begin{assumption}\label{assume:W1infty_kernels}
    $W_{ij} \in W^{1,\infty}(\mathbb{T}^d)$ for all $i,j=1,\ldots,n$.
\end{assumption}
Assumption~\ref{assume:W1infty_kernels} is natural sufficient condition for obtaining a mild solution. We are then able to upgrade to a nonnegative weak solution without additional criteria. In particular, Assumption~\ref{assume:W1infty_kernels} allows one to control $\grad ( W_{ij} * f )$ in $L^\infty$ when $f \in L^1(\T^d)$. We therefore introduce the uniform constant
\begin{align}\label{const:W1infty_bound}
    \omega_{1,\infty} := \max_{i,j} \norm{\grad W_{ij}}_{L^\infty(\T^d)}.
\end{align}

\begin{assumption}\label{assume:W2infty_kernels}
    $W_{ij} \in W^{2,\infty}(\mathbb{T}^d)$ for all $i,j=1,\ldots,n$.
\end{assumption}

Assumption~\ref{assume:W2infty_kernels} is used when improving the regularity of the solution obtained. It allows us to expand the nonlinearity and make sense of $\Delta W_{ij}$, which is crucial for establishing global existence and global boundedness results once a local-in-time solution is obtained. For some results, it is possible  instead to transfer derivatives onto the map $k_i$ after it inherits some regularity from the density $u_i$. This way, we do not need to assume increased regularity of the kernels beyond that of Assumption~\ref{assume:W2infty_kernels} to  improve further the regularity of the solution obtained.

\medskip

We also require various polynomial growth conditions on the uptake and decay functions, $g_i$ and $h_i$, along with nonnegativity and differentiability properties. For this, we denote the $\ell^1$-norm of a vector $\mathbf{z} \in \mathbb{R}^n$ by $\abs{\mathbf{z}}_1$, the $\ell^\infty$-norm by $\abs{\mathbf{z}}_\infty$, and by $\abs{\cdot}$ the absolute value of a scalar quantity.

\begin{assumption}\label{assume:g_h_regularity_and_growth}
For each $i=1,\ldots,n$, assume that
    \[
g_i,\, h_i \in C^{1}( [0,\infty)^n ), \qquad g_i(\mathbf{z}), \, h_i(\mathbf{z}) \geq 0, \quad \forall \mathbf{z} \in [0,\infty)^n,
    \]
and that there exists constants $A_i>0$ and exponents 
    \[
\gamma_i,\, \alpha_i, \, \beta_i,\, \eta_i \geq 0
    \]
such that for all $z \geq 0$ there holds
    \begin{align}
        \abs{g_i(\mathbf{z})} \leq A_i ( 1 + \abs{\mathbf{z}}_1^{\gamma_i} ) , \label{eq:g_bound_1} \\
        \abs{h_i(\mathbf{z})} \leq A_i ( 1 + \abs{\mathbf{z}}_1^{\eta_i} ),\label{eq:h_bound_1} \\
        \abs{\grad_z g_i (\mathbf{z})}_\infty \leq A_i ( 1 + \abs{\mathbf{z}}_1^{\alpha_i} ),\label{eq:g_prime_bound_1} \\
        \abs{\grad_z h_i (\mathbf{z})}_\infty \leq A_i ( 1 + \abs{\mathbf{z}}_1^{\beta_i} ),\label{eq:h_prime_bound_1} 
    \end{align}
\end{assumption}
\noindent where we write $\grad_z := (\partial_{z_1},\ldots, \partial_{z_n})$ to distinguish it from the spatial gradient $\grad$ appearing in Equation (\ref{eq:main_model_unmodified}).

Given the relatively mild growth conditions placed on the uptake/decay functions in the spatial map equations, we must pay a price elsewhere. To obtain local existence for any polynomial growth bound, we are restricted in our choice of $L^p$ space for establishing the mild solution. More precisely, we have to choose $p$ sufficiently large in relation to the exponents $\gamma_i, \eta_i, \alpha_i, \beta_i$ and some auxiliary exponents $\sigma_i$, as described in the following Assumption. 

\begin{assumption}\label{assume:exponent_conditions}
For each $i=1,\ldots,n$, choose $\sigma_i \in (1,\infty)$. We assume that $p \geq 2$ is fixed large enough such that
    \begin{align}
        \alpha_i + 1 \leq p, \qquad \eta_i \leq p, \qquad \forall i=1,\ldots,n. \label{exponent:large_p}
    \end{align}
and so that
\begin{align}
    &\gamma_i \, \sigma_i \leq p, \label{exponent:s_cond_1} \\
    &\frac{\beta_i + 1}{p} + \frac{1}{\sigma_i} \leq 1, \qquad \label{exponent:s_cond_2}
\end{align}
for all $i=1,\ldots,n$. 
\end{assumption}
Note that, once the exponents are fixed, this assumption fixes the integrability required on the initial data $(u_{i0}, k_{i0})$ as well. 
Note also that Assumption~\ref{assume:exponent_conditions} allows for arbitrary finite poloynomial growth in the total population density. These conditions need only be strengthened when extending the solution globally in time.

\medskip

Correspondingly, we will always assume that for $\sigma_i$, $i=1,\ldots,n$ and $p\geq2$  determined by the conditions of Assumption~\ref{assume:exponent_conditions}, the initial data satisfy the minimal integrability
\begin{align}\label{assume:initial_data_Lp}
    0 \leq u_{i0}(x) \in L^p(\mathbb{T}^d), \qquad 0 \leq k_{i0}(x) \in L^{\sigma_i}(\mathbb{T}^d).
\end{align}

\section{Main theorems and biological examples}

\begin{theorem}[Maximal nonnegative weak solution]\label{thm:main_theorem_1}
Fix the dimension $d\geq1$ and fix $D_i>0$ for $i=1,\ldots,n$. Suppose $W_{ij}$ satisfy Assumption~\ref{assume:W1infty_kernels}. Suppose the functions $g_i$, $h_i$ satisfy Assumption~\ref{assume:g_h_regularity_and_growth}, and choose $\sigma_i \in (1,\infty)$ and $p\geq2$ such that the conditions of Assumption~\ref{assume:exponent_conditions} are satisfied. Finally, assume the initial data $(u_{i0}, k_{i0})$ satisfy Condition~\eqref{assume:initial_data_Lp}.

\medskip

\noindent Then, there exists a unique maximal mild solution
\[
    \mathbf u \in \left( C( [0,T_{\rm max}) ; L^p(\mathbb{T}^d) ) \right)^n
\]
satisfying the modified System~\eqref{eq:main_model_modified} for some maximal existence time $T_{\rm max} \in (0,\infty]$. The corresponding spatial maps $\mathbf{k} = (k_1,\ldots,k_n)$ satisfy
\[
k_i \in C( [0,T_{\rm max}) ; L^{\sigma_i}(\T^d) ), \qquad i=1,\ldots,n,
\]
and either $T_{\rm max} = +\infty$, or else
\begin{align}\label{eq:continuation_alternative}
    \limsup_{t\uparrow T_{\rm max}} \left( \max_{i} \norm{u_i(t,\cdot)}_{L^p(\T^d)} + \max_{i} \norm{k_i(t,\cdot)}_{L^{\sigma_i}(\T^d)} \right) = +\infty.
\end{align}

\noindent Moreover, for each $i=1,\ldots,n$ and every $T< T_{\rm max}$ there holds
\begin{align*}
&u_i(t,x) \geq 0 \quad \text{ for almost every } \quad (t,x) \in [0,T] \times\mathbb{T}^d, \\
&u_i \in C([0,T];L^2(\mathbb T^d)) \cap L^2(0,T;H^1(\mathbb T^d)), \\
&\partial_t u_i \in L^2(0,T;H^{-1}(\mathbb T^d)),
\end{align*}
and for every $\varphi\in H^1(\mathbb T^d)$ and for almost every $t\in(0,T)$, $u_i$ satisfies
\begin{align}\label{eq:local_nonlinear_weak_form_statement}
\left\langle \partial_tu_i(t),\varphi \right\rangle + D_i \int_{\mathbb T^d} \nabla u_i(t,x)\cdot\nabla\varphi(x) \dx = - \sum_{j=1}^n \int_{\mathbb T^d} u_i(t,x)\, \mathbf \grad ( W_{ij} * k_j(t,x) ) \cdot\nabla\varphi(x) \dx ,
\end{align}
 where $\left< \cdot, \cdot\right>$ denotes the dual pairing  between $H^{-1}(\T^d)$ and $H^1(\T^d)$.

 \medskip

\noindent Consequently, $u_i^+=u_i$ almost everywhere, and $(\mathbf u,\mathbf k)$ is the maximal nonnegative weak solution of the original, unmodified System~\eqref{eq:main_model_unmodified}.
\end{theorem}

We are then able to improve the regularity of solutions in the following result.

\begin{theorem}[Classical solutions and positivity]\label{thm:main_theorem_2}
Fix the dimension $d\geq1$ and define
\begin{align}\label{eq:Nd_classical_definition}
N_d:=\left\lfloor\frac d2\right\rfloor+3.
\end{align}
Suppose that the assumptions of Theorem~\ref{thm:main_theorem_1} hold for some admissible exponent $p_d>d$. Suppose, in addition, that the kernels satisfy Assumption~\ref{assume:W2infty_kernels}, that
\[
u_{i0},k_{i0}\in H^{N_d}(\T^d)\cap L^\infty(\T^d), \qquad u_{i0},k_{i0}\geq0,
\]
and that
\[
g_i,h_i\in C^{N_d+1}([0,\infty)^n), \qquad i=1,\ldots,n.
\]
Then the maximal nonnegative weak solution obtained in Theorem~\ref{thm:main_theorem_1} is in fact the unique maximal nonnegative classical solution of System~\eqref{eq:main_model_unmodified}. More precisely, for every $T<T_{\rm max}$ and each $i=1,\ldots,n$, there holds
\begin{align}
u_i &\in C([0,T];H^{N_d}(\T^d)) \cap L^2(0,T;H^{N_d+1}(\T^d)), \label{eq:main_classical_u_sobolev} \\
\partial_t u_i &\in C([0,T];H^{N_d-2}(\T^d)), \label{eq:main_classical_ut_sobolev} \\
k_i &\in C^1([0,T];H^{N_d}(\T^d)). \label{eq:main_classical_k_sobolev}
\end{align}

\noindent In particular,
\begin{align}\label{eq:main_classical_pointwise}
u_i\in C^{1,2}([0,T]\times\T^d), \qquad k_i\in C^1([0,T];C^2(\T^d)).
\end{align}

\noindent Consequently, all equations in System~\eqref{eq:main_model_unmodified} hold pointwise on $[0,T]\times\T^d$, and the maximal existence time $T_{\textup{max}}$ agrees with the maximal existence time of the mild and weak solution. In particular, the classical solution cannot be extended beyond $T_{\textup{max}}$ as a classical solution.

\medskip

\noindent Finally, if $u_{i0}\not\equiv0$, then $u_i(t,x)>0$ for every $(t,x)\in(0,T_{\rm max})\times\T^d$. If, in addition, $\underline{m}_i:=\min_{x\in\T^d}u_{i0}(x)>0$, then
\begin{align}\label{eq:population_positive_lower_bound}
u_i(t,x)\geq \underline{m}_i\exp\left(-\sum_{j=1}^n\norm{\Delta W_{ij}}_{L^\infty(\T^d)}\int_0^t\norm{k_j(s)}_{L^1(\T^d)}\,\dd s\right)
\end{align}
for every $(t,x)\in[0,T_{\rm max})\times\T^d$. For the spatial maps, if $k_{i0}(x)>0$ for some $x\in\T^d$, then $k_i(t,x)>0$ for every $t\in[0,T_{\rm max})$. Furthermore, if $u_{j0}\not\equiv0$ for every $j=1,\ldots,n$ and $g_i(\mathbf z)>0$ for every $\mathbf z\in(0,\infty)^n$, then $k_i(t,x)>0$ for every $(t,x)\in(0,T_{\rm max})\times\T^d$, independent of $k_{i0}$.

\end{theorem}

Finally, we establish the following global existence and uniform boundedness result.

\begin{theorem}[Global existence and uniform boundedness]\label{thm:main_theorem_3}
Suppose that the assumptions of Theorem~\ref{thm:main_theorem_2} hold, so that there exists a unique maximal nonnegative classical solution $(\mathbf u,\mathbf k)$ on $[0,T_{\rm max})$. Suppose further that there exist constants $M,A>0$ and exponents $\delta,\eta\geq0$ such that, for every $i=1,\ldots,n$ and every $\mathbf{z}\in[0,\infty)^n$,
\[
g_i(\mathbf{z})\leq M h_i(\mathbf{z})(1+\abs{\mathbf{z}}_1^\delta), \qquad h_i(\mathbf{z})\leq A(1+\abs{\mathbf{z}}_1^\eta).
\]
If either
\[
0\leq\delta<\frac2d,
\]
or
\[
\delta=\frac2d, \qquad \eta\leq1,
\]
then
\[
T_{\rm max}=\infty.
\]
Consequently, the unique maximal nonnegative classical solution is global in time. Moreover, if
\[
g_i(\mathbf{z})\leq M h_i(\mathbf{z}), \qquad \forall \mathbf{z}\in [0,\infty)^n, \qquad i=1,\ldots,n,
\]
then the global classical solution is uniformly bounded in time. More precisely, there exists a constant $C>0$, independent of $t$, such that
\[
\sup_{t\geq0} \left( \max_{1\leq i\leq n} \norm{u_i(t)}_{L^\infty(\T^d)} + \max_{1\leq i\leq n} \norm{k_i(t)}_{L^\infty(\T^d)} \right) \leq C.
\]
\end{theorem}

\begin{remark}[Including diffusivity in the spatial maps]\label{remark}
    One may also consider the case where the spatial maps include linear diffusion, so that the equation for $k_i$ becomes
\[
\partial_t k_i = \varepsilon_i \Delta k_i + g_i ( \mathbf{u} ) - h_i(\mathbf{u}) k_i, \qquad \varepsilon_i > 0.
\]
    In this case, the explicit representation of $k_i$ via the Duhamel formula~\eqref{eq:k_map_duhamel_form} is replaced by the Duhamel formula associated with the heat semigroup. Positivity and contractivity of the heat semigroup, along with the nonnegativity assumptions on $g_i$ and $h_i$ allow one to recover analogous norm estimates for the spatial maps and their differences as obtained in Section~\ref{subsec:spatial_map}. This would yield a comparable local existence result as stated in Theorem~\ref{thm:main_theorem_1}. The regularity improvements of Theorem~\ref{thm:main_theorem_2} also follow more directly, since the diffusive term allows one to obtain estimates on $\grad k_i$ without appealing directly to the regularity of the density $\mathbf{u}$. However, the global existence and boundedness results of Theorem~\ref{thm:main_theorem_3} would require a different method of proof due to the loss of an explicit pointwise representation of the spatial maps. Our focus here is on the nondiffusive case, where the spatial maps possess no intrinsic spatial regularisation and additional care is necessary in establishing the higher regularity of solutions. 
\end{remark}

\subsection{Biological examples}
\label{sec:biol}

Here, we explain how our results inform the regularity of various existing models of biological interest from the literature. In these examples, the function $u_i$ models either 
a population of organisms or a probability density function of the location of a single agent. This agent may represent a single organism, or a group of organisms moving together as a collecive (e.g. a wolf pack or bison herd). The quantity $k_i$ may represent one of several biological concepts which we examine in turn.

\subsubsection{Spatial memory of interactions with constant decay rate}
\label{sec:mem_exp}

If $u_i$ is a probability density function of a single individual, we can view $k_i$ as representing the spatial memory of that individual's interactions with others. Alternatively, if $u_i$ is  modelling a population, we can view $k_i$ as the collective spatial memory of population $i$'s interactions with other populations. Here, this `memory' is shared via a process of social transmission that is not being explicitly modelled. 

In both cases, we set $g({\bf u})=u_i\sum_{j\neq i}a_{ij}u_j$. Assuming that $k_i$ decays exponentially, we have the following model
\begin{align*}
 \frac{ \dd k_i}{\dd t} = u_i\sum_{j\neq i}a_{ij}u_j - b_i k_i,
\end{align*}
where $a_{ij}\geq0$ and $b_i>0$ are constants. In this case, we may take $\delta=2$ and $\eta=0$ in Theorem \ref{thm:main_theorem_3}, which yields global existence in spatial dimension $d=1$. In higher spatial dimensions, we can only guarantee the existence of classical solutions locally in time. This means we cannot establish global existence for the biologically-interesting cases of $d=2$ and $d=3$. We also cannot establish uniform boundedness in this example, so the possibility of infinite-time blow-up remains.
 
\subsubsection{Spatial memory of interactions with linear decay rate}
\label{sec:mem_revisit}

An alternative to exponential decay of spatial memory was explored in \cite{liu2025biological, pottslewis2019, pottslewis2016}. Here, if individuals from a population visit a location without encountering individuals from other populations then $k_i$ is decayed in that location. This is due to the individuals considering the re-visited location less likely to be used by those from other populations. To model this, we set $h({\bf u})=b_i+m_iu_i$ ($m_i>0$ constant), so that 
\begin{align}
\label{eq:pottslewis2016}
 \frac{ \dd k_i}{\dd t} = a_iu_i\sum_{j\neq i}u_j - (b_i+m_iu_i)k_i.
\end{align}
In this case, we may take $\delta=1$ and $\eta=1$ in Theorem \ref{thm:main_theorem_3}, which yields global existence for $d\leq2$. So we improve on the situation of Section \ref{sec:mem_exp} inasmuch as we have established global existence in both one and two spatial dimensions. However, we still cannot guarantee uniform boundedness.

\subsubsection{Landscape marking}
\label{sec:marks_linexp}

Instead of viewing $k_i$ as modelling memory, we can use it to model the marks left on the landscape by $u_i$. These could be scent or visual signals, for example, or a trail of trampled vegetation. In this situation, we can think of the marks on the landscape as providing a `memory trace' of where the animals have recently been. The simplest model, conceptually speaking, is to assume both that mark deposition is proportional to $u_i$, so that $g_i({\bf u})=a_i u_i$, and mark decay is exponential, so that $h_i({\bf u})=b_i$, where $a_i, b_i>0$ are constants \cite{pottslewis2019}. Thus
\[
 \frac{ \dd k_i}{\dd t} = a_i u_i - b_i k_i.
\]
As in Section \ref{sec:mem_revisit}, we may take $\delta=1$ and $\eta=0$ in Theorem \ref{thm:main_theorem_3} to obtain global existence for $d\leq2$. However, since this model involves landscape marking, it is  only straightforwardly applicable on terrestrial landscapes ($d=2$), where  is possible to deposit marks that stay more-or-less still. In fluid environments, like air or water, we have $d=3$, but any deposited marks would quickly move away, making the model inappropriate. As in the previous two examples, the conditions for uniform boundedness in Theorem \ref{thm:main_theorem_3} are not satisfied.

\subsubsection{Finite capacity for memory or marks}

Biologically, an issue with all the previous models is that they all allow an arbitrarily large amount of marks to be deposited in any location. 
In reality, the effect of the marks is likely to attenuate as a threshold level of marking is reached. Consequently, we might consider a model of the form
\[
 \frac{ \dd k_i}{\dd t} = a_i (K_i-k_i) u_i - b_i k_i,
\]
for a constant $K_i>0$, as in \cite{potts2016territorial}. Here, $g_i({\bf u})=a_i K_i u_i$ and $h_i({\bf u})=b_i+a_i u_i$. In this case, the conditions for both global existence (by setting $\delta=0$ in Theorem \ref{thm:main_theorem_3}) and uniform boundedness of classical solutions are satisfied in any number, $d$, of spatial dimensions.

Indeed, more generally, models of the type
\begin{align}
\label{eq:KCC}
 \frac{ \dd k_i}{\dd t} = (K_i-k_i) f_1({\bf u}) - f_2({\bf u}) k_i,
\end{align}
for polynomials $f_1$ and $f_2$ that are nonnegative on $[0,\infty)^n$, lead to $g_i({\bf u})= K_i f_1({\bf u})$ and $h_i({\bf u})=f_2({\bf u})+f_1({\bf u})$ so that $g_i({\bf u})\leq K_i h_i({\bf u})$. This means we can guarantee global existence of uniformly-bounded classical solutions in any spatial dimension. Notice that we can modify the models of Sections \ref{sec:mem_exp} and \ref{sec:mem_revisit} to fit within this general scheme, by setting $f_1({\bf u})=u_i\sum_{j\neq i}a_{ij}u_j$ \cite{pottslewis2016}. In summary, allowing a cap on the amount of marks being deposited in one location is a good strategy for regularising models of the  general type of Equation (\ref{eq:main_model_unmodified}).

\section{Maximal mild and weak solutions}\label{sec:maximal_mild_and_weak_solutions}

This section is dedicated to proving Theorem~\ref{thm:main_theorem_1}. We first establish some properties and preliminary estimates of the spatial map. We then define the fixed-point map corresponding to solutions of system~\eqref{eq:main_model_modified} and show that it is a contraction on a ball $B_R(T) \subset X_T^p$ for $T$ small enough. A standard continuation procedure allows us to conclude that the unique solution has a (possibly infinite) maximal existence time, and standard regularity theory allows us to confirm that the solution is in fact the unique, nonnegative weak solution. 

\subsection{The spatial map}\label{subsec:spatial_map}

Given $\mathbf u \in B_R(T)$, for each $i=1,\ldots,n$, we define $k_i[\mathbf{u}]$ to be the solution of
\[
 \frac{ \dd k_i}{\dd t} = g_i (\mathbf{u}^+ ) - h_i( \mathbf{u}^+) k_i , \qquad k_{i}(0,x) = k_{i0}(x) \geq 0.
\]
We will further denote $\mathbf k := (k_1 [\mathbf{u}], \ldots, k_n[\mathbf{u}])$. In cases where $\mathbf k$ depends on some other element $\mathbf v \in B_R(T)$, we will write $\mathbf k_{\mathbf v}$ to remove any ambiguity on the dependence of $\mathbf k$ on its input. 

\medskip

This is a Carath{\'e}odory ordinary differential equation in the sense that the local existence and uniqueness of a solution (in a mild/generlised sense) holds for almost every $x$ given merely Lebesgue-integrable inputs; its solution is understood in terms of the Duhamel formula~\eqref{eq:k_map_duhamel_form} given below. More precisely, if we define
\[
G_{i,x}(t,z) := g_i( \mathbf{u}^+ (t,x) ) - h_i(\mathbf{u}^+(t,x)) z,
\]
then $t \mapsto G_{i,x}(t,z)$ is measurable for each $z$, $z \mapsto G_{i,x}(t,z)$ is continuous for almost every $t$, and for any compact interval $\abs{z} \leq R$, there exists $m_{R,x} \in L^1(0,T)$ such that
\[
\abs{G_{i,x}(t,z)}\le m_{R,x}(t)
\qquad\text{for all } \abs{z}\leq R,
\]
where we may choose
\[
m_{R,x}(t):= g_i( \mathbf{u}^+ (t,x) ) + R\, h_i(\mathbf{u}^+(t,x)) \geq 0.
\]
Moreover, $G_{i,x}(t,z)$ is Lipschitz continuous with respect to $z$. Hence, for almost every $x$ there exists a unique, absolutely continuous solution $k_i = k_i[\mathbf{u}](t,x)$ given by
\begin{align}\label{eq:k_map_duhamel_form}
    k_i[\mathbf{u}](t,x) = k_{i0} (x) \, e^{- \int_0^t h_i( \mathbf{u}^+( \xi,x)) \dxi} + \int_0^t e^{- \int_s^t h_i( \mathbf{u}^+( \xi,x)) \dxi} \, g_i( \mathbf{u}^+(s,x) )  \ds \, 
\end{align}
We refer to Equation~\eqref{eq:k_map_duhamel_form} as the Duhamel Formula for the spatial map. 

We first obtain some estimates on the spatial map $k_i$ when defined via the Duhamel formula~\eqref{eq:k_map_duhamel_form}. The following Lemma provides some preliminary estimates on $k_i[ \mathbf{u} ]$ whenever $\mathbf u \in B_R(T)$.

\begin{lemma}[A priori bounds on the spatial map]\label{lemma:apriori_k_bounds}
    Let $\mathbf u \in B_R(T)$. Under Assumptions~\ref{assume:g_h_regularity_and_growth}, ~\ref{assume:exponent_conditions}, and Condition~\eqref{assume:initial_data_Lp}, for each $i=1,\ldots,n$, there exists $C_i>0$ such that
    \begin{align}
        \norm{k_i[ \mathbf{u} ]}_{L^\infty(0,T; L^1(\mathbb{T}^d))}& \leq C_i \left( 1 + T( 1 + (nR)^{\gamma_i}) \right) , \label{eq:apriori_k_bound_1} \\
        \norm{k_i [ \mathbf{u} ]}_{L^\infty( 0,T; L^{\sigma_i} (\mathbb{T}^d))}& \leq C_i \left( 1 + T ( 1 + (nR)^{\gamma_i}) \right) \label{eq:apriori_k_bound_2}.
    \end{align}
Here, $C_i>0$ depends on $A_i,p,\sigma_i,L,\norm{k_{i0}}_{L^1(\mathbb{T}^d)}, \norm{k_{i0}}_{L^{\sigma_i}(\mathbb{T}^d)}$, but not on $T$, $R$, or $\mathbf u$. 
\end{lemma}
In the following proof, a constant $C_i>0$ may change from line to line, but depends only on the fixed structural quantities associated with species $i$, namely
\[
A_i,\, \sigma_i,\, \gamma_i,\, p,\, \abs{\T^d}=L^d,\, \norm{k_{i0}}_{L^1(\T^d)},\, \norm{k_{i0}}_{L^{\sigma_i}(\T^d)},
\]
but remains independent of $T$, $R$, and the particular choice of $\mathbf u \in B_R(T)$. Any dependence on $R$ or $T$ will be displayed explicitly.
\begin{proof}[Proof of Lemma~\ref{lemma:apriori_k_bounds}]
From the nonnegativity criteria of Assumption~\ref{assume:g_h_regularity_and_growth}, it follows that $h_i(\mathbf{u}^+) \geq 0$ and $g_i(\mathbf{u}^+)\geq0$. Therefore, from the Duhamel Formula~\eqref{eq:k_map_duhamel_form} we have the pointwise estimate almost everywhere:
    \[
0 \leq k_i [ \mathbf{u} ] \leq k_{i0} + \int_0^t g_i( \mathbf{u}^+ ) \ds .
    \]
Thus, using Estimate~\eqref{eq:g_bound_1} for $g_i$ and Minkowski's inequality, we obtain
\begin{align}\label{eq:apriori_k_bounds_1.1}
    \norm{k_i[ \mathbf{u} ](t,\cdot)}_{L^1(\mathbb{T}^d)} &\leq \norm{k_{i0}}_{L^1(\T^d)} + \int_0 ^t \norm{g_i(\mathbf{u}^+)(s,\cdot)}_{L^1(\T^d)} \ds \nonumber \\
    &\leq \norm{k_{i0}}_{L^1(\T^d)} + A_i \int_0 ^t \left( L^d + \norm{\abs{\mathbf{u}^+}_1^{\gamma_i}(s,\cdot)}_{L^1(\T^d)} \right) \ds .
\end{align}
When $\gamma_i=0$, the dependence on $\abs{\mathbf{u}}_1$ can be absorbed into the constant since $\T^d$ has finite volume. Estimate~\eqref{eq:apriori_k_bound_1} then follows from Estimate~\eqref{eq:apriori_k_bounds_1.1} after taking the supremum over $t \in (0,T)$.

\medskip

We now assume $\gamma_i>0$. First, notice that $\abs{\mathbf{u}^+}_1 \leq \abs{\mathbf{u}}_1$, and for $\mathbf{u}\in X_T^p$ there holds
\begin{align*}
    \norm{\abs{\mathbf{u}}_1(t,\cdot)}_{L^p(\T^d)} = \norm{\sum_{j=1}^n \abs{u_j(t,\cdot)}}_{L^p(\T^d)} \leq \sum_{j=1}^n \norm{u_j(t,\cdot)}_{L^p(\T^d)} \leq nR,
\end{align*}
which follows from Minkowski's inequality. Thus,
\begin{align*}
    \norm{\abs{\mathbf{u}^+}_1(t,\cdot)}_{L^p(\T^d)}\leq n R.
\end{align*}
By Condition~\eqref{exponent:s_cond_1} of Assumption~\ref{assume:exponent_conditions}, $\gamma_i\leq p$, and so H{\"o}lder's inequality gives
\[
\norm{\abs{\mathbf{u}^+}_1^{\gamma_i}}_{L^1(\T^d)} = \int_{\mathbb T^d} \abs{\mathbf{u}_1^+}^{\gamma_i}\,\dx
\leq
L^{d(1-\gamma_i/p)}
\norm{\abs{\mathbf{u}^+}_1}_{L^p(\mathbb T^d)}^{\gamma_i} \leq L^{d(1-\gamma_i/p)} n^{\gamma_i} R^{\gamma_i},
\]
where the last inequality follows from $\mathbf u \in B_R(T)$. Combining this estimate with Equation~\eqref{eq:apriori_k_bounds_1.1}, we conclude that there exists $C_i>0$, independent of $t$, $R$, and $\mathbf u$, such that
\[
\norm{k_i[ \mathbf{u} ] (t,\cdot)}_{L^1(\T^d)} \leq C_i \left( 1 + t ( 1 + (n R)^{\gamma_i}) \right),
\]
and so taking the supremum over $t \in (0,T)$ yields Estimate~\eqref{eq:apriori_k_bound_1}.

\medskip

To obtain the $L^{\sigma_i}$-estimate, we use an identical approach. Since we assume $\gamma_i \sigma_i \leq p$, we find that for some (possibly larger) $C_i>0$ there holds
\begin{align}
    \norm{k_i [ \mathbf{u} ] (t,\cdot)}_{L^{\sigma_i}(\T^d)} &\leq \norm{k_{i0}}_{L^{\sigma_i} ( \T^d )} + A_i \int_0^t \left( L^{d/\sigma_i} + \norm{\abs{\mathbf{u}^+}_1^{\gamma_i}(s,\cdot)}_{L^{ \sigma_i}(\T^d)}  \right) \ds \nonumber \\
    &\leq \norm{k_{i0}}_{L^{\sigma_i} ( \T^d )} + A_i \int_0^t \left( L^{d/\sigma_i} + L^{d(1/\sigma_i - \gamma_i / p)} (nR)^{\gamma_i}  \right) \ds \nonumber \\
    &\leq C_i \left( 1 + t( 1 + (n R)^{\gamma_i}) \right),\label{eq:apriori_k_bounds_1.3}
\end{align}
where $C_i$ remains independent of $t$, $R$, and $\mathbf u$. Taking the supremum of Equation~\eqref{eq:apriori_k_bounds_1.3} over $t \in (0,T)$ yields Estimate~\eqref{eq:apriori_k_bound_2}.
\end{proof}

Next, we prove the following Lemma, which provides an estimate on the difference between two spatial maps in terms of their inputs. This is used in the contraction argument later.

\begin{lemma}[Difference estimate for spatial map]\label{lemma:contraction_k_bounds}
    Let $\mathbf u, \mathbf v \in B_R(T)$, and for each $i=1,\ldots,n$, set
    \[
K_i (t,x) := k_i[ \mathbf{u} ] - k_i [ \mathbf{v} ] .
    \]
Suppose that Assumptions~\ref{assume:g_h_regularity_and_growth},~\ref{assume:exponent_conditions}, and Condition~\eqref{assume:initial_data_Lp} hold. Then, for each $i=1,\ldots,n$ there holds
    \begin{align}\label{eq:contraction_k_bounds}
        \norm{K_i}_{L^\infty(0,T; L^1(\T^d))} \leq C_{i,R} \, \left[ 1 + C_i \left( 1 + T ( 1 + (nR)^{\gamma_i}) \right) \right]\, T\, \norm{\mathbf u - \mathbf v}_{X_T^p},
    \end{align}
    where $C_{i,R}>0$ is independent of $T$, and $C_i$ is as obtained in Lemma~\ref{lemma:apriori_k_bounds}.
\end{lemma}
\begin{proof}[Proof of Lemma~\ref{lemma:contraction_k_bounds}]
Subtracting the two representations of $k_i[\mathbf{u}]$ and $k_i[\mathbf{v}]$ via the Duhamel Formula~\eqref{eq:k_map_duhamel_form}, we first obtain
\begin{align}\label{eq:lemma:contraction_k_bounds_1.-1}
K_i(t,x) &= k_{i0}(x) \left( e^{-\int_0^t h_i(\mathbf{u}^+(\xi,x))\dxi} - e^{-\int_0^t h_i(\mathbf{v}^+(\xi,x))\dxi} \right) \nonumber \\
&\quad + \int_0^t e^{-\int_s^t h_i(\mathbf{u}^+(\xi,x))\dxi} \left( g_i(\mathbf{u}^+(s,x))-g_i(\mathbf{v}^+(s,x)) \right) \ds \nonumber \\
&\quad + \int_0^t \left( e^{-\int_s^t h_i(\mathbf{u}^+(\xi,x))\dxi} - e^{-\int_s^t h_i(\mathbf{v}^+(\xi,x))\dxi}
\right) g_i(\mathbf{v}^+(s,x)) \ds.
\end{align}
We seek to write the differences of exponentials in terms of differences of $h_i$. To this end, by the fundamental theorem of calculus applied to the mapping
\[
r \mapsto e^{-\int_r^t h_i(\mathbf{u}^+(\xi,x))\dxi} \cdot e^{-\int_s^r h_i(\mathbf{v}^+(\xi,x))\dxi},
\]
we may write for each $0\leq s\leq t$:
\begin{align}
&e^{-\int_s^t h_i(\mathbf{u}^+(\xi,x))\,\dxi} - e^{-\int_s^t h_i (\mathbf{v}^+ (\xi,x))\dxi} \nonumber\\
&\quad= -\int_s^t \left( h_i(\mathbf{u}^+(r,x))-h_i(\mathbf{v}^+(r,x)) \right) e^{-\int_r^t h_i(\mathbf{u}^+(\xi,x))\dxi} e^{-\int_s^r h_i(\mathbf{v}^+(\xi,x))\dxi} \,\dd r.
\end{align}
Substituting this identity into the first and third terms of Equation~\eqref{eq:lemma:contraction_k_bounds_1.-1}, changing the order of integration using Fubini's theorem, and recalling the Duhamel representation of $k_i[\mathbf{v}]$, we obtain
\begin{align}\label{eq:lemma:contraction_k_bounds_1.0}
K_i(t,x) &= \int_0^t e^{-\int_s^t h_i(\mathbf{u}^+(\xi,x))\dxi} \left( g_i(\mathbf{u}^+(s,x))-g_i(\mathbf{v}^+(s,x)) \right) \ds \nonumber \\
&\quad - \int_0^t e^{-\int_s^t h_i(\mathbf{u}^+(\xi,x))\dxi} \left( h_i(\mathbf{u}^+(s,x)) - h_i(\mathbf{v}^+(s,x)) \right) k_i[ \mathbf{v} ](s,x) \ds.
\end{align}

Since $\exp(-\int h_i(\mathbf{u}^+)ds)\leq 1$ and $\exp(-\int h_i(\mathbf{v}^+)ds)\leq 1$, we apply Minkowski's inequality to Equation~\eqref{eq:lemma:contraction_k_bounds_1.0} to obtain the estimate
    \begin{align}\label{eq:contraction_k_bounds_1.1}
        \norm{K_i(t,\cdot)}_{L^1(\T^d)} &\leq \int_0^t \norm{ (g_i(\mathbf{u}^+) - g_i(\mathbf{v}^+))(s,\cdot)}_{L^1(\T^d)} \ds \nonumber \\
        &\quad + \int_0^t \norm{ (h_i(\mathbf{u}^+) - h_i(\mathbf{v}^+))(s,\cdot) \, k_i[\mathbf v](s,\cdot)}_{L^1(\T^d)} \ds
    \end{align}
We now seek to write the difference $g_i(\mathbf{u}^+) - g_i(\mathbf{v}^+)$ in terms of $\mathbf{u}^+ - \mathbf{v}^+$ (and thus, in terms of $\mathbf{u}-\mathbf{v}$). To this end, we again use the fundamental theorem of calculus applied to the mapping
\[
\xi \mapsto g_i( (1-\xi) \mathbf{v}^+ + \xi \mathbf{u}^+ )
\]
we may write for almost every $(t,x)$
\[
g_i( \mathbf{u}^+) - g_i(\mathbf{v}^+) = \int_0^1 \grad_z g_i ( (1-\xi) \mathbf{v}^+ + \xi \mathbf{u}^+ ) \cdot \left( \mathbf{u}^+ - \mathbf{v}^+ \right) \dxi .
\]
Thus, we obtain the following pointwise estimate via H{\"o}lder's inequality on $\mathbb{R}^n$:
\[
\abs{g_i(\mathbf{u}^+) - g_i(\mathbf{v}^+)} \leq \abs{\mathbf{u} - \mathbf{v}}_1 \int_0 ^1 \abs{ \grad_z g_i (\, (1-\xi) \mathbf{v}^+ + \xi \mathbf{u}^+ \,)}_\infty  \dxi ,
\]
Since $\abs{\mathbf{u}^+-\mathbf{v}^+}_1\leq \abs{\mathbf{u}-\mathbf{v}}_1$, and since $0 \leq (1 - \xi) \abs{\mathbf{u}^+}_1 + \xi \abs{\mathbf{v}^+}_1 \leq \abs{\mathbf{u}}_1 + \abs{\mathbf{v}}_1$, using Estimate~\eqref{eq:g_prime_bound_1} paired with the inequality $(a + b)^{\alpha_i} \leq 2^{\alpha_i} ( a^{\alpha_i} + b^{\alpha_i} )$, $a,b,\alpha_i \geq 0$, yields
\begin{align}
    \abs{g_i(\mathbf{u}^+) - g_i(\mathbf{v}^+)} &\leq A_i \abs{\mathbf{u}-\mathbf{v}}_1 \int_0^1 \left(  1 + (\abs{\mathbf{u}}_1 + \abs{\mathbf{v}}_1)^{\alpha_i} \right) \dxi \nonumber \\
    &\leq A_i \abs{\mathbf{u} - \mathbf{v}}_1 \left( 1 + 2^{\alpha_i} (\abs{\mathbf{u}}_1^{\alpha_i} + \abs{\mathbf{v}}_1^{\alpha_i}) \right) \nonumber \\
    &\leq A_i 2^{\alpha_i} \abs{\mathbf{u}-\mathbf{v}}_1 \left( 1 + \abs{\mathbf{u}}_1^{\alpha_i} + \abs{\mathbf{v}}_1^{\alpha_i} \right).
\end{align}
Consequently, by H{\"o}lder's inequality with $q=p/(p-1)$, there holds
\begin{align}
    \norm{g_i(\mathbf{u}^+(t,\cdot)) - g_i(\mathbf{v}^+(t,\cdot))}_{L^1(\T^d)} &\leq A_i 2^{\alpha_i} \norm{\abs{\mathbf{u}-\mathbf{v}}_1 \left( 1 + \abs{\mathbf{u}}_1^{\alpha_i} + \abs{\mathbf{v}}_1^{\alpha_i} \right)}_{L^1(\T^d)} \nonumber \\
    &\leq A_i 2^{\alpha_i} \norm{\left( 1 + \abs{\mathbf{u}}_1^{\alpha_i} + \abs{\mathbf{v}}_1^{\alpha_i} \right)}_{L^q(\T^d)} \norm{\abs{\mathbf{u}-\mathbf{v}}_1}_{L^p(\T^d)} \nonumber \\
    \leq A_i 2^{\alpha_i}& \left( L^{d(1-1/p)} + \norm{\abs{\mathbf{u}}_1^{\alpha_i}}_{L^q(\T^d)} + \norm{\abs{\mathbf{v}}_1^{\alpha_i}}_{L^q(\T^d)}\right)  \norm{\abs{\mathbf{u}-\mathbf{v}}_1}_{L^p(\T^d)}
\end{align}
By Minkowski's inequality,
\begin{align*}
\norm{\abs{\mathbf{u}-\mathbf{v}}_1}_{L^p(\T^d)} \leq n \norm{\mathbf{u} - \mathbf{v}}_{X_T^p}.  
\end{align*}
Then, since $\alpha_i + 1 \leq p$, there holds
\[
q\, \alpha_i = \frac{p \,\alpha_i}{p-1} \leq p,
\]
and so
\begin{align}\label{eq:contraction_k_bounds_1.3}
    \norm{\abs{\mathbf{u}}_1^{\alpha_i}}_{L^q(\T^d)} = \left(
\int_{\T^d} \abs{\mathbf{u}}_1^{q\alpha_i}\dx
\right)^{1/q} &\leq L^{d(1/q-\alpha_i/p)}
\norm{\abs{\mathbf{u}}_1}_{L^p(\mathbb T^d)}^{\alpha_i} \leq L^{d(1/q-\alpha_i/p)} n^{\alpha_i}R^{\alpha_i}.
\end{align}
An identical estimate holds for $\abs{\mathbf{v}}_1^{\alpha_i}$, and so we obtain the final estimate for almost every $t$:
\begin{align}\label{eq:contraction_k_bounds_1.5}
    \norm{g_i(\mathbf{u}^+(t,\cdot))-g_i(\mathbf{v}^+(t,\cdot))}_{L^1(\T^d)} \leq C_{i,R} \norm{\mathbf{u} - \mathbf{v}}_{X_T^p},
\end{align}
where $C_{i,R}>0$ depends on structural quantities but remains independent of $T$. 

\medskip

For the second term on the right-hand side of Inequality~\eqref{eq:contraction_k_bounds_1.1}, we use a similar approach. First, we apply H{\"o}lder's inequality in space:
\begin{align}\label{eq:contraction_k_bounds_1.6}
\norm{ (h_i(\mathbf{u}^+) - h_i(\mathbf{v}^+)) \, k_i[\mathbf v] }_{L^1(\T^d)} &\leq \norm{ h_i(\mathbf{u}^+) - h_i(\mathbf{v}^+)}_{L^{r_i}(\T^d)}\norm{ k_i[\mathbf v]}_{L^{\sigma_i}(\T^d)} \nonumber \\
&\leq C_i \left( 1 + T ( 1 + R^{\gamma_i}) \right) \norm{ h_i(\mathbf{u}^+) - h_i(\mathbf{v}^+)}_{L^{r_i}(\T^d)},
\end{align}
where $\sigma_i>1$ is fixed such that the conditions of Assumption~\ref{assume:exponent_conditions} are satisfied, so that we may apply Estimate~\eqref{eq:apriori_k_bound_2} of Lemma~\ref{lemma:apriori_k_bounds} to control the $L^{\sigma_i}$-norm of $k_i[\mathbf{v}]$. We denote by $r_i := \sigma_i/(\sigma_i-1)<\infty$ the H{\"o}lder conjugate of $\sigma_i$ for convenience. 

\medskip

For the remaining $h$-difference term, we use the fundamental theorem of calculus and Estimate~\eqref{eq:h_prime_bound_1} exactly as in the previous step to obtain for almost every $(t,x)$:
\begin{align}
    \abs{h_i(\mathbf{u}^+) - h_i(\mathbf{v}^+)} &\leq A_i 2^{\beta_i} \abs{\mathbf{u} - \mathbf{v}}_1 \left( 1 + \abs{\mathbf{u}}_1^{\beta_i} + \abs{\mathbf{v}}_1^{\beta_i} \right), \quad \beta_i \geq 0.
\end{align}
Note that if $\beta_i=0$, the result is immediate (i.e., the term $1 + \abs{\mathbf{u}}_1^{\beta_i} + \abs{\mathbf{v}}_1^{\beta_i} = 3$ is bounded). We therefore focus on the case where $\beta_i>0$. We apply H{\"o}lder's inequality in space once more to obtain
\begin{align}
    \norm{ h_i(\mathbf{u}^+) - h_i(\mathbf{v}^+)}_{L^{r_i}(\T^d)} &\leq A_i 2^{\beta_i} \norm{\abs{\mathbf{u} - \mathbf{v}}_1 \left( 1 + \abs{\mathbf{u}}_1^{\beta_i} + \abs{\mathbf{v}}_1^{\beta_i} \right)}_{L^{r_i}(\T^d)} \nonumber \\
    &\leq A_i 2^{\beta_i} \norm{1 + \abs{\mathbf{u}}_1^{\beta_i} + \abs{\mathbf{v}}_1^{\beta_i}}_{L^q(\T^d)} \norm{\abs{\mathbf{u} - \mathbf{v}}_1}_{L^p(\T^d)} \nonumber \\
    &\leq A_i 2^{\beta_i} n \left( L^{d/q} + \norm{\abs{\mathbf{u}}_1^{\beta_i} }_{L^q(\T^d)} + \norm{\abs{\mathbf{v}}_1^{\beta_i} }_{L^q(\T^d)} \right) \norm{\mathbf{u}-\mathbf{v}}_{X_T^p} 
\end{align}
where we choose $q$ such that
\[
\frac{1}{r_i} = \frac1p + \frac1q.
\]
Using Estimate~\eqref{exponent:s_cond_2}, we find that there holds
\[
\frac{1}{r_i} - \frac1p = 1-\frac1{\sigma_i}-\frac1p \geq \frac{\beta_i}{p} \quad \Longrightarrow \quad \beta_i q \leq \frac{pq}{r_i} - q = p,
\]
and thus we may estimate as done in Estimate~\eqref{eq:contraction_k_bounds_1.3} to obtain:
\begin{align}
    \norm{\abs{\mathbf{u}}_1^{\beta_i}}_{L^q(\T^d)} = \left( \int_{\T^d} \abs{\mathbf{u}}_1^{q \beta_i} \right)^{1/q} \leq  L^{d(1/q-\beta_i/p)} n^{\beta_i} R^{\beta_i}.
\end{align}
An identical estimate holds for $\abs{\mathbf{v}}_1^{\beta_i}$, and so there exists a  (possibly larger) constant $C_{i,R}>0$, independent of $T$, such that for almost every $t \in (0,T)$
\[
\norm{h_i(\mathbf{u}^+ (t,\cdot)) - h_i(\mathbf{v}^+(t,\cdot))}_{L^{r_i}(\T^d)} \leq C_{i,R} \norm{\mathbf{u} - \mathbf{v}}_{X_T^p}.
\]
Combined with Estimate~\eqref{eq:contraction_k_bounds_1.6}, we obtain
\begin{align}\label{eq:contraction_k_bounds_1.7}
    \norm{\left(h_i(\mathbf{u}^+)-h_i(\mathbf{v}^+)\right)k_i[\mathbf v]
}_{L^1(\mathbb T^d)} \leq
C_i \left( 1 + T ( 1 + (nR)^{\gamma_i}) \right) \, C_{i,R} \, \norm{\mathbf{u} - \mathbf{v}}_{X_T^p}.
\end{align}
Hence, we use Estimates~\eqref{eq:contraction_k_bounds_1.5} and~\eqref{eq:contraction_k_bounds_1.7} to find that Estimate~\eqref{eq:contraction_k_bounds_1.1} becomes
\begin{align*}
    \norm{K_i(t,\cdot)}_{L^1(\T^d)} &\leq C_{i,R} \left[ 1 + C_i \left( 1 + T ( 1 + (nR)^{\gamma_i}) \right) \right] \int_0^t \norm{\mathbf{u}(s,\cdot) - \mathbf{v}(s,\cdot)}_{L^p(\T^d)} \ds \\
    & \leq C_{i,R} \, \left[ 1 + C_i \left( 1 + T ( 1 + (nR)^{\gamma_i}) \right) \right]\, t \, \norm{\mathbf{u} - \mathbf{v}}_{L^\infty(0,T; L^p(\T^d))} \\
    &\leq C_{i,R} \, \left[ 1 + C_i \left( 1 + T ( 1 + (nR)^{\gamma_i}) \right) \right]\, t \, \norm{\mathbf u - \mathbf v}_{X_T^p}.
\end{align*}
Finally, taking the supremum over $t \in (0,T)$ above yields the final Estimate~\eqref{eq:contraction_k_bounds}.
\end{proof}

\subsection{Construction of the fixed point in \texorpdfstring{$X_T^p$ and maximal continuation}{}}

We now use Lemmas~\ref{lemma:apriori_k_bounds}--\ref{lemma:contraction_k_bounds} to show that the mild-form map for $\mathbf u$ satisfies the criteria of the Banach fixed point theorem in $X_T^p$.

\medskip

To this end, fix $D_i>0$ for each $i=1,\ldots,n$. Then, given $\mathbf u \in B_R(T)$ and $k_i[ \mathbf{u} ]$ defined via the Duhamel Formula~\eqref{eq:k_map_duhamel_form}, define the operator $\mathcal{T} \mathbf{u}$ component-wise by
\begin{align}\label{eq:u_map_duhamel_form_componentwise}
    \left( \mathcal{T} \mathbf{u} \right)_i := S_i(t)\, u_{i0} + \int_0 ^t S_i(t-s) \, \grad \cdot \left( u_i^+ \grad ( \Phi_i[ \mathbf k ] (s)) \right) \ds ,
\end{align}
where $\Phi_i [ \mathbf k ]$ is the nonlocal potential driven by the spatial maps $\mathbf k := (k_1, \ldots, k_n)$:
\begin{align}\label{eq:special_phi_def}
    \Phi_i [ \mathbf k ] := \sum_{j=1}^n W_{ij} * k_j, \quad i = 1,\ldots,n ,
\end{align}
and $S_i(t) := e^{D_i \Delta t}$ is the heat semigroup on $\mathbb{T}^d$. We refer to a fixed point of $\mathcal{T}$, i.e., $ \left( \mathcal T \mathbf u \right)_i = u_i$ for each $i=1,\ldots,n$, as a \textit{mild solution} of system~\eqref{eq:main_model_modified}.

\begin{lemma}[Ball maps into itself]\label{lemma:Ball_into_itself}
Fix $d\geq1$ and $D_i>0$, $i=1,\ldots,n$. Fix $R>0$, $T\in(0,1]$, and $\mathbf u \in B_R(T)$. Assume $\sigma_i>1$ and $p\geq2$ are fixed such that the conditions of Assumption~\ref{assume:exponent_conditions} are satisfied. Assume also that Assumption~\eqref{assume:g_h_regularity_and_growth} and Condition~\eqref{assume:initial_data_Lp} hold. 

\medskip

Then, there exists $C_R>0$, independent of $T$, such that
\begin{align}\label{eq:Ball_into_itself_est_1}
    \norm{\mathcal{T} \mathbf u}_{X_T^p} \leq \max_{1 \leq i \leq n} \norm{u_{i0}}_{L^p(\T^d)} + 2 C_{p,d,D} \, C_R \, T^{1/2} \, R,
\end{align}
where $C_{p,d,D} := \max_i\{ C_{p,d,D_i} \}>0$ is the constant appearing in the regularising property Equation~\eqref{eq:regularizing_property_estimate}.

\medskip
In particular, if $R$ satisfies the condition
\begin{align}\label{lemma:Ball_into_itself_est_2}
    R \geq \max\left\{ 1, 2 \max_{1 \leq i \leq n} \norm{u_{i0}}_{L^p(\T^d)} \right\},
\end{align}
then $\mathcal{T} ( B_R(T) ) \subset B_R(T)$ for $T>0$ sufficiently small.
\end{lemma}
\begin{proof}
 We assume without loss of generality that $R\geq1$. For each $i=1,\ldots,n$, the regulasizing property given by Relation \eqref{eq:regularizing_property_estimate} yields the estimate
\begin{align}\label{eq:lemma:Ball_into_itself_1.1}
    \norm{( \mathcal{T} \mathbf u )_i(t,\cdot)}_{L^p(\T^d)} \leq \norm{u_{i0}}_{L^p(\T^d)} + C_{p,d,D_i} \int_0^t (t-s)^{-1/2} \norm{u_i^+ (s,\cdot) \grad \Phi_i [ \mathbf k ] (s,\cdot)}_{L^p(\T^d)} \ds .
\end{align}
By Minkowski's inequality and Young's convolution inequality, there holds for
\[
R \geq \max \{ 1, 2 \max_i \{ \norm{u_{i0}}_{L^p(\T^d)} \} \}
\]
that $nR\geq1$, so that $(nR)^{\gamma_i}\leq (nR)^{\gamma_{\textup{max}}}$ and thus
\[
\norm{\grad \Phi_i [ \mathbf k] (t,\cdot)}_{L^\infty(\T^d)} \leq \sum_{j=1}^n \norm{\grad W_{ij}}_{L^\infty (\T^d )} \norm{k_j[ \mathbf{u} ](t,\cdot)}_{L^1(\T^d)} \leq n \, \omega_{1,\infty} \,C_{\rm max} \left( 1 + T( 1 + (nR)^{\gamma_{\rm max}}) \right),
\]
where we have used Estimate~\eqref{eq:apriori_k_bound_1} of Lemma~\ref{lemma:apriori_k_bounds} to control each $k_j[ \mathbf{u} ]$, the constant $\omega_{1,\infty}>0$ is as introduced in Equation~\eqref{const:W1infty_bound}, and
\[
C_{\rm max} := \max_i C_i, \qquad \gamma_{\rm max} := \max_i \gamma_i ,
\]
for the constants $C_i$ obtained in Lemma~\ref{lemma:apriori_k_bounds}.

Thus, by H{\"o}lder's inequality we obtain the estimate
\begin{align}\label{eq:lemma:Ball_into_itself_1.3}
\norm{u_i^+ (s,\cdot) \grad \Phi_i [ \mathbf k ] (s,\cdot)}_{L^p(\T^d)} \leq \norm{\grad \Phi_i [ \mathbf k ] (s,\cdot)}_{L^\infty(\T^d)} \norm{u_i (s,\cdot)}_{L^p(\T^d)} \leq C_{R,T} R,
\end{align}
where
\[
C_{R,T} := n \, \omega_{1,\infty} \, C_{\rm max} \left( 1 + T( 1 + (nR)^{\gamma_{\rm max}}) \right) \leq n \, \omega_{1,\infty} \, C_{\rm max} \left( 2 + (nR)^{\gamma_{\rm max}} \right) =: C_R,
\]
and so Estimate~\eqref{eq:lemma:Ball_into_itself_1.1} becomes
\begin{align}
    \norm{( \mathcal{T} \mathbf u )_i(t,\cdot)}_{L^p(\T^d)} \leq \norm{u_{i0}}_{L^p(\T^d)} + 2 C_{p,d,D_i} \, C_R \, t^{1/2} \, R,
\end{align}
Taking the supremum over $t \in (0,T)$, following by the maximum over $i=1,\ldots,n$ yields Estimate~\eqref{eq:Ball_into_itself_est_1}. 

\medskip

Finally, choosing $R$ such that Condition~\eqref{lemma:Ball_into_itself_est_2} holds, we may then choose $T\in(0,1)$ small enough so that $C_{p,d,D_i} \, C_R\, T^{1/2} \leq \frac{1}{4}$ to conclude~$\mathcal{T} ( B_R(T) ) \subset B_R(T)$. 
\end{proof}

\begin{lemma}[Difference estimate \& contraction property]\label{lemma:contraction_u_estimate}
    Fix $d\geq1$ and $D_i>0$, $i=1,\ldots,n$. Fix $R>0$. Assume $\sigma_i>1$ and $p\geq2$ are fixed such that the conditions of Assumption~\ref{assume:exponent_conditions} are satisfied. Assume also that Assumption~\eqref{assume:g_h_regularity_and_growth} and Condition~\eqref{assume:initial_data_Lp} hold. Let $\mathbf u, \mathbf v \in B_R(T)$. Then, there exists $\tilde C_R > 0$, independent of $T$, such that
    \begin{align}\label{eq:lemma:contraction_u_estimate_1}
        \norm{\mathcal T \mathbf u - \mathcal T \mathbf v}_{X_T^p} \leq \widetilde{C}_R \, T^{1/2} \norm{\mathbf u - \mathbf v}_{X_T^p} .
    \end{align}
    In particular, $\mathcal T: B_R(T) \mapsto B_R(T)$ is a contraction for $T\in(0,1]$ sufficiently small.
\end{lemma}
\begin{proof}
For each $i=1,\ldots,n$ we set $U_i = u_i^+ - v_i^+$ and $K_i = k_i [ \mathbf{u} ] - k_i [ \mathbf{v} ]$. Denote by $\mathbf K := (K_1, \ldots, K_n)$, and denote by $\mathbf k_{\mathbf v} := ( k_1 [\mathbf{v}], \ldots, k_n [\mathbf{v}])$ to indicate its dependence on $\mathbf{v}$. 

\medskip

For each $i=1,\ldots,n$, we then write for each $t \in (0,T)$
    \begin{align}\label{eq:lemma:contraction_k_bounds_1.-2}
        ( \mathcal T \mathbf u )_i (t) - ( \mathcal T \mathbf v )_i (t) &= \int_0 ^t S_i (t-s) \grad \cdot \left( U_i(s) \grad \Phi_i [ \mathbf k_{\mathbf v} ] (s)  \right) \ds \nonumber \\
        &\quad + \int_0 ^t S_i(t-s) \grad \cdot \left( u_i^+(s) \grad (\Phi_i [ \mathbf K ] (s) ) \right) \ds.
    \end{align}
We estimate the two terms on the right-hand side of Equation~\eqref{eq:lemma:contraction_k_bounds_1.-2} separately. 

\medskip

For the first term, we use the regularizing property given by Relation~\eqref{eq:regularizing_property_estimate} followed by Estimate~\eqref{eq:lemma:Ball_into_itself_1.3} as follows:
\begin{align}\label{eq:lemma:contraction_k_bounds_1.2}
    \norm{\int_0 ^t S_i (t-s) \grad \cdot \left( U_i(s) \grad \Phi_i [ \mathbf k_{\mathbf v} ] (s)  \right) \ds}_{L^p(\T^d)} &\leq \int_0^t \norm{S_i (t-s) \grad \cdot \left( U_i(s) \grad \Phi_i [ \mathbf k_{\mathbf v} ] (s)  \right)}_{L^p(\T^d)}\ds  \nonumber \\
    &\leq C_{p,d,D_i} \int_0^t (t-s)^{-1/2} \norm{U_i(s) \grad \Phi_i [ \mathbf k_{\mathbf v} ] (s)}_{L^p(\T^d)} \ds \nonumber \\
    &\leq C_{p,d,D_i} C_{R,T} \int_0 ^t (t-s)^{-1/2} \norm{U_i(s)}_{L^p(\T^d)} \ds \nonumber \\
    &\leq 2 C_{p,d,D_i} C_{R} \, t^{1/2} \norm{\mathbf u - \mathbf v}_{X_T^p},
\end{align}
where $C_R>0$ as obtained in Lemma~\ref{lemma:Ball_into_itself} is independent of $T$.

\medskip

For the second term on the right-hand side of Equation~\eqref{eq:lemma:contraction_k_bounds_1.-2}, we use Young's inequality along with Estimate~\eqref{eq:contraction_k_bounds} of Lemma~\ref{lemma:contraction_k_bounds} to write:
\begin{align}
    \norm{\grad (\Phi_i [ \mathbf K ] (s, \cdot) )}_{L^\infty(\T^d)} &\leq \sum_{j=1}^n \norm{\grad W_{ij}}_{L^\infty(\T^d)} \norm{K_j(s)}_{L^1(\T^d)} \nonumber \\
    &\leq \overline C_R \, T\, \norm{\mathbf u - \mathbf v}_{X_T^p} ,
\end{align}
where we define
\[
\overline C_R := n \, \omega_{1,\infty}\,\max_{j} \left\{ C_{j,R} \left[ 1 + C_j (2 + (nR)^{\gamma_j}) \right] \right\}.
\]
Hence, paired with the regularising property of Relation~\eqref{eq:regularizing_property_estimate} and H{\"o}lder's inequality, we find 
\begin{align}
    &\norm{\int_0 ^t S_i(t-s) \grad \cdot \left( u_i^+(s) \grad (\Phi_i [ \mathbf K ] (s) ) \right) \ds}_{L^p(\T^d)} \nonumber \\
    &\leq C_{p,d,D_i} \int_0^t (t-s)^{-1/2} \norm{ u_i^+(s) \grad (\Phi_i [ \mathbf K ] (s) }_{L^p(\T^d)} \ds \nonumber \\
    &\leq C_{p,d,D_i} \int_0^t (t-s)^{-1/2} \norm{ u_i^+(s) }_{L^p(\T^d)} \norm{\grad (\Phi_i [ \mathbf K ] (s) }_{L^\infty(\T^d)} \ds \nonumber \\
    &\leq C_{p,d,D_i} R \, \overline C_R \, T\, \norm{\mathbf u - \mathbf v}_{X_T^p} \int_0^t (t-s)^{-1/2} \ds \nonumber \\
    &\leq 2 C_{p,d,D_i} R \, \overline C_R \,\norm{\mathbf u - \mathbf v}_{X_T^p} \, t^{1/2}  .
\end{align}
Combining this estimate with Estimate~\eqref{eq:lemma:contraction_k_bounds_1.2}, taking the supremum over $t \in (0,T)$, and the maximum over $i=1,\ldots,n$, we obtain the final Esimate~\eqref{eq:lemma:contraction_u_estimate_1} with
\[
\widetilde{C}_R := 2 \max_{i} C_{p,d,D_{i}}  (C_{i,R} + R \overline C_R ) .
\]
\end{proof}

We are now prepared to prove the local existence of a mild solution to the modified system~\eqref{eq:main_model_modified}.

\begin{theorem}[Local existence]\label{theorem:local_existence_1}
Fix $d\geq1$, $D_i>0$, $i=1,\ldots,n$. Assume $\sigma_i>1$ and $p\geq2$ are fixed such that the conditions of Assumption~\ref{assume:exponent_conditions} are satisfied. Assume also that Assumption~\eqref{assume:g_h_regularity_and_growth} and Condition~\eqref{assume:initial_data_Lp} hold.

\medskip

Then, there exists a time $T>0$ such that system~\eqref{eq:main_model_modified} admits a unique mild solution $\mathbf u \in X_T^p$. Moreover, for each $i$, the spatial maps $k_i$ satisfy the Duhamel formula~\eqref{eq:k_map_duhamel_form} and $k_i \in  C( [0,T] ; L^{\sigma_i}(\T^d) )$.
\end{theorem}
\begin{proof}
We consider the nonlinear map $\mathcal T \mathbf u$ as defined in Equation~\eqref{eq:u_map_duhamel_form_componentwise} acting on $X_T^p$. Choose the radius $R \geq \max\{ 1, 2\max_{i} \norm{u_{i0}}_{L^p(\T^d)} \}$. By Lemma~\ref{lemma:Ball_into_itself}, $\mathcal{T}$ maps $B_R(T)$ into itself for $T$ sufficiently small. By Lemma~\ref{lemma:contraction_u_estimate} (and choosing $T$ smaller if necessary), $\mathcal T$ is a contraction on $B_R(T)$. 

\medskip

Banach's fixed point theorem yields a unique fixed point $\mathbf u \in B_R(T)$. Defining $k_i = k_i[ \mathbf{u} ]$ componentwise according to the Duhamel Formula~\eqref{eq:k_map_duhamel_form} yields a mild solution to problem~\eqref{eq:main_model_modified}. The bounds on each $k_i$ in $L^\infty(0,T; L^{\sigma_i}(\T^d))$ then follow from Lemma~\ref{lemma:apriori_k_bounds}.

\medskip

To obtain continuity of each $k_i(t,\cdot)$ in $L^{\sigma_i}(\T^d)$, we use the Duhamel formula~\eqref{eq:k_map_duhamel_form}. First note that since $\mathbf{u} \in B_R(T)$, we have $\norm{\abs{u^+}_1}_{L^\infty(0,T; L^p(\T^d)} \leq nR$. The growth bounds~\eqref{eq:g_bound_1}-\eqref{eq:h_bound_1}, together with $\sigma_i \gamma_i \leq p$ and $\eta_i\leq p$, yield
\[
g_i(\mathbf{u}^+) \in L^\infty(0,T; L^{\sigma_i}(\T^d) ) \subset L^1(0,T; L^1(\T^d)).
\]
and
\[
h_i(\mathbf{u}^+) \in L^\infty(0,T; L^{1}(\T^d) ) \subset L^1(0,T; L^1(\T^d)),
\]
respectively. Hence for almost every $x \in \T^d$, the function
\[
t \mapsto \int_0^t h_i(\mathbf{u}^+ (s, x) )\ds 
\]
is continuous. 

\medskip

We now control separately the initial and integral terms appearing in the Duhamel Formula~\eqref{eq:k_map_duhamel_form} for each $k_i$. To this end, for $0\leq s\leq t\leq T$, we introduce the function
\begin{align}\label{eq:E_h_int_form}
    E_i(t,s,x) := e^{-\int_s^t h_i(\mathbf{u}^+(\xi,x))\,\dxi }.
\end{align}
so that the Duhamel formula may be written as
\[
k_i(t,x) = k_{i0}(x) E_i(t,0,x) + \int_0^t E_i(t,s,x) g_i( \mathbf{u}^+ (s,x) ) \ds .
\]
For $t \in [0,T]$, let $\{ t_m \}_{m\geq1} \subset [0,T]$ be a sequence of times such that $t_m \to t$ as $m \to \infty$.

\medskip

For the first term, for almost every $x \in \T^d$ there holds
\[
E_i(t_m, 0, x) \to E_i(t,0,x) \quad \text{ as }\quad m \to \infty,
\]
since the indefinite integral of an $L^1(0,T)$-function is continuous. Moreover, since $h_i \geq 0$, there holds $0 \leq E_i(t,s,x) \leq 1$, and so
\[
\abs{k_{i0}(x) \left( E_i(t_m,0,x) - E_i(t,0,x) \right) } \leq 2 \abs{k_{i0}(x)}.
\]
By Lebesgue's dominated convergence theorem, since $k_{i0} \in L^{\sigma_i}(\T^d)$ it follows that
\[
\norm{k_{i0} (x) \left( E_i(t_m,0,x) - E_i(t,0,x) \right) }_{L^{\sigma_i}(\T^d)} \to 0 \quad \text{ as } \quad m \to \infty.
\]

\medskip

We now consider the second term of the Duhamel formula. First define
\[
I_i(t,x) := \int_0^t E_i(t,s,x)\, g_i(\mathbf{u}^+(s,x)) \ds, \qquad t\in[0,T].
\]
Since the upper limit of integration depends on $t$, it is convenient to rewrite each integral over the same fixed interval $[0,T]$. Namely,

\begin{align}\label{eq:I_indicator_representation}
I_i(t,x) = \int_0^T \mathbf 1_{[0,t]}(s)\, E_i(t,s,x)\, g_i(\mathbf{u}^+(s,x)) \ds.
\end{align}
Here, $\mathbf 1_{[0,t]}$ denotes the indicator function of the interval $[0,t]$. This reformulation is useful because it allows one to compare $I_i(t_m)$ and $I_i(t)$ under the same interval. Using Representation~\eqref{eq:I_indicator_representation}, we write
\begin{align}\label{eq:I_difference_indicator}
I_i(t_m,x)-I_i(t,x) &= \int_0^T \left[ \mathbf 1_{[0,t_m]}(s)E_i(t_m,s,x) - \mathbf 1_{[0,t]}(s)E_i(t,s,x) \right] g_i(\mathbf{u}^+(s,x)) \ds.
\end{align}
For almost every $s\in(0,T)$, namely for every $s\neq t$, there holds $\mathbf 1_{[0,t_m]}(s) \longrightarrow \mathbf 1_{[0,t]}(s)$ as $m\to\infty$. Moreover, whenever $s<t$, there is $m_0$ such that $s<t_m$ for all $m\geq m_0$. For almost every $x\in\T^d$, the mapping
\[
r\mapsto\int_0^r h_i(\mathbf{u}^+(\xi,x))\dxi
\]
is continuous, and therefore, whenever $s<t$,
\[
E_i(t_m,s,x) = e^{-\int_s^{t_m}h_i(\mathbf{u}^+(\xi,x))\dxi} \longrightarrow e^{-\int_s^t h_i(\mathbf{u}^+(\xi,x))\dxi} = E_i(t,s,x)
\]
as $m\to\infty$ for almost every $(s,x)\in(0,T)\times\T^d$. Consequently,
\begin{align}\label{eq:I_integrand_pointwise_convergence}
\mathbf 1_{[0,t_m]}(s)E_i(t_m,s,x) \longrightarrow \mathbf 1_{[0,t]}(s)E_i(t,s,x)
\end{align}
for almost every $(s,x)\in(0,T)\times\T^d$. Since $h_i\geq0$, whenever $0\leq s\leq r\leq T$ there holds
\[
0\leq E_i(r,s,x)\leq1.
\]
Hence
\begin{align}\label{eq:I_integrand_domination}
&\abs{ \left[ \mathbf 1_{[0,t_m]}(s)E_i(t_m,s,x) - \mathbf 1_{[0,t]}(s)E_i(t,s,x) \right] g_i(\mathbf{u}^+(s,x)) } \leq 2\abs{g_i(\mathbf{u}^+(s,x))}. 
\end{align}
For almost every fixed $s\in(0,T)$, Estimates~\eqref{eq:I_integrand_pointwise_convergence}--\eqref{eq:I_integrand_domination} and the dominated convergence theorem in the spatial variable imply
\[
\norm{ \left[ \mathbf 1_{[0,t_m]}(s)E_i(t_m,s) - \mathbf 1_{[0,t]}(s)E_i(t,s) \right] g_i(\mathbf{u}^+(s)) }_{L^{\sigma_i}(\T^d)} \longrightarrow0.
\]
On the other hand,
\[
\norm{ \left[ \mathbf 1_{[0,t_m]}(s)E_i(t_m,s) - \mathbf 1_{[0,t]}(s)E_i(t,s) \right] g_i(\mathbf{u}^+(s)) }_{L^{\sigma_i}(\T^d)} \leq 2\norm{g_i(\mathbf{u}^+(s))}_{L^{\sigma_i}(\T^d)}.
\]
Since $g_i(\mathbf{u}^+) \in L^1(0,T;L^{\sigma_i}(\T^d))$, the right-hand side is integrable over $(0,T)$. Therefore, applying Minkowski's inequality to Equation~\eqref{eq:I_difference_indicator} and then the dominated convergence theorem in the time variable gives
\begin{align*}
\norm{I_i(t_m)-I_i(t)}_{L^{\sigma_i}(\T^d)} &\leq \int_0^T \norm{ \left[ \mathbf 1_{[0,t_m]}(s)E_i(t_m,s) - \mathbf 1_{[0,t]}(s)E_i(t,s) \right] g_i(\mathbf{u}^+(s)) }_{L^{\sigma_i}(\T^d)} \ds\\
&\longrightarrow0 \qquad\text{as }m\to\infty.
\end{align*}
Thus, $I_i(t_m)\longrightarrow I_i(t)$ in $L^{\sigma_i}(\T^d)$ as $m \to \infty$. Together with the convergence of the first term appearing in the Duhamel formula, the continuity of $k_i(t,\cdot)$ in $L^{\sigma_i}(\T^d)$ follows.
\end{proof}

\medskip

We now recall a standard result, allowing one to extend a local solution to a maximally defined one, see, e.g., \cite[Ch. 7 Sec. 7.1.2]{lunardi1995analytic}.
\begin{proposition}[Continuation of local mild solutions]
\label{prop:mild_solution_continuation}
Let
\[
\mathcal X := \left(L^p(\T^d)\right)^n \times \prod_{i=1}^n L^{\sigma_i}(\T^d),
\]
and suppose that the local mild-solution problem for System~\eqref{eq:main_model_modified} has the following properties:
\begin{enumerate}
    \item For every admissible initial state $U_0=(\mathbf u_0,\mathbf k_0)\in\mathcal X$, there exists a unique local mild solution.
\item For every $R>0$, there exists $\tau_R\in(0,1]$ such that every admissible initial state satisfying $\norm{U_0}_{\mathcal X}\leq R$ generates a mild solution on at least $[0,\tau_R]$.
\item The system is invariant under time translation, and local mild solutions are unique in the local solution class.
\end{enumerate}

Then every local mild solution extends uniquely to a maximal solution
\[
U\in C([0,T_{\max});\mathcal X)
\]
for some $T_{\max}\in(0,\infty]$. Moreover,
\[
T_{\max}<\infty
\quad\Longrightarrow\quad
\limsup_{t\uparrow T_{\max}}
\norm{U(t)}_{\mathcal X}
=
\infty.
\]
Equivalently, if
\[
\sup_{0\leq t<T_{\max}}
\norm{U(t)}_{\mathcal X}
<\infty,
\]
then $T_{\max} = +\infty$. 
\end{proposition}
\begin{proof}
Without loss of generality, we may assume that $R\geq1$. Local existence and uniqueness allow compatible local solutions to be joined, producing a unique maximal mild solution on an interval $[0,T_{\max})$. Suppose that $T_{\max}<\infty$ and that
\[
\sup_{0\leq t<T_{\max}}\norm{U(t)}_{\mathcal X}\leq R
\]
for some $R\geq1$. By the uniform local-existence property, there exists $\tau_R>0$ such that the problem with initial state $U(t_0)$ admits a unique mild solution for at least time $\tau_R$, uniformly with respect to $t_0<T_{\max}$. Choose $t_0<T_{\max}$ sufficiently close to $T_{\max}$ that
\[
t_0+\tau_R>T_{\max}.
\]
Restarting the problem at $t_0$ produces a solution on
$[t_0,t_0+\tau_R]$. By local uniqueness, this solution agrees with the
original solution on their common interval and therefore extends it
beyond $T_{\max}$. This contradicts maximality. Hence
\[
\limsup_{t\uparrow T_{\max}}\norm{U(t)}_{\mathcal X}=\infty
\]
whenever $T_{\max}<\infty$.
\end{proof}

\subsection{Weak regularity and nonnegativity}\label{subsec:weak_and_positive}

We now establish that the mild solution is, in fact, the unique nonnegative weak solution. This will follow from two key propositions, Proposition~\ref{prop:linear_divergence_energy_regularity} and Proposition~\ref{prop:bounded_drift_nonnegativity} below, as well as some further estimates on the spatial maps $k_i$. This step uses only the regularity Assumption~\ref{assume:W1infty_kernels} on the nonlocal kernels. Importantly, once nonnegativity is established, we guarantee that the solution obtained to the modified system~\eqref{eq:main_model_modified} is, in fact, a solution to the original unmodified system~\eqref{eq:main_model_unmodified}.

\medskip

To this end, we first provide the following Proposition, which will yield a weak solution when we choose $\mathbf{F} := u_i^+\grad\Phi_i$, where $\Phi_i$ is defined in Equation~\eqref{eq:special_phi_def}. The result is somewhat standard; see, e.g.,~\cite[Sec. 7.1.2]{Evans1997}. We include its proof for completeness in Appendix~\ref{sec:appendix_1}.

\begin{proposition}[$L^2$-regularity of the divergence-forced heat equation]
\label{prop:linear_divergence_energy_regularity}
Let $D>0$, let
\[
u_0\in L^2(\mathbb T^d), \qquad \mathbf{F}\in \left( L^2(0,T;L^2(\mathbb T^d)) \right)^d,
\]
and suppose that $u$ satisfies the mild equation
\begin{align}\label{eq:linear_divergence_mild}
u(t) = e^{Dt\Delta}u_0 + \int_0^t e^{D(t-s)\Delta}\nabla\cdot \mathbf{F}(s) \ds. 
\end{align}
Then in fact
\[
u \in C([0,T];L^2(\mathbb T^d)) \cap L^2(0,T;H^1(\mathbb T^d)), \qquad \partial_tu \in L^2(0,T;H^{-1}(\mathbb T^d)).
\]
Moreover, $u(0)=u_0$ in $L^2(\mathbb T^d)$, and $u$ satisfies
\begin{align}\label{eq:linear_divergence_weak_form}
\left\langle \partial_tu(t),\varphi \right\rangle + D \int_{\mathbb T^d} \nabla u(t,x)\cdot\nabla\varphi(x) \dx = - \int_{\mathbb T^d} \mathbf{F}(t,x)\cdot\nabla\varphi(x) \dx
\end{align}
for every $\varphi\in H^1(\mathbb T^d)$ and for almost every $t\in(0,T)$, where $\langle \cdot, \cdot \rangle$ denotes the dual pairing between $H^{-1}(\T^d)$ and $H^1(\T^d)$. Finally, there also holds
\begin{align}\label{eq:linear_divergence_energy_bound}
\sup_{0\leq t\leq T} \norm{u(t)}_{L^2(\mathbb T^d)}^2 + D \int_0^T \norm{\nabla u(t)}_{L^2(\mathbb T^d)}^2 \dt \leq \norm{u_0}_{L^2(\mathbb T^d)}^2 + \frac{1}{D} \norm{\mathbf{F}}_{L^2(0,T;L^2(\mathbb T^d))}^2. 
\end{align}
\end{proposition}
\begin{remark}
    Whenever $u(0,x) = u_0 \in L^2(\T^d)$ and $u$ satisfies Equation~\eqref{eq:linear_divergence_weak_form}, we call $u$ a \textit{weak solution} of the (linear) problem
    \begin{align}
    \begin{cases}
           \partial_t u = D \Delta u + \grad \cdot \mathbf{F} ,\qquad  t > 0,\quad  x \in \T^d, \nonumber \cr
        u(0,x) = u_0 \qquad\qquad\qquad\qquad x \in \T^d.     
    \end{cases}
    \end{align}
\end{remark}

We will also use the following nonnegativity result for a divergence-form problem with bounded potentials. The proof is again somewhat standard, and so we include its proof in Appendix~\ref{sec:appendix_1}.

\begin{proposition}[Nonnegativity for bounded-potential equations] \label{prop:bounded_drift_nonnegativity}
Let $D>0$ and let
\[
\mathbf b\in \left( L^\infty(Q_T) \right)^d.
\]
Suppose that
\[
u\in C([0,T];L^2(\mathbb T^d)) \cap L^2(0,T;H^1(\mathbb T^d)), \qquad \partial_tu\in L^2(0,T;H^{-1}(\mathbb T^d)),
\]
satisfies
\begin{align}
\left\langle \partial_tu(t),\varphi \right\rangle + D\int_{\mathbb T^d} \nabla u(t,x)\cdot\nabla\varphi(x) \dx = - \int_{\mathbb T^d} u(t,x)\,\mathbf b(t,x)\cdot\nabla\varphi(x) \dx \label{eq:bounded_drift_weak_form}
\end{align}
for every $\varphi\in H^1(\mathbb T^d)$ and for almost every
$t\in(0,T)$. If $u(0,\cdot)=u_0\geq0$ almost everywhere on $\mathbb T^d$, then
\[
u(t,x)\geq0
\]
for almost every $(t,x)\in Q_T$.
\end{proposition}

Our goal in this section is to obtain sufficient criteria on the mild solution obtained so that we may apply Propositions~\ref{prop:linear_divergence_energy_regularity} and~\ref{prop:bounded_drift_nonnegativity} to show that the local mild solution obtained is a nonnegative local weak solution.

\medskip

To this end, recall that $k_i \in C( [0,T] ; L^{\sigma_i}(\T^d)) \subset C( [0,T] ; L^1(\T^d))$ for each $i=1,\ldots,n$. Since $W_{ij} \in W^{1,\infty}(\T^d)$ under Assumption~\ref{assume:W1infty_kernels}, we may define
\begin{align}\label{eq:bf_b_definition}
    \mathbf{b}_i(t,x) := \grad \Phi_i (t,x) = \sum_{j=1}^n ( \grad W_{ij} ) * k_j (t,x) .
\end{align}
By Young's convolution inequality, the map $f \mapsto (\grad W_{ij} ) * f$ is a bounded linear operator from $L^1(\T^d)$ into $L^\infty(\T^d)$. Thus, for a sequence $\{ t_m \}_{m\geq1} \subset (0,T)$ such that $t_m \to t$ as $m \to \infty$, there holds
\begin{align}
    \norm{\mathbf{b}_i (t_m,\cdot) - \mathbf{b}_i (t,\cdot)}_{L^\infty(\T^d)} &\leq \sum_{j=1}^n \norm{ ( \grad W_{ij} ) * ( k_j (t_m, \cdot) - k_j(t,\cdot))}_{L^\infty(\T^d)} \nonumber \\
    &\leq \sum_{j=1}^n \norm{\grad W_{ij}}_{L^\infty(\T^d)} \norm{k_j(t_m,\cdot) - k_j (t,\cdot)}_{L^1(\T^d)}.
\end{align}
By the continuity of $k_i(t,\cdot)$ in $L^1(\T^d)$, we conclude that
\begin{align}\label{eq:grad_phi_estimate_CL1}
    \mathbf{b}_i = \grad \Phi_i \in  \left( C( [0,T] ; L^\infty( \T^d ) ) \right)^d.
\end{align}
Moreover, there holds
\begin{align}\label{eq:bf_b_bound}
\sup_{0 \leq t \leq T} \norm{\mathbf{b}_i (t,\cdot)}_{L^\infty(\T^d)} \leq \sum_{j=1}^n \norm{\grad W_{ij} }_{L^\infty(\T^d)} \norm{k_j}_{C( [0,T] ; L^1(\T^d) )}.
\end{align}
Since $u_i \in C( [0,T] ; L^p(\T^d))$ for some $p \geq 2$, paired with Equation~\eqref{eq:grad_phi_estimate_CL1}, we conclude that
\[
u_i^+ \mathbf{b}_i \in \left( C( [0,T] ; L^p(\T^d) ) \right)^d.
\]
Indeed, this follows immediately by writing the difference as
\[
u_i^+ (t) \mathbf{b}_i (t) - u_i^+ (s) \mathbf{b}_i (s) = \left[ u_i^+(t) - u_i^+(s) \right] \mathbf{b}_i (t)  + \left[\mathbf{b}_i(t) - \mathbf{b}_i(s) \right] u_i^+(s)
\]
and applying H{\"o}lder's inequality. Note that in this step, we require that $u_i^+ \in C( [0,T] ; L^p(\T^d))$ from the mild formulation; mere boundedness is insufficient to employ the argument above.

\subsection{Existence of local weak solution}

We are now prepared to show that the unique mild solution obtained is in fact a unique, local weak solution.

\begin{theorem}[Existence of a nonnegative local weak solution] \label{theorem:local_weak_solution}
Suppose that Theorem~\ref{theorem:local_existence_1} holds, and let $(\mathbf u,\mathbf k)$ be the corresponding local mild solution defined over $[0,T]$ solving the modified system~\eqref{eq:main_model_modified}. Then, for each $i=1,\ldots,n$,
\begin{align}
u_i &\in C([0,T];L^2(\mathbb T^d)) \cap L^2(0,T;H^1(\mathbb T^d)), \\
\partial_t u_i &\in L^2(0,T;H^{-1}(\mathbb T^d)).
\end{align}
Moreover, defining $\mathbf b_i$ as in Equation~\eqref{eq:bf_b_definition}, the function $u_i$ satisfies
\begin{align}
\left\langle \partial_tu_i(t),\varphi \right\rangle + D_i \int_{\mathbb T^d} \nabla u_i(t,x)\cdot\nabla\varphi(x) \dx = - \int_{\mathbb T^d} u_i^+(t,x)\, \mathbf b_i(t,x)\cdot\nabla\varphi(x) \dx \label{eq:local_nonlinear_weak_form}
\end{align}
for every $\varphi\in H^1(\mathbb T^d)$ and for almost every
$t\in(0,T)$.

\medskip

If $u_{i0}\geq0$ almost everywhere on $\mathbb T^d$, then
\[
u_i(t,x)\geq0
\]
for almost every $(t,x)\in Q_T$. Consequently,
\[
u_i^+=u_i
\]
almost everywhere, and $(\mathbf u,\mathbf k)$ is a local weak solution
of the original, unmodified system~\eqref{eq:main_model_unmodified}.
\end{theorem}
\begin{proof}
We first note that by the local mild-existence theorem, we already have that $u_i\in C([0,T];L^p(\mathbb T^d))$ and $k_j\in C([0,T];L^1(\mathbb T^d))$ for every $j=1,\ldots,n$. In particular, as argued in subsection~\ref{subsec:weak_and_positive}, there holds $u_i^+ \mathbf b_i \in C([0,T]; L^p(\T^d)^d)$ for each $i=1,\ldots,n$.

\medskip

Since $p\geq2$ and $\mathbb T^d$ has finite measure, we know that $u_{i0}\in L^2(\mathbb T^d)$ and $u_i^+\mathbf b_i \in L^2(0,T;L^2(\mathbb T^d)^d)$ componentwise. The mild representation of $u_i$ may therefore be written as
\begin{align}
u_i(t) = e^{D_it\Delta}u_{i0} + \int_0^t e^{D_i(t-s)\Delta} \nabla\cdot \left( u_i^+(s)\, \mathbf b_i(s) \right) \ds.
\end{align}
Applying Proposition~\ref{prop:linear_divergence_energy_regularity} with
\[
F=u_i^+\mathbf b_i
\]
gives
\[
u_i \in C([0,T];L^2(\mathbb T^d)) \cap L^2(0,T;H^1(\mathbb T^d)), \qquad \partial_tu_i \in L^2(0,T;H^{-1}(\mathbb T^d)),
\]
together with the weak formulation
\eqref{eq:local_nonlinear_weak_form}.

\medskip

We now prove nonnegativity. To apply Proposition~\ref{prop:bounded_drift_nonnegativity}, we first define the modified drift component
\[
\widetilde{\mathbf b}_i(t,x):=\mathbf1_{\{u_i(t,x)>0\}}\mathbf b_i(t,x).
\]
Since $\mathbf b_i\in (L^\infty(Q_T))^d$, we have $\widetilde{\mathbf b}_i\in (L^\infty(Q_T))^d$. Moreover, $u_i^+\mathbf b_i=u_i\widetilde{\mathbf b}_i$, and hence the preceding weak formulation may be written as
\[
\left\langle\partial_tu_i(t),\varphi\right\rangle+D_i\int_{\T^d}\nabla u_i(t,x)\cdot\nabla\varphi(x)\dx=-\int_{\T^d}u_i(t,x)\widetilde{\mathbf b}_i(t,x)\cdot\nabla\varphi(x)\dx.
\]
Since $u_{i0}\geq0$, Proposition~\ref{prop:bounded_drift_nonnegativity} implies that $u_i\geq0$ almost everywhere on $Q_T$. Consequently, $u_i^+=u_i$ almost everywhere, and the weak formulation reduces to Equation~\eqref{eq:local_nonlinear_weak_form}. Since this conclusion holds for every species, we also have $\mathbf u^+=\mathbf u$, so the modified spatial-map equations coincide with those of the original system~\eqref{eq:main_model_unmodified}.
\end{proof}

\subsection{Proof of Theorem~\ref{thm:main_theorem_1}}

We are now prepared to prove Theorem~\ref{thm:main_theorem_1}.
\begin{proof}[Proof of Theorem~\ref{thm:main_theorem_1}]
Under the assumptions of the theorem statement, the existence of a unique local mild solution for some small time $T\in(0,1]$ follows from Theorem~\ref{theorem:local_existence_1}. It remains to prove the maximality of the mild solution.

\medskip

To this end, we apply the previous proposition. The hypotheses of Proposition~\ref{prop:mild_solution_continuation} follow from Lemmas~\ref{lemma:Ball_into_itself} and \ref{lemma:contraction_u_estimate}. Indeed, for initial data satisfying
\[
\max_i\norm{u_{i0}}_{L^p}\leq M_u, \qquad \max_i\norm{k_{i0}}_{L^{\sigma_i}}\leq M_k,
\]
we may choose $R = \max \{1, 2M_u \}$. The constants in the two fixed-point estimates then depend only on $M_u$, $M_k$, and the fixed structural parameters. Consequently, the time $T\in(0,1]$ required for ball invariance and contraction may be chosen uniformly over all initial states satisfying these bounds. The system is autonomous, and uniqueness holds in the local mild-solution class. Proposition~\ref{prop:mild_solution_continuation} therefore gives the maximal solution and the continuation alternative \eqref{eq:continuation_alternative}. Finally, Theorem~\ref{theorem:local_weak_solution} establishes the nonnegativity and weak regularity of the maximal mild solution on every interval $[0,T]$ with $T<T_{\max}$.

To establish uniqueness within the class of weak solutions, suppose that $(\mathbf u,\mathbf k)$ is another nonnegative weak solution satisfying $\mathbf u\in X_T^p$ and $k_i\in C([0,T];L^{\sigma_i}(\T^d))$, with the spatial-map equations holding in the distributional sense in time. Defining $\mathbf b_i:=\sum_{j=1}^n\nabla W_{ij}*k_j$, we have $u_i\mathbf b_i\in C([0,T];L^p(\T^d)^d)$. Proposition~\ref{prop:linear_divergence_energy_regularity}, together with uniqueness for the homogeneous heat equation, therefore shows that each $u_i$ satisfies the mild representation~\eqref{eq:u_map_duhamel_form_componentwise}. Moreover, the spatial-map equations yield the Duhamel representation~\eqref{eq:k_map_duhamel_form} for almost every $x\in\T^d$. Consequently, $(\mathbf u,\mathbf k)$ satisfies the same fixed-point formulation as the solution constructed above. Local uniqueness follows from Lemma~\ref{lemma:contraction_u_estimate}, and uniqueness on the entire common existence interval follows by continuation. This completes the proof.
\end{proof}

\section{Classical regularity}

In this section, we use the stronger Assumption~\ref{assume:W2infty_kernels} on the kernels, in addition to bounded intial data $u_{i0}, k_{i0} \in L^\infty(\T^d)$, to establish the existence of nonnegative classical solutions. We first show that with the higher-regularity kernels, the maximal weak solution obtained in Theorem~\ref{thm:main_theorem_1} enjoys $H^2$-spatial regularity. We then establish $L^\infty$-bounds over the maximal interval of existence, which allows us to show that the spatial maps $k_i$ inherit the regularity of the input function $u_i$, without imposing any growth restrictions on the functions $g_i$, $h_i$. We conclude with a bootstrap procedure to establish the existence of classical solutions.

\subsection{\texorpdfstring{$H^2$-}{}regularity}

We first use standard parabolic theory to improve the regularity properties of the mild solution obtained in Theorem~\ref{theorem:local_existence_1}. Under Assumption~\ref{assume:W2infty_kernels}, we may expand the right-hand side of the nonlinear heat equation and use the added regularity of the weak solution to improve the regularity to $H^2(\T^d)$. 
\begin{theorem}\label{thm:H2_regularity}
    Suppose that Theorem~\ref{theorem:local_existence_1} holds so that a local mild solution $\mathbf u$ solving System~\eqref{eq:main_model_modified} exists. Suppose, in addition, that Assumption~\ref{assume:W2infty_kernels} holds, and that $\grad u_{i0} \in L^2(\T^d)$. Then there in fact holds
\begin{align}\label{eq:H_2_inclusion}
u_i \in H^1(0,T; L^2(\T^d) ) \cap L^2(0,T; H^2(\T^d)) \cap C([0,T]; H^1(\T^d)).
\end{align}
\end{theorem}
\begin{proof}
    We have already shown that under the assumptions of the theorem, $\mathbf b_i \in L^\infty(Q_T)$, as shown at the end of the proof of Theorem~\ref{theorem:local_weak_solution}. Since $W_{ij} \in W^{2,\infty}(\T^d)$, we additionally have that
    \[
\grad \cdot \mathbf b_i = \sum_{j=1}^n ( \Delta W_{ij} ) * k_j \in L^\infty( Q_T ) .
    \]
Thus, since $\grad u_i \in L^2(0,T ; L^2(\T^d))$ by Theorem~\ref{theorem:local_weak_solution}, $\grad u_i \cdot \mathbf b_i \in L^2(0,T ; L^2(\T^d) )$ and $u_i \grad \cdot \mathbf b_i \in L^2(0,T; L^2(\T^d))$. Consequently,
\[
\partial_t u_i - D_i \Delta u_i = \grad \cdot( u_i \mathbf b_i ) \in L^2(0,T; L^2(\T^d) ).
\]
Thus, assuming that $u_{i0} \in H^1(\T^d)$, by the theory of parabolic equations (see, e.g., \cite[Sec. 7.1.3 Thm. 5]{Evans1997}), the conclusion of the theorem follows.
\end{proof}
\begin{remark}
    If we do not assume additional integrability of $\grad u_{i0}$, the same result holds on the open interval, i.e., for any $0<\tau<T$ fixed, there holds
    \[
u_i \in H^1(\tau,T; L^2(\T^d) ) \cap L^2(\tau,T; H^2(\T^d)) \cap C([\tau,T]; H^1(\T^d)).
    \] 
\end{remark}

\subsection{\texorpdfstring{$L^\infty$-}{}bounds on \texorpdfstring{$[0,T_{\textup{max}})$}{}}

We next establish an $L^\infty$-bound over $[0,T_{\rm max})$ for the density $u_i$. The significance is that from the arguments used in Section~\ref{sec:maximal_mild_and_weak_solutions}, we cannot take $p \to +\infty$ directly. This is because the coefficients appearing in the use of Gr{\"o}nwall's lemma depend critically on $p$. The utility is in estimating compositions $g_i(u_i)$, $h_i(u_i)$: without knowing that the input is bounded, one must either argue via finite cutoff, or else impose additional boundedness criteria on derivatives of the functions $g_i$, $h_i$.

Instead, we can upgrade to an $L^\infty$-bound using the semigroup representation once the exponent is chosen larger than the spatial dimension. We exploit the fact that the weak solution obtained in Section~\ref{sec:maximal_mild_and_weak_solutions} retains the regularity inherited from its mild formulation. In particular, although we have shown the existence of a nonnegative weak solution in the $L^2$-sense, it remains the maximal mild solution constructed, i.e., for the exponent $p$ identified there holds $u_i \in C([0,T]; L^p(\T^d))$ for every $T < T_{\textup{max}}$. 

\medskip

For the remainder of the classical-regularity argument, we assume that the initial data are bounded. Since $\T^d$ has finite measure, this implies that $u_{i0}\in L^p(\T^d)$ for every finite $p\geq1$. Moreover, once the growth exponents appearing in Assumption~\ref{assume:g_h_regularity_and_growth} are fixed, the conditions of Assumption~\ref{assume:exponent_conditions} may be satisfied by choosing the integrability exponents sufficiently large. We therefore fix an admissible exponent $p$ satisfying
\begin{align}\label{eq:Linfty_choice_p}
    p_d>d.
\end{align}
The maximal mild solution is understood with respect to this choice of $p$. In particular, for every $T<T_{\rm max}$,
\begin{align*}
\sup_{0\leq t\leq T}\norm{u_i(t,\cdot)}_{L^{p_d}(\T^d)}<\infty, \qquad i=1,\ldots,n.
\end{align*}

We will also use the following modified version of the regularising Property~\eqref{eq:regularizing_property_estimate} introduced previously:
\begin{align}\label{eq:regularizing_property_estimate_v2}
\norm{S_i(t)\grad\cdot F}_{L^\infty(\T^d)} \leq C_{p,d,D_i,T} t^{-\frac12-\frac{d}{2p}} \norm{F}_{L^p(\T^d)}, \qquad 0<t\leq T.
\end{align}
Notice that at $p=p_d$, the exponent of $t$ satisfies
\begin{align}\label{eq:Linfty_integrability_condition}
\nu_{d} :=\frac12+\frac{d}{2p_d}<1
\end{align}
precisely because of Condition~\eqref{eq:Linfty_choice_p}.

\medskip

We are now prepared to prove the main theorem of this section.

\begin{theorem}[$L^\infty$-bounds over maximal interval of existence]\label{theorem:finite_horizon_Linfty}
Suppose that Theorem~\ref{thm:main_theorem_1} holds for some admissible exponent $p_d>d$. Suppose, in addition, that
\[
u_{i0}\in L^\infty(\T^d), \qquad i=1,\ldots,n.
\]
Then, for every $T<T_{\rm max}$ and every $i=1,\ldots,n$, there holds
\begin{align}\label{eq:finite_horizon_Linfty_conclusion}
u_i\in L^\infty(Q_T).
\end{align}
More precisely, for every $T<T_{\rm max}$ there exists a finite constant $C_{i,T}>0$ such that
\begin{align}\label{eq:finite_horizon_Linfty_bound}
\sup_{0\leq t\leq T}\norm{u_i(t,\cdot)}_{L^\infty(\T^d)} \leq C_{i,T}.
\end{align}
\end{theorem}
\begin{remark}
The constant $C_{i,T}$ in Estimate~\eqref{eq:finite_horizon_Linfty_bound} is allowed to depend on $T$ and need not remain bounded as $T\uparrow T_{\rm max}$.
\end{remark}

\begin{proof}
Fix $T<T_{\rm max}$ and $1 \leq i\leq n$. We first obtain a uniform bound on the nonlocal term $\mathbf b_i$ over $[0,T]$, where $\mathbf{b}_i$ is as defined in Equation~\eqref{eq:bf_b_definition}. As found in Estimate~\eqref{eq:bf_b_bound}, we may define
\begin{align}\label{eq:finite_horizon_b_bound}
A_{i,T} := \sup_{0\leq t\leq T} \norm{\mathbf b_i(t,\cdot)}_{L^\infty(\T^d)} <\infty.
\end{align}
Similarly, by the continuity of the maximal mild solution in $L^p(\T^d)$, we define
\begin{align}\label{eq:finite_horizon_u_Lp_constant}
M_{i,p,T} := \sup_{0\leq t\leq T} \norm{u_i(t,\cdot)}_{L^p(\T^d)} <\infty.
\end{align}

\medskip

Since the solution has already been shown to be nonnegative, it satisfies the original unmodified System~\eqref{eq:main_model_unmodified}, and its mild representation may be written as
\begin{align}\label{eq:mild_formula_for_Linfty}
u_i(t) = S_i(t)u_{i0} + \int_0^t S_i(t-s) \grad\cdot \left( u_i(s)\mathbf b_i(s) \right) \ds.
\end{align}
For $t\in(0,T]$, we estimate the two terms on the right-hand side of Equation~\eqref{eq:mild_formula_for_Linfty} separately.

\medskip

Since the heat semigroup is a contraction on $L^\infty(\T^d)$, there holds
\begin{align}\label{eq:Linfty_initial_term}
\norm{S_i(t)u_{i0}}_{L^\infty(\T^d)} \leq \norm{u_{i0}}_{L^\infty(\T^d)}.
\end{align}
For the integral term, we apply the regularising Property~\eqref{eq:regularizing_property_estimate_v2} followed by H{\"o}lder's inequality to obtain
\begin{align}\label{eq:Linfty_Duhamel_estimate}
&\norm{ \int_0^t S_i(t-s) \grad\cdot \left( u_i(s)\mathbf b_i(s) \right) \ds }_{L^\infty(\T^d)} \nonumber\\
&\quad\leq C_{p,d,D_i,T} \int_0^t (t-s)^{-\frac12-\frac{d}{2p}} \norm{ u_i(s)\mathbf b_i(s) }_{L^p(\T^d)} \ds \nonumber\\
&\quad\leq C_{p,d,D_i,T} \int_0^t (t-s)^{-\frac12-\frac{d}{2p}} \norm{u_i(s)}_{L^p(\T^d)} \norm{\mathbf b_i(s)}_{L^\infty(\T^d)} \ds \nonumber\\
&\quad\leq C_{p,d,D_i,T} M_{i,p,T}A_{i,T} \int_0^t (t-s)^{-\frac12-\frac{d}{2p}} \ds.
\end{align}
By Condition~\eqref{eq:Linfty_choice_p}, Inequality~\eqref{eq:Linfty_integrability_condition} holds at $p=p_d$, and hence the time singularity in Estimate~\eqref{eq:Linfty_Duhamel_estimate} is integrable at $p=p_d$. More precisely,
\begin{align}\label{eq:Linfty_time_integral}
\int_0^t (t-s)^{-\nu_d} \ds = \frac{ t^{1-\nu_d} }{ 1- \nu_d } \leq \frac{ T^{1-\nu_d} }{1- \nu_d } < \infty.
\end{align}
Combining Estimates~\eqref{eq:Linfty_initial_term}--\eqref{eq:Linfty_time_integral} with the mild representation~\eqref{eq:mild_formula_for_Linfty}, we conclude that for every $t\in(0,T]$,
\begin{align}\label{eq:Linfty_explicit_bound}
\norm{u_i(t,\cdot)}_{L^\infty(\T^d)} &\leq \norm{u_{i0}}_{L^\infty(\T^d)} + \frac{ C_{p,d,D_i,T} }{1 - \nu_d } T^{1-\nu_d } M_{i,p,T}A_{i,T}.
\end{align}
The right-hand side is finite and independent of $t\in(0,T]$. Since $u_{i0}\in L^\infty(\T^d)$, the same bound also controls the value at $t=0$ after enlarging the constant if necessary. This proves Inclusion~\ref{eq:finite_horizon_Linfty_conclusion}, and Estimate~\eqref{eq:finite_horizon_Linfty_bound} follows.
\end{proof}

\medskip

\begin{remark}
The identification of the maximal mild solution as a nonnegative weak solution preserves the regularity $u_i\in C([0,T];L^p(\T^d))$. It is precisely this regularity, with $p=p_d>d$, that ensures integrability of the singular kernel $(t-s)^{-\nu_d}$ in the proof of Theorem~\ref{theorem:finite_horizon_Linfty}. We emphasise that the resulting $L^\infty$-bound holds for every fixed $T<T_{\rm max}$, but may diverge as $T\uparrow T_{\rm max}$.
\end{remark}

\begin{remark}
Although Theorem~\ref{theorem:finite_horizon_Linfty} is placed in the section where we assume the stronger kernel regularity of Assumption~\ref{assume:W2infty_kernels}, its proof uses only Assumption~\ref{assume:W1infty_kernels}. Indeed, the only estimate on the nonlocal drift required above is the finite-horizon Bound~\eqref{eq:finite_horizon_b_bound}. The stronger $W^{2,\infty}$ regularity will be used in the preceding $H^2$-estimate and in the subsequent classical-regularity argument.
\end{remark}

\medskip

For later use, the $L^\infty$-estimate for $\mathbf u(t,x)$ immediately yields a corresponding finite-horizon bound for each spatial map. Indeed, fix $T<T_{\rm max}$ and denote
\[
R_{T} := \max_i \{ \norm{u_i}_{L^\infty(Q_T)} \}.
\]
Since the solution is nonnegative, the Duhamel formula~\eqref{eq:k_map_duhamel_form} and the nonnegativity of $h_i$ give, for almost every $x\in\T^d$ and every $t\in[0,T]$,
\begin{align}\label{eq:k_Linfty_from_u_Linfty}
0\leq k_i(t,x) &\leq k_{i0}(x) + \int_0^t g_i(\mathbf{u}(s,x))\ds \nonumber\\
&\leq k_{i0}(x) + T \sup_{\mathbf{z} \in [0,R_{T}]^n}g_i(\mathbf{z}).
\end{align}
Consequently, whenever $k_{i0}\in L^\infty(\T^d)$,
\begin{align}\label{eq:k_finite_horizon_Linfty}
\norm{k_i}_{L^\infty(Q_T)} \leq \norm{k_{i0}}_{L^\infty(\T^d)} + T \sup_{\mathbf{z} \in [0,R_{T}]^n}g_i (\mathbf{z}) <\infty.
\end{align}
Thus, for bounded initial data, for every $T<T_{\rm max}$ there holds
\[
u_i,k_i\in L^\infty(Q_T), \qquad i=1,\ldots,n.
\]

\subsection{Inherited regularity for the spatial map}

We next establish a general regularity property of the mapping
\begin{align}\label{eq:k_map_duhamel_form_nopositive}
    k[\mathbf{u}](t,x) := k_{0} (x) \, e^{- \int_0^t h( \mathbf{u}( \xi,x)) \dxi} + \int_0^t e^{- \int_s^t h( \mathbf{u}( \xi,x)) \dxi} \, g( \mathbf{u}(s,x) )  \ds \, 
\end{align}
inherited from nonnegative inputs $\mathbf{u}$ such that $u_i \in L^1(0,T;H^m(\T^d)) \cap L^\infty(Q_T)$, which will be used repeatedly in the subsequent bootstrap argument. The result is independent of the model in the sense that it states: whenever the input $u$ to the spatial-map equation is nonnegative, bounded, and possesses Sobolev regularity in space, the solution $k$ inherits the same Sobolev regularity, provided the initial spatial map has the corresponding regularity.

\medskip

We first recall the following standard Sobolev product and composition estimates. Let $m\geq0$ be an integer. There exists a constant $C_m>0$ such that, whenever $f,g\in H^m(\T^d)\cap L^\infty(\T^d)$, there holds
\begin{align}\label{eq:Sobolev_product_estimate}
\norm{fg}_{H^m(\T^d)} \leq C_m\left( \norm{f}_{L^\infty(\T^d)}\norm{g}_{H^m(\T^d)} + \norm{g}_{L^\infty(\T^d)}\norm{f}_{H^m(\T^d)} \right).
\end{align}
Moreover, if $\mathbf{v} = (v_1,\ldots,v_n)$ with $v_i\geq0$ is such that $v_i\in H^m(\T^d)\cap L^\infty(\T^d)$ with $\max_i \{ \norm{v_i}_{L^\infty(\T^d)}\}\leq R$, then
\begin{align}\label{eq:Sobolev_composition_estimate}
\norm{F(\mathbf{v})}_{H^m(\T^d)} \leq C_{F,m,R} \left( 1+\sum_{j=1}^n\norm{v_j}_{H^m(\T^d)} \right).
\end{align}
The constant $C_{F,m,R}$ depends only on $d,m,R,\T^d$ and the quantities
\[
\max_{\abs{\alpha}\leq m+1} \sup_{\mathbf{z} \in [0,R]^n} \abs{D^\alpha F(\mathbf{z})},
\]
where $\alpha$ is a multi-index of order $n$. In particular, no global boundedness assumption on the derivatives of $F$ (i.e., over $[0,\infty)^n$) is required. 

\medskip

We now apply these properties to the spatial-map equation.

\begin{proposition}[Inherited Sobolev regularity of the spatial map]\label{prop:inherited_regular_k}
Fix an integer $m\geq0$ and a finite time $T>0$. Suppose that $\mathbf{u}\geq0$ with $u_i\in L^1(0,T;H^m(\T^d)) \cap L^\infty(Q_T)$ for $i=1,\ldots,n$. Suppose further that $k_0\in H^m(\T^d)\cap L^\infty(\T^d)$ with $k_0\geq0$, and that
\[
g,h\in C^{m+1}([0,\infty)^n), \qquad g(\mathbf{z}),h(\mathbf{z})\geq0, \quad \mathbf{z}\in[0,\infty)^n.
\]
Let $k$ be the unique solution of
\begin{align}\label{eq:generic_spatial_map_ODE}
\partial_t k=g(\mathbf{u})-h(\mathbf{u})k, \qquad k(0,\cdot)=k_0,
\end{align}
defined almost everywhere by the Duhamel formula~\eqref{eq:k_map_duhamel_form_nopositive}. Then
\[
k\in W^{1,1}(0,T;H^m(\T^d)) \cap L^\infty(Q_T).
\]
In particular,
\begin{align}\label{eq:k_inherited_continuity}
k\in C([0,T];H^m(\T^d)).
\end{align}
More precisely, if $R_T:=\max_i \{ \norm{u_i}_{L^\infty(Q_T)} \}$, then there holds
\begin{align}\label{eq:k_generic_Linfty_bound}
\norm{k}_{L^\infty(Q_T)} \leq \norm{k_0}_{L^\infty(\T^d)} + T\sup_{\mathbf{z}\in[0,R_T]^n}g(\mathbf{z}) =:K_T,
\end{align}
and there exists a constant $C_{m,T}>0$ such that
\begin{align}\label{eq:generic_LinfHm_bound}
\sup_{0\leq t\leq T} \norm{k(t)}_{H^m(\T^d)} \leq C_{m,T}.
\end{align}
The constant $C_{m,T}$ depends on $m,d,\T^d$, $\norm{k_0}_{H^m}$, $K_T$, $R_T$, the restrictions of $g$ and $h$ and their derivatives up to order $m+1$ over $[0,R_T]$, and $\norm{u}_{L^1(0,T;H^m(\T^d))}$, but no global bounds on the derivatives of $g$ or $h$ are required.

\begin{proof}
We first note that the $L^\infty$-bound Estimate~\eqref{eq:k_generic_Linfty_bound} follow from Estimate~\eqref{eq:k_finite_horizon_Linfty} found at the end of the previous subsection, which follows directly from the boundedness of the input(s) $u_i$ over $[0,T] \times \T^d$ for any $T < T_{\textup{max}}$.

\medskip

We now prove the $H^m$-regularity of $k$. We argue directly from the Duhamel formula~\eqref{eq:k_map_duhamel_form_nopositive}. To this end, for $0\leq s\leq t\leq T$, define
\[
A(t,s,\cdot) := \int_s^t h(\mathbf{u}(\xi,\cdot))\dxi.
\]
Since each $u_i\in L^1(0,T;H^m(\T^d)) \cap L^\infty(Q_T)$, and $h\in C^{m+1}([0,\infty))$, the Sobolev composition Estimate~\eqref{eq:Sobolev_composition_estimate} gives
\[
h(\mathbf{u})\in L^1(0,T;H^m(\T^d)) \cap L^\infty(Q_T).
\]
Consequently, for every $0\leq s\leq t\leq T$, the integral defining $A(t,s)$ belongs to $H^m(\T^d)$ and satisfies
\begin{align}\label{eq:A_Hm_bound}
\norm{A(t,s)}_{H^m(\T^d)} &\leq \int_s^t \norm{h(\mathbf{u}(\xi))}_{H^m(\T^d)} \dxi \nonumber\\
&\leq C_{h,m,R_T} \int_s^t \left( 1+\sum_{i=1}^n\norm{u_i(\xi)}_{H^m(\T^d)} \right) \dxi,
\end{align}
where the constant depends on $h$, the integer $m$, and $R_T:=\max_i \{ \norm{u_i}_{L^\infty(Q_T)} \}$. If we define 
\[
M_T := T + \sum_{j=1}^n \norm{u_j}_{L^1( 0,T; H^m(\T^d))},
\]
then
\begin{align}\label{eq:unif_A_bound_1}
    \sup_{0 \leq s \leq t \leq T} \norm{A(t,s)}_{H^m(\T^d)} \leq C_{h,m,R_T}M_T.
\end{align}
Moreover,
\[
0\leq A(t,s,x) \leq T\sup_{\mathbf{z} \in [0,R_T]^n}h(\mathbf{z})
\]
for almost every $x\in\T^d$. Hence $A(t,s)\in H^m(\T^d)\cap L^\infty(\T^d)$ uniformly for $0\leq s\leq t\leq T$.

\medskip

We now apply the composition estimate once more, this time to the smooth function $F(z):=e^{-z}$. Since $A(t,s)\geq0$ and its $L^\infty$-norm is bounded uniformly for $0\leq s\leq t\leq T$, there exists a constant $C_{m,T}>0$ such that
\begin{align}\label{eq:exp_A_Hm_bound}
\norm{e^{-A(t,s)}}_{H^m(\T^d)} \leq C_{m,T} \left( 1+\norm{A(t,s)}_{H^m(\T^d)} \right).
\end{align}
Using Bound~\eqref{eq:unif_A_bound_1},
\[
\sup_{0\leq s\leq t \leq T} \norm{e^{-A(t,s)}}_{H^m(\T^d)} < \infty.
\]
Furthermore, $0<e^{-A(t,s,x)}\leq1$ almost everywhere, and therefore,
\[
e^{-A(t,s)} \in H^m(\T^d)\cap L^\infty(\T^d).
\]
Similarly, since $g\in C^{m+1}([0,\infty))$, the composition estimate gives $g(\mathbf{u})\in L^1(0,T;H^m(\T^d)) \cap L^\infty(Q_T)$, and for almost every $s\in(0,T)$,
\begin{align}\label{eq:g_u_Hm_bound_for_k}
\norm{g(\mathbf{u}(s))}_{H^m(\T^d)} \leq C_{g,m,R_T} \left( 1+\sum_{j=1}^n\norm{u_j(s)}_{H^m(\T^d)} \right).
\end{align}

\medskip

We now consider separately the two terms in the Duhamel Formula~\eqref{eq:k_map_duhamel_form_nopositive}. For the first term, using Estimate~\eqref{eq:Sobolev_product_estimate}, the bound $\norm{e^{-A(t,0)}}_{L^\infty}\leq1$,  and $k_0\in H^m(\T^d)\cap L^\infty(\T^d)$, we obtain
\begin{align}\label{eq:k_initial_Duhamel_Hm}
\norm{k_0e^{-A(t,0)}}_{H^m} &\leq C_m \left( \norm{k_0}_{H^m} \norm{e^{-A(t,0)}}_{L^\infty} + \norm{k_0}_{L^\infty} \norm{e^{-A(t,0)}}_{H^m} \right) \nonumber\\
&\leq \tilde C_{m,T} \left( 1+\norm{k_0}_{H^m} \right),
\end{align}
for some constant $\tilde C_{m,T}$ depending on $C_{m,T}$, $\norm{k_0}_{L^\infty}$, and $\sup_{0\leq t\leq T}\norm{A(t,0)}_{H^m}$. For the integral term, the same product estimate gives, for almost every $s\in(0,t)$,
\begin{align*}
\norm{ e^{-A(t,s)}g(\mathbf{u}(s)) }_{H^m} &\leq C_m \left[ \norm{e^{-A(t,s)}}_{L^\infty} \norm{g(\mathbf{u}(s))}_{H^m} + \norm{g(\mathbf{u}(s))}_{L^\infty} \norm{e^{-A(t,s)}}_{H^m} \right]. 
\end{align*}
Since $\norm{g(\mathbf{u}(s))}_{L^\infty} \leq \sup_{\mathbf{z}\in [0,R_T]^n}g(\mathbf{z})$, Estimates~\eqref{eq:A_Hm_bound}, \eqref{eq:exp_A_Hm_bound}, and~\eqref{eq:g_u_Hm_bound_for_k} imply that
\begin{align}\label{new_eq_edits_1.1}
\norm{ e^{-A(t,s)}g(\mathbf{u}(s)) }_{H^m} \leq \tilde C_{m,T} \left( 1+\sum_{i=1}^n\norm{u_i(s)}_{H^m} + \int_s^t \sum_{i=1}^n \norm{u_i(\xi)}_{H^m} \dxi \right),
\end{align}
for some (possibly different) constant $\tilde C_{m,T}$ depending on $C_{g,m,R_T}$ and $C_{h,m,R_T}$. The right-hand side of Inequality~\eqref{new_eq_edits_1.1} belongs to $L^1(0,t)$ because $u_i\in L^1(0,T;H^m(\T^d))$ for each $i$, and hence $s\mapsto e^{-A(t,s)}g(\mathbf{u}(s))$ is integrable with values in $H^m(\T^d)$, and therefore
\begin{align}\label{eq:k_Duhamel_source_Hm}
\int_0^t e^{-A(t,s)} g(\mathbf{u}(s)) \ds \in H^m(\T^d).
\end{align}

Combining Estimates~\eqref{eq:k_initial_Duhamel_Hm} and~\eqref{eq:k_Duhamel_source_Hm} with the Duhamel Formula~\eqref{eq:k_map_duhamel_form_nopositive}, we conclude that $k(t,\cdot)\in H^m(\T^d)$ for every $t\in[0,T]$. Moreover, the preceding estimates are uniform in $t\in[0,T]$, and therefore
\begin{align}\label{eq:k_Linfty_Hm_conclusion}
k\in L^\infty(0,T;H^m(\T^d))
\end{align}
and Estimate~\eqref{eq:generic_LinfHm_bound} follows.

\medskip

Finally, returning to Equation~\eqref{eq:generic_spatial_map_ODE}, the composition and product estimates above imply
\[
g(\mathbf{u}),\,h(\mathbf{u})k\in L^1(0,T;H^m(\T^d)).
\]
Consequently,
\[
\partial_t k = g(\mathbf{u})-h(\mathbf{u})k \in L^1(0,T;H^m(\T^d)).
\]
Together with Estimate~\eqref{eq:k_Linfty_Hm_conclusion}, this yields $k\in W^{1,1}(0,T;H^m(\T^d))$. By the Sobolev embedding, $W^{1,1}(0,T;H^m(\T^d)) \hookrightarrow C([0,T];H^m(\T^d))$,
and hence Inclusion~\eqref{eq:k_inherited_continuity} holds, completing the proof.
\end{proof}

\end{proposition}

\subsection{The bootstrap procedure}

We are now prepared to combine the previous regularity results in a typical bootstrap argument. The essential mechanism is the following. The $H^m$-regularity of the components of $\mathbf{u}$, together with the corresponding $L^\infty$-bound (over $[0,T_{\textup{max}})$ only), is inherited by the corresponding spatial map $k_i$ through Proposition~\ref{prop:inherited_regular_k}. The additional regularity of each component $k_i$ may then be transferred to the nonlocal drift $\mathbf b_i$ by moving spatial derivatives onto each $k_i$ inside the convolution. This improves the regularity of the right-hand side of the parabolic equation, and standard parabolic regularity then improves the regularity of the components $u_i$ by one further spatial derivative. The procedure may be repeated until the Sobolev exponent is sufficiently large to apply the Sobolev embedding theorem, and a classical solution is obtained.

\medskip

We first note the convolution property used in the iteration. Suppose that, for some integer $m\geq0$, there holds $k_j\in C([0,T];H^m(\T^d))$. Recall that $\mathbf b_i = \sum_{j=1}^n(\grad W_{ij})*k_j$.

\medskip

For every multi-index $\alpha$ satisfying $\abs{\alpha}\leq m$, differentiation of the convolution in the sense of distributions gives
\begin{align}\label{eq:bootstrap_derivative_transfer}
D^\alpha \mathbf b_i = \sum_{j=1}^n (\grad W_{ij})*D^\alpha k_j.
\end{align}
Since $\grad W_{ij}\in L^\infty(\T^d)\subset L^2(\T^d)$ and $D^\alpha k_j\in L^2(\T^d)$, the Cauchy--Schwarz inequality gives, for every $x\in\T^d$,
\begin{align*}
\abs{(\grad W_{ij})*D^\alpha k_j(x)} &\leq \left( \int_{\T^d} \abs{\grad W_{ij}(x-y)}^2\dy \right)^{1/2} \norm{D^\alpha k_j}_{L^2(\T^d)} \nonumber\\
&= \norm{\grad W_{ij}}_{L^2(\T^d)} \norm{D^\alpha k_j}_{L^2(\T^d)}.
\end{align*}
Consequently,
\[
\norm{\mathbf b_i(t)}_{W^{m,\infty}(\T^d)} \leq  \sum_{j=1}^n \norm{\grad W_{ij}}_{L^2(\T^d)} \norm{k_j(t)}_{H^m(\T^d)}.
\]
The same estimate applied to the difference $k_j(t,\cdot)-k_j(s,\cdot)$ shows that
\begin{align}\label{eq:bootstrap_b_continuity}
k_j\in C([0,T];H^m(\T^d)) \quad\Longrightarrow\quad \mathbf b_i\in C([0,T];W^{m,\infty}(\T^d)).
\end{align}

Thus, after the initial $H^2$-regularity result has been established, no additional derivatives of the kernels are required in the higher-order iteration; the derivatives in Equation~\eqref{eq:bootstrap_derivative_transfer} are transferred instead onto the spatial maps. We now establish the bootstrap.

\begin{proposition}[Higher-order bootstrap procedure]\label{prop:classical_bootstrap}
Fix $T<T_{\rm max}$ and define $N_d:=\left\lfloor\frac d2\right\rfloor+3$. Suppose that Assumption~\ref{assume:W2infty_kernels} holds and that
\[
u_{i0},k_{i0}\in H^{N_d}(\T^d)\cap L^\infty(\T^d), \qquad u_{i0},k_{i0}\geq0,
\]
for each $i=1,\ldots,n$. Suppose further that
\[
g_i,h_i\in C^{N_d+1}([0,\infty)^n), \qquad g_i,h_i\geq0 \quad \forall \mathbf{z}\in[0,\infty)^n.
\]
Then, for every $i=1,\ldots,n$,
\begin{align}
u_i &\in C([0,T];H^{N_d}(\T^d)) \cap L^2(0,T;H^{N_d+1}(\T^d)), \label{eq:bootstrap_final_u_regularity} \\ 
k_i &\in C([0,T];H^{N_d}(\T^d)).\label{eq:bootstrap_final_k_regularity}
\end{align}
Moreover,
\begin{align}\label{eq:bootstrap_time_regular_u}
\partial_tu_i \in C([0,T];H^{N_d-2}(\T^d)),
\end{align}
and
\begin{align}\label{eq:bootstrap_time_regular_k}
\partial_tk_i \in C([0,T];H^{N_d}(\T^d)).
\end{align}
Consequently, by the choice of $N_d$, the Sobolev embedding implies $u_i\in C^{1,2}([0,T]\times\T^d)$ and the solution is classical on every interval $[0,T]$ with $T<T_{\rm max}$.
\end{proposition}

\begin{proof}
Fix $T<T_{\rm max}$. By Theorem~\ref{thm:H2_regularity}, Inclusion~\eqref{eq:H_2_inclusion} holds. Moreover, Theorem~\ref{theorem:finite_horizon_Linfty} gives
\begin{align}\label{eq:bootstrap_u_Linfty}
u_i\in L^\infty(Q_T).
\end{align}
Since Inclusion~\eqref{eq:H_2_inclusion} gives $u_i \in L^2(0,T; H^2(\T^d))$, we may apply H{\"o}lder's inequality in time:
\[
\norm{u_i}_{L^1(0,T; H^2(\T^d))} = \int_0^T \norm{u_i(s,\cdot)}_{H^2(\T^d)} \ds \leq T^{1/2} \norm{u_i}_{L^2(0,T;H^2(\T^d))}.
\]
Since $T<\infty$, we conclude that $u_i\in L^1(0,T;H^2(\T^d))$. We may therefore apply Proposition~\ref{prop:inherited_regular_k} with $m=2$. Since $k_{i0}\in H^2(\T^d)\cap L^\infty(\T^d)$ and $g_i,h_i\in C^3([0,\infty)^n)$, we obtain $k_i\in C([0,T];H^2(\T^d))$. 

\medskip

Using Inclusion~\eqref{eq:bootstrap_b_continuity}, it follows that
\begin{align}\label{eq:bootstrap_initial_b_W2}
\mathbf b_i\in C([0,T];W^{2,\infty}(\T^d)).
\end{align}
For fixed $\mathbf b_i \in W^{2,\infty}(\T^d)$, define the multiplication operator $M_{\mathbf{b}_i} :H^2(\T^d) \mapsto H^2(\T^d)$ by
\[
M_{\mathbf b_i}u:=u\,\mathbf b_i.
\]
By the Liebniz rule and H{\"o}lder's inequality, $M_{\mathbf b_i}$ is bounded with estimate
\[ \norm{u_i\mathbf b_i}_{H^2} \leq C \norm{\mathbf b_i}_{W^{2,\infty}} \norm{u_i}_{H^2}
\]
for some $C>0$. Together with $u_i\in L^2(0,T;H^2)$ and Inclusion~\eqref{eq:bootstrap_initial_b_W2}, this gives $u_i\mathbf b_i \in L^2(0,T;H^2(\T^d))$, and consequently, $\grad\cdot(u_i\mathbf b_i) \in L^2(0,T;H^1(\T^d))$. Applying the standard $L^2$-parabolic regularity theorem (see, e.g., \cite[Sec. 7.1.3 Thm. 5]{Evans1997}) to
\[
\partial_tu_i-D_i\Delta u_i = \grad\cdot(u_i\mathbf b_i),
\]
with $u_{i0}\in H^2(\T^d)$ and the right-hand side belonging to $L^2(0,T;H^1(\T^d))$, yields
\begin{align}\label{eq:bootstrap_first_step}
u_i \in H^1(0,T;H^1(\T^d)) \cap L^2(0,T;H^3(\T^d)) \cap C([0,T];H^2(\T^d)).
\end{align}
Thus, after one application of the inherited spatial-map regularity and parabolic regularity, we have upgraded the original $L^2(0,T;H^2)$ regularity to continuity in $H^2$ together with one additional spatial derivative in $L^2$.

\medskip

We now iterate this argument. Suppose that for some integer $m$ satisfying $2\leq m<N_d$, there holds
\begin{align}\label{eq:bootstrap_induction_hypothesis}
u_i \in C([0,T];H^m(\T^d)) \cap L^2(0,T;H^{m+1}(\T^d)), \qquad i=1,\ldots,n.
\end{align}
The $L^\infty$-bound~\eqref{eq:bootstrap_u_Linfty} continues to hold independently of $m$. Since $T<\infty$, Estimate~\eqref{eq:bootstrap_induction_hypothesis} gives
\[
u_i\in L^1(0,T;H^{m+1}(\T^d)).
\]
Since $k_{i0}\in H^{m+1}(\T^d)\cap L^\infty(\T^d)$ and $g_i,h_i\in C^{m+2}([0,\infty)^n)$, Proposition~\ref{prop:inherited_regular_k} applied with $m+1$ gives $k_i\in C([0,T];H^{m+1}(\T^d))$. Estimate~\eqref{eq:bootstrap_b_continuity} then yields
\begin{align}\label{eq:bootstrap_b_next}
\mathbf b_i \in C([0,T];W^{m+1,\infty}(\T^d)).
\end{align}
Multiplication by a function in $W^{m+1,\infty}(\T^d)$ is bounded on $H^{m+1}(\T^d)$. Hence
\[
\norm{u_i(t)\mathbf b_i(t)}_{H^{m+1}} \leq C_m \norm{\mathbf b_i(t)}_{W^{m+1,\infty}} \norm{u_i(t)}_{H^{m+1}}
\]
for almost every $t\in(0,T)$. Combining Inclusions~\eqref{eq:bootstrap_induction_hypothesis} and~\eqref{eq:bootstrap_b_next}, we obtain $u_i\mathbf b_i \in L^2(0,T;H^{m+1}(\T^d))$, and therefore
\begin{align}\label{eq:bootstrap_rhs_next}
\grad\cdot(u_i\mathbf b_i) \in L^2(0,T;H^m(\T^d)).
\end{align}

Standard parabolic regularity, now applied with right-hand side in $L^2(0,T;H^m(\T^d))$ and initial data $u_{i0}\in H^{m+1}(\T^d)$, gives
\[
u_i \in H^1(0,T;H^m(\T^d)) \cap L^2(0,T;H^{m+2}(\T^d)) \cap C([0,T];H^{m+1}(\T^d)).
\]
This proves the induction step for $m$ to $m+1$. 

Beginning with Inclusion~\eqref{eq:bootstrap_first_step} and repeating the procedure finitely many times, we obtain Inclusion~\eqref{eq:bootstrap_final_u_regularity}. Applying Proposition~\ref{prop:inherited_regular_k} at the final order $N_d$ gives $k_i\in C([0,T];H^{N_d}(\T^d))$, which proves Inclusion~\eqref{eq:bootstrap_final_k_regularity}. 

\medskip

It remains to convert the obtained Sobolev regularity into classical regularity. Since $u_i\in C([0,T];H^{N_d}(\T^d))$ and Proposition~\ref{prop:inherited_regular_k} gives $k_i\in C([0,T];H^{N_d}(\T^d))$, the continuity properties of compositions in Sobolev spaces imply $g_i(\mathbf{u}),h_i(\mathbf{u})\in C([0,T];H^{N_d}(\T^d))$. Using the product Estimate~\eqref{eq:Sobolev_product_estimate}, we therefore obtain $h_i(\mathbf{u})k_i\in C([0,T];H^{N_d}(\T^d))$. The spatial-map equation then gives
\[
\partial_t k_i = g_i(\mathbf{u})-h_i(\mathbf{u})k_i \in C([0,T];H^{N_d}(\T^d)),
\]
which proves Inclusion~\eqref{eq:bootstrap_time_regular_k}.

\medskip

Similarly, Inclusion~\eqref{eq:bootstrap_b_continuity} gives $\mathbf b_i \in C([0,T];W^{N_d,\infty}(\T^d))$. Since $u_i\in C([0,T];H^{N_d}(\T^d))$, we have $\grad\cdot(u_i\mathbf b_i) \in C([0,T];H^{N_d-1}(\T^d))$. Moreover, $\Delta u_i \in C([0,T];H^{N_d-2}(\T^d))$. Hence the population equation
\[
\partial_t u_i = D_i\Delta u_i + \grad\cdot(u_i\mathbf b_i)
\]
gives
\[
\partial_t u_i \in C([0,T];H^{N_d-2}(\T^d)),
\]
which proves Inclusion~\eqref{eq:bootstrap_time_regular_u}. Since $T<T_{\rm max}$ was arbitrary, the asserted regularity holds throughout the maximal interval of existence.

\medskip

Finally, we prove strict positivity. Fix $T<T_{\rm max}$ and recall that the population equation may be written as
\begin{align*}
\partial_t u_i-D_i\Delta u_i-\mathbf b_i\cdot\grad u_i-(\grad\cdot\mathbf b_i)u_i=0.
\end{align*}
Since both $\mathbf b_i$ and $\grad\cdot\mathbf b_i$ are bounded on $Q_T$, the strong parabolic maximum principle implies that $u_i(t,x)>0$ for every $(t,x)\in(0,T]\times\T^d$ whenever $u_{i0}\not\equiv0$. If, in addition, $\underline{m}_i>0$, then the spatially constant function
\begin{align*}
\underline u_i(t):=\underline{m}_i\exp\left(-\int_0^t\norm{\grad\cdot\mathbf b_i(s)}_{L^\infty(\T^d)}\,\dd s\right)
\end{align*}
is a subsolution of the population equation for $u_i$. The comparison principle, together with the estimate
\begin{align*}
\norm{\grad\cdot\mathbf b_i(t)}_{L^\infty(\T^d)}
\leq \sum_{j=1}^n\norm{\Delta W_{ij}}_{L^\infty(\T^d)}\norm{k_j(t)}_{L^1(\T^d)},
\end{align*}
therefore yields Estimate~\eqref{eq:population_positive_lower_bound}.

For the spatial maps, both terms in the Duhamel Formula~\eqref{eq:k_map_duhamel_form} are nonnegative, and hence $k_i(t,x)>0$ whenever $k_{i0}(x)>0$. Moreover, if $u_{j0}\not\equiv0$ for every $j=1,\ldots,n$ and $g_i(\mathbf z)>0$ for every $\mathbf z\in(0,\infty)^n$, then the strict positivity of the population densities ensures that the integral term in the Duhamel formula is strictly positive for every $(t,x)\in(0,T]\times\T^d$. Since $T<T_{\rm max}$ was arbitrary, positivity over $(0,T_{\textup{max}})$ follows, and the proof is complete.

\end{proof}

\begin{remark}
Although Assumption~\ref{assume:W2infty_kernels} is used to obtain the initial $H^2$-regularity of $u_i$, the higher-order bootstrap does not require successively higher regularity of the kernels. Once Sobolev regularity has been transferred to $k_i$, the identity~\eqref{eq:bootstrap_derivative_transfer} allows all subsequent derivatives of the nonlocal drift to be placed on $k_i$. Thus Assumption~\ref{assume:W2infty_kernels} is sufficient for the entire argument.
\end{remark}

\subsection{Proof of Theorem~\ref{thm:main_theorem_2}}

We are now prepared to prove Theorem~\ref{thm:main_theorem_2}

\begin{proof}
Let $(\mathbf u,\mathbf k)$ denote the maximal nonnegative weak solution obtained in Theorem~\ref{thm:main_theorem_1}, and fix an arbitrary $T<T_{\rm max}$.

\medskip

Since the assumptions of the theorem include Assumption~\ref{assume:W2infty_kernels} and $u_{i0}\in H^{N_d}(\T^d)\subset H^1(\T^d)$, the $H^2$-regularity result of Theorem~\ref{thm:H2_regularity} gives
\[
u_i \in H^1(0,T;L^2(\T^d)) \cap L^2(0,T;H^2(\T^d)) \cap C([0,T];H^1(\T^d)).
\]
Moreover, since the mild solution is constructed for an admissible exponent $p_d>d$ and $u_{i0}\in L^\infty(\T^d)$, Theorem~\ref{theorem:finite_horizon_Linfty} gives $u_i\in L^\infty(Q_T)$.
The Duhamel formula for the spatial map then also gives $k_i\in L^\infty(Q_T)$.

\medskip

We may therefore apply Proposition~\ref{prop:inherited_regular_k} together with the higher-order bootstrap of Proposition~\ref{prop:classical_bootstrap}. Since $u_{i0},k_{i0}\in H^{N_d}(\T^d)\cap L^\infty(\T^d)$ and $g_i,h_i\in C^{N_d+1}([0,\infty)^n)$, the bootstrap may be iterated up to order $N_d$. Consequently,
\[
u_i \in C([0,T];H^{N_d}(\T^d)) \cap L^2(0,T;H^{N_d+1}(\T^d)),
\]
and
\[
k_i \in C([0,T];H^{N_d}(\T^d)).
\]
At the final order, the population and spatial-map equations give $\partial_t u_i \in C([0,T];H^{N_d-2}(\T^d))$ and $\partial_tk_i \in C([0,T];H^{N_d}(\T^d))$, respectively. This proves Inclusions~\eqref{eq:main_classical_u_sobolev}--\eqref{eq:main_classical_k_sobolev}.

\medskip

By Definition~\eqref{eq:Nd_classical_definition}, $N_d>\frac d2+2$. The Sobolev embedding therefore gives $H^{N_d}(\T^d)\hookrightarrow C^2(\T^d)$ and $H^{N_d-2}(\T^d)\hookrightarrow C(\T^d)$. Hence
\[
u_i\in C([0,T];C^2(\T^d)), \qquad \partial_tu_i\in C([0,T];C(\T^d)),
\]
and thus $u_i\in C^{1,2}([0,T]\times\T^d)$. Similarly,
\[
k_i,\partial_t k_i\in C([0,T];H^{N_d}(\T^d)) \Longrightarrow k_i\in C^1([0,T];C^2(\T^d)).
\]
Therefore System~\eqref{eq:main_model_unmodified} is satisfied pointwise on $[0,T]\times\T^d$. Since $T<T_{\rm max}$ was arbitrary, $(\mathbf u,\mathbf k)$ is classical throughout its maximal interval of existence.

\medskip

It remains only to verify maximality in the classical class. Suppose, to the contrary, that $T_{\rm max}<\infty$ and that the classical solution admits a classical extension to some interval $[0,T_{\rm max}+\varepsilon]$, with $\varepsilon>0$. A classical solution satisfies the corresponding variation-of-constants formula and hence is, in particular, a mild solution. The proposed classical extension would therefore extend the maximal mild solution of Theorem~\ref{thm:main_theorem_1} beyond $T_{\textup{max}}$, contradicting the definition of its maximal existence time. Thus no such classical extension exists.

\medskip

Finally, uniqueness in the classical class follows immediately from uniqueness in the mild-solution class, since every classical solution satisfies the mild formulation. Hence $(\mathbf u,\mathbf k)$ is the unique maximal nonnegative classical solution of System~\eqref{eq:main_model_unmodified}.
\end{proof}

\section{Global continuation and uniform boundedness}\label{sec:global_cont_and_boundedness}

In this section, we establish conditions under which the maximal nonnegative classical solution obtained in Theorem~\ref{thm:main_theorem_2} can be extended globally in time. We then impose a stronger structural condition on the spatial-map equation to obtain bounds that are uniform in time. Since the solution is already classical on every interval $[0,T]$ with $T<T_{\rm max}$, all energy identities below may be derived directly from the equations; no additional regularisation procedure is required.

\medskip

The global-continuation argument is based on a coupled $L^p$--$L^q$ estimate for the population profiles $u_i$ and the spatial maps $k_i$. The exponents $p$ and $q$ are allowed to differ, which provides sufficient flexibility to balance the growth of the spatial maps against the diffusion-induced dissipation in the population equations. For later convenience, we introduce
\[
Y_i(t):=\norm{u_i(t,\cdot)}_{L^p(\T^d)}^p, \qquad G_i(t):=\norm{\grad u_i(t,\cdot)^{p/2}}_{L^2(\T^d)}^2,
\]
and
\[
Y(t):=\sum_{i=1}^nY_i(t), \qquad G(t):=\sum_{i=1}^nG_i(t), \qquad Z(t):=\sum_{i=1}^n\norm{k_i(t,\cdot)}_{L^q(\T^d)}^q.
\]
Under suitable relations between $p$, $q$, and the growth exponents appearing in the spatial-map equation, we will derive a finite-horizon estimate for the combined quantity
\[
H(t):=Y(t)+\lambda Z(t)
\]
for an appropriate constant $\lambda>0$. This will subsequently be used together with the continuation criterion of Proposition~\ref{prop:mild_solution_continuation} to exclude finite-time blow-up.

\subsection{Energy identities for the classical solution}

We begin with the equation for $u_i$ given in System~\eqref{eq:main_model_unmodified}. Fix $T<T_{\rm max}$ and $p\geq2$. By Theorem~\ref{thm:main_theorem_2}, the solution is classical on $[0,T]\times\T^d$. In particular, for each $i=1,\ldots,n$, we may multiply the equation for $u_i$ by $u_i^{p-1}$ and integrate over $\T^d$. Consequently, after integration by parts, for every $t\in[0,T]$ there holds the exact energy identity
\begin{align}\label{eq:Lp_classical_energy_identity}
\frac1p\frac{\dd}{\dt}\norm{u_i(t)}_{L^p(\T^d)}^p + \frac{4D_i(p-1)}{p^2} \norm{\grad u_i(t)^{p/2}}_{L^2(\T^d)}^2 = \frac{p-1}{p} \int_{\T^d} u_i(t)^p\grad\cdot\mathbf b_i(t) \dx.
\end{align}
Notice that Assumption~\ref{assume:W2infty_kernels} gives
\[
\grad\cdot\mathbf b_i = \sum_{j=1}^n(\Delta W_{ij})*k_j,
\]
so the right-hand side of Equation~\eqref{eq:Lp_classical_energy_identity} is well-defined on every finite interval of existence.

\medskip

We next derive the corresponding estimate for the spatial maps. In the global-continuation argument, we use the structural condition
\begin{align}\label{eq:global_ratio_division_free}
g_i(\mathbf{z})\leq M h_i(\mathbf{z})(1+\abs{\mathbf{z}}_1^\delta), \qquad \mathbf{z}\in[0,\infty)^n, \qquad i=1,\ldots,n,
\end{align}
for some constants $M>0$ and $\delta\geq0$. We also assume that there exist $A>0$ and $\eta\geq0$, independent of $i$, such that
\begin{align}\label{eq:global_h_growth_uniform}
h_i(\mathbf{z})\leq A(1+\abs{\mathbf{z}}_1^\eta), \qquad \mathbf{z}\in[0,\infty)^n, \qquad i=1,\ldots,n.
\end{align}

\begin{lemma}[$L^q$-energy estimate for the spatial maps]\label{lemma:Lq_k_energy}
Fix $q>1$ and $T<T_{\rm max}$. Suppose that Conditions~\eqref{eq:global_ratio_division_free} and~\eqref{eq:global_h_growth_uniform} hold. Then, for each $i=1,\ldots,n$, there exists a constant $C>0$, independent of $t\in[0,T]$, such that
\begin{align}\label{eq:Lq_k_differential_energy}
\frac1q\frac{\dd}{\dt}\norm{k_i(t,\cdot)}_{L^q(\T^d)}^q + \frac12\int_{\T^d}h_i(\mathbf{u}(t,\cdot))k_i(t)^q\dx \leq C\left( 1+\int_{\T^d}\abs{\mathbf{u}(t,\cdot)}_1^{\delta q+\eta}\dx \right).
\end{align}
Consequently,
\begin{align}\label{eq:Lq_k_integrated_energy}
\norm{k_i(t,\cdot)}_{L^q(\T^d)}^q \leq \norm{k_{i0}}_{L^q(\T^d)}^q + C\int_0^t \left( 1+\int_{\T^d}\abs{\mathbf{u}(s)}_1^{\delta q+\eta}\dx \right)\ds
\end{align}
for every $t\in[0,T]$.
\end{lemma}
\begin{proof}
Since $k_i$ is nonnegative and classical, the chain rule gives
\[
\frac1q\partial_t(k_i^q) = g_i(\mathbf{u})k_i^{q-1} - h_i(\mathbf{u})k_i^q.
\]
By Condition~\eqref{eq:global_ratio_division_free},
\[
g_i(\mathbf{u})k_i^{q-1} \leq M h_i(\mathbf{u})(1+\abs{\mathbf{u}}_1^\delta)k_i^{q-1}.
\]
Young's inequality for products gives a constant $C_{M,q}>0$ such that
\[
M(1+\abs{\mathbf{u}}_1^\delta)k_i^{q-1} \leq \frac12 k_i^q + C_{M,q}(1+\abs{\mathbf{u}}_1^\delta)^q.
\]
Since
\[
(1+\abs{\mathbf{u}}_1^\delta)^q \leq C_q(1+\abs{\mathbf{u}}_1^{\delta q}),
\]
we obtain
\[
\frac1q\partial_t(k_i^q) + \frac12h_i(\mathbf{u})k_i^q \leq C_{M,q}h_i(\mathbf{u})(1+\abs{\mathbf{u}}_1^{\delta q}).
\]
Using Condition~\eqref{eq:global_h_growth_uniform},
\[
h_i(\mathbf{u})(1+\abs{\mathbf{u}}_1^{\delta q}) \leq A(1+\abs{\mathbf{u}}_1^\eta)(1+\abs{\mathbf{u}}_1^{\delta q}).
\]
Since $\eta,\delta q\leq\eta+\delta q$, there exists a constant $C>0$ such that, for every $\mathbf{z}\in[0,\infty)^n$,
\[
(1+\abs{\mathbf{z}}_1^\eta)(1+\abs{\mathbf{z}}_1^{\delta q}) \leq C(1+\abs{\mathbf{z}}_1^{\delta q+\eta}).
\]
Consequently,
\[
\frac1q\partial_t(k_i^q) + \frac12h_i(\mathbf{u})k_i^q \leq C(1+\abs{\mathbf{u}}_1^{\delta q+\eta}).
\]
Integrating over $\T^d$ proves Estimate~\eqref{eq:Lq_k_differential_energy}. A further integration over $(0,t)$, followed by discarding the nonnegative damping term, gives Estimate~\eqref{eq:Lq_k_integrated_energy}.
\end{proof}

\subsection{The \texorpdfstring{$L^p$--$L^q$}{} loop closure}

We now seek to establish the $L^p$-$L^q$ loop closure argument. This will follow from our previous energy estimates paired with a Nash-type inequality on the torus, which we state below. First, we note the conservation of mass of each population profile. Indeed, taking the constant test function in the weak formulation obtained in Section~\ref{sec:maximal_mild_and_weak_solutions} gives
\[
\int_{\T^d}u_i(t,x)\dx = \int_{\T^d}u_{i0}(x)\dx =:m_i
\]
for every $t<T_{\rm max}$.

\medskip

We now state the Nash-type inequality, which follows from the classical Nash inequality on the torus and interpolation. We supply its proof in the Appendix for completeness.
\begin{lemma}[Nash-type inequality on $\T^d$]\label{lemma:mass_dependent_nash}
Let $d\geq1$ and $p\geq2$. Suppose that $u:\T^d\to[0,\infty)$ satisfies
\[
u\in L^1(\T^d)\cap L^p(\T^d), \qquad u^{p/2}\in H^1(\T^d),
\]
and denote $m:=\int_{\T^d}u\dx$. Then there exists a constant $C_{\rm N}=C_{\rm N}(d,p,\T^d,m)>0$ such that
\begin{align}\label{eq:mass_dependent_nash_upper}
\norm{u}_{L^p(\T^d)}^p \leq C_{\rm N} \left( 1+ \norm{\grad u^{p/2}}_{L^2(\T^d)}^{\frac{2d(p-1)}{d(p-1)+2}} \right).
\end{align}
Equivalently, there exist constants $c_{\rm N},C_{\rm N}>0$, depending only on $d$, $p$, $\T^d$, and $m$, such that
\begin{align}\label{eq:mass_dependent_nash_damping}
\norm{\grad u^{p/2}}_{L^2(\T^d)}^2 \geq c_{\rm N} \left( \norm{u}_{L^p(\T^d)}^p \right)^{1+\frac{2}{d(p-1)}} - C_{\rm N}.
\end{align}
\end{lemma}

\medskip

We are now prepared to prove the following key loop closure result.
\begin{lemma}[$L^p$--$L^q$ loop closure]\label{lemma:Lp_Lq_loop_closure}
Let $(\mathbf u,\mathbf k)$ be the maximal nonnegative classical solution obtained in Theorem~\ref{thm:main_theorem_2}, and fix $T<T_{\rm max}$. Let $p\geq2$ and $q>1$, and suppose that Conditions~\eqref{eq:global_ratio_division_free} and~\eqref{eq:global_h_growth_uniform} hold. Assume further that
\begin{align}
q &\geq 1+\frac{d(p-1)}2, \label{eq:Lp_Lq_closure_q_condition} \\
\delta q+\eta &\leq p+\frac2d. \label{eq:Lp_Lq_closure_growth_condition}
\end{align}
Then there exists a constant $C_T>0$, depending on $T$, the initial data, and the fixed structural quantities, such that
\begin{align}
\sup_{0\leq t\leq T} \left( \sum_{i=1}^n\norm{u_i(t)}_{L^p(\T^d)}^p + \sum_{i=1}^n\norm{k_i(t)}_{L^q(\T^d)}^q \right)
&\leq C_T, \label{eq:Lp_Lq_closure_final_bound} \\
\sum_{i=1}^n \int_0^T \norm{\grad u_i(t)^{p/2}}_{L^2(\T^d)}^2 \dt
&\leq C_T. \label{eq:Lp_Lq_closure_dissipation_bound}
\end{align}
\end{lemma}

\begin{proof}
We first estimate $Y$ as defined at the beginning of Section~\ref{sec:global_cont_and_boundedness}. Since
\[
\grad\cdot\mathbf b_i = \sum_{j=1}^n(\Delta W_{ij})*k_j, 
\]
Young's convolution inequality gives
\[
\norm{\grad\cdot\mathbf b_i(t)}_{L^\infty(\T^d)} \leq \sum_{j=1}^n \norm{\Delta W_{ij}}_{L^\infty(\T^d)} \norm{k_j(t)}_{L^1(\T^d)}.
\]
Since $q>1$ and $\T^d$ has finite measure,
\[
\norm{k_j(t)}_{L^1(\T^d)} \leq \abs{\T^d}^{1-\frac1q} \norm{k_j(t)}_{L^q(\T^d)}.
\]
Moreover, 
\[
\sum_{j=1}^n\norm{k_j(t)}_{L^q} \leq n^{1-\frac1q}Z(t)^{1/q}.
\]
Consequently, there exists $C_1>0$, independent of $t$, such that
\begin{align}\label{eq:Lp_Lq_closure_divergence_bound}
\norm{\grad\cdot\mathbf b_i(t)}_{L^\infty(\T^d)} \leq C_1 Z(t)^{1/q}.
\end{align}
Using Estimate~\eqref{eq:Lp_Lq_closure_divergence_bound} in the energy identity~\eqref{eq:Lp_classical_energy_identity} and summing over $i$, we obtain constants $c_1,C_2>0$ such that
\begin{align}\label{eq:Lp_Lq_closure_preliminary_u}
Y^\prime(t)+c_1 G(t) \leq C_2 Z(t)^{1/q} Y(t).
\end{align}
For each $i$, Lemma~\ref{lemma:mass_dependent_nash} and conservation of the mass $m_i$ give
\begin{align}\label{eq:Lp_Lq_closure_nash_each}
G_i(t) \geq c_{i,\rm N}Y_i(t)^\alpha-C_{i,\rm N}, \qquad \alpha := 1+\frac{2}{d(p-1)}.
\end{align}
Since $\alpha>1$,
\[
\sum_{i=1}^nY_i^\alpha \geq n^{1-\alpha}Y^\alpha.
\]
Hence there exist constants $c_2,C_3>0$ such that
\begin{align}\label{eq:Lp_Lq_closure_nash_sum}
G(t) \geq c_2 Y(t)^\alpha-C_3.
\end{align}
Combining a fixed positive fraction of Estimate~\eqref{eq:Lp_Lq_closure_nash_sum} with Estimate~\eqref{eq:Lp_Lq_closure_preliminary_u}, we obtain constants $c_3,c_4,C_4>0$ such that
\begin{align}\label{eq:Lp_Lq_closure_u_before_young}
Y^\prime (t) + c_3 G(t) + c_4 Y(t)^\alpha \leq C_4 Z(t)^{1/q}Y(t)+C_4.
\end{align}
The conjugate exponent of $\alpha$ is
\[
\alpha^\prime = \frac{\alpha}{\alpha-1} = 1+\frac{d(p-1)}2.
\]
Young's inequality gives, for every $\varepsilon>0$,
\begin{align}\label{eq:Lp_Lq_closure_coupling_young}
Z^{1/q}Y \leq \varepsilon Y^\alpha + C_\varepsilon Z^{\alpha'/q}.
\end{align}
Condition~\eqref{eq:Lp_Lq_closure_q_condition} gives $\alpha'/q\leq1$, and therefore
\[
Z^{\alpha'/q} \leq 1+Z.
\]
Choosing $\varepsilon>0$ sufficiently small in Estimate~\eqref{eq:Lp_Lq_closure_coupling_young} gives constants $c_5,c_6,C_5>0$ such that
\begin{align}\label{eq:Lp_Lq_closure_u_final}
Y^\prime(t) + c_5 G(t) + c_6 Y(t)^\alpha \leq C_5 (1+Z(t)).
\end{align}

\medskip

We now estimate $Z$. Summing Estimate~\eqref{eq:Lq_k_differential_energy} over $i$ and adjusting the constants gives
\begin{align}\label{eq:Lp_Lq_closure_k_preliminary}
Z'(t)+c_7\sum_{i=1}^n\int_{\T^d}h_i(\mathbf u)k_i^q\dx\leq C_7\left(1+\int_{\T^d}|\mathbf u|_1^s\dx\right),
\end{align}
where $s:=\delta q+\eta$. For $s>0$, the elementary inequality
\[
\left(\sum_{j=1}^nu_j\right)^s\leq n^{(s-1)^+}\sum_{j=1}^nu_j^s
\]
gives
\[
\int_{\T^d}|\mathbf u|_1^s\dx\leq n^{(s-1)^+}\sum_{j=1}^n\int_{\T^d}u_j^s\dx.
\]
When $s=0$, the source term is constant. Since Condition~\eqref{eq:Lp_Lq_closure_growth_condition} gives $s\leq p+2/d$, we may apply the interpolation estimates below to each population component and sum over species. We claim that, for every $i=1,\ldots,n$, there exists a constant $C_8>0$ such that
\begin{align}\label{eq:Lp_Lq_closure_source_bound}
\int_{\T^d}u_i^s\dx\leq C_8\left(1+G_i+Y_i^\alpha\right).
\end{align}
We distinguish the following cases.

If $0<s\leq1$, the elementary inequality $z^s\leq1+z$ for $z\geq0$ and conservation of mass give
\[
\int_{\T^d}u_i^s\dx \leq \abs{\T^d}+m_i,
\]
so Estimate~\eqref{eq:Lp_Lq_closure_source_bound} follows.

Suppose next that $1<s\leq p$. Interpolation between $L^1(\T^d)$ and $L^p(\T^d)$ gives
\begin{align}\label{eq:Lp_Lq_closure_Ls_below_p}
\int_{\T^d}u_i^s\dx = \norm{u_i}_{L^s}^s \leq m_i^{\frac{p-s}{p-1}} Y_i^{\frac{s-1}{p-1}}.
\end{align}
Since
\[
0< \frac{s-1}{p-1} \leq1<\alpha,
\]
there exists a constant $C>0$ such that
\[
Y_i^{\frac{s-1}{p-1}} \leq C(1+Y_i^\alpha).
\]
Thus Estimate~\eqref{eq:Lp_Lq_closure_source_bound} follows in this case.

Finally, suppose that $p<s\leq p+\frac2d$. Set
\[
f_i:=u_i^{p/2}, \qquad r:=\frac{2s}{p}>2.
\]
The Gagliardo--Nirenberg inequality on $\T^d$ gives
\begin{align}\label{eq:Lp_Lq_closure_GN_f}
\norm{f_i}_{L^r} \leq C \norm{\grad f_i}_{L^2}^{a} \norm{f_i}_{L^2}^{1-a} + C\norm{f_i}_{L^2},
\end{align}
where $a = \frac{d(s-p)}{2s}$. Raising Estimate~\eqref{eq:Lp_Lq_closure_GN_f} to the power $r=2s/p$ yields
\begin{align}\label{eq:Lp_Lq_closure_GN_expanded}
\norm{u_i}_{L^s}^s \leq C G_i^{A} Y_i^{B} + CY_i^{s/p},
\end{align}
where
\[
A := \frac{d(s-p)}{2p}, \qquad B := \frac{d(p-s)+2s}{2p}.
\]
Since $s\leq p+2/d$ and $p\geq2$, $0<A<1$. Young's inequality therefore gives
\[
G_i^AY_i^B \leq G_i + C Y_i^{\frac{B}{1-A}}.
\]
A direct calculation gives
\begin{align}\label{eq:Lp_Lq_closure_theta}
\frac{B}{1-A} = \frac{dp+(2-d)s}{p(d+2)-ds}.
\end{align}
The denominator in Relation~\eqref{eq:Lp_Lq_closure_theta} is positive because
\[
p(d+2)-ds \geq 2(p-1)>0.
\]
Moreover, the condition $s\leq p+2/d$ is equivalent to
\[
\frac{B}{1-A} \leq 1+\frac{2}{d(p-1)} = \alpha.
\]
Hence
\[
Y_i^{\frac{B}{1-A}} \leq C(1+Y_i^\alpha).
\]
Similarly,
\[
\frac{s}{p} \leq 1+\frac{2}{dp} < 1+\frac{2}{d(p-1)} = \alpha,
\]
and therefore
\[
Y_i^{s/p} \leq C(1+Y_i^\alpha).
\]
Substituting these estimates into Estimate~\eqref{eq:Lp_Lq_closure_GN_expanded} proves Estimate~\eqref{eq:Lp_Lq_closure_source_bound} in the final case.

\medskip

Using Estimate~\eqref{eq:Lp_Lq_closure_source_bound} together with the inequality
\[
\int_{\T^d}|\mathbf u|_1^s\dx\leq n^{(s-1)^+}\sum_{i=1}^n\int_{\T^d}u_i^s\dx
\]
for $s>0$, and treating $s=0$ separately, Estimate~\eqref{eq:Lp_Lq_closure_k_preliminary} yields, after discarding the nonnegative damping term,
\begin{align}\label{eq:Lp_Lq_closure_k_final}
Z'(t)\leq C_9\left(1+G(t)+Y(t)^\alpha\right),
\end{align}
where we have used $\sum_{i=1}^nY_i^\alpha\leq Y^\alpha$.

Choose $\lambda>0$. Multiplying Estimate~\eqref{eq:Lp_Lq_closure_k_final} by $\lambda$ and adding it to Estimate~\eqref{eq:Lp_Lq_closure_u_final} gives
\begin{align}
\frac{\dd}{\dt}(Y+\lambda Z) + (c_5-\lambda C_9)G + (c_6-\lambda C_9)Y^\alpha \leq C_{10}(1+Z).
\end{align}
We choose $\lambda>0$ sufficiently small that
\[
c_5-\lambda C_9\geq\frac{c_5}{2}, \qquad c_6-\lambda C_9\geq\frac{c_6}{2}.
\]
Defining $H(t):=Y(t)+\lambda Z(t)$, and using $Z(t)\leq\lambda^{-1}H(t)$, we obtain
\begin{align}\label{eq:Lp_Lq_closure_H_inequality}
H'(t) + \frac{c_5}{2}G(t) + \frac{c_6}{2}Y(t)^\alpha \leq C_{11}(1+H(t)).
\end{align}
Discarding the nonnegative terms on the left-hand side and applying Gr{\"o}nwall's inequality yields
\[
H(t) \leq \left( H(0)+C_{11}t \right)e^{C_{11}t}, \qquad 0\leq t\leq T.
\]
This proves Estimate~\eqref{eq:Lp_Lq_closure_final_bound}. Finally, integrating Estimate~\eqref{eq:Lp_Lq_closure_H_inequality} over $(0,T)$ and using the bound for $H$ gives Estimate~\eqref{eq:Lp_Lq_closure_dissipation_bound}. This completes the proof.
\end{proof}

\subsection{Choice of admissible energy exponents}

The conditions appearing in Lemma~\ref{lemma:Lp_Lq_loop_closure} are expressed in terms of the auxiliary exponents $p$ and $q$. We now show that these exponents can be chosen arbitrarily large under a simple condition on the growth exponent $\delta$. This will allow us, in particular, to choose them sufficiently large to control the spatial norms appearing in the continuation criterion of Theorem~\ref{thm:main_theorem_1}.

\begin{proposition}[Choice of admissible energy exponents]\label{prop:choice_energy_exponents}
Let $d\geq1$, let $\delta,\eta\geq0$, and fix arbitrary finite lower bounds $p_0\geq2$, $q_0>1$.  Suppose either
\[
0\leq\delta<\frac2d,
\]
or
\[
\delta=\frac2d, \qquad \eta\leq1.
\]
Then there exist finite exponents $p\geq p_0$ and $q\geq q_0$ satisfying Conditions~\eqref{eq:Lp_Lq_closure_q_condition} and~\eqref{eq:Lp_Lq_closure_growth_condition} of Lemma~\ref{lemma:Lp_Lq_loop_closure}.
\end{proposition}

\begin{proof}
For $p\geq2$, define
\[
q_p := 1+\frac{d(p-1)}2.
\]
Since $q_p\to\infty$ as $p\to\infty$, we may choose $p$ sufficiently large that
\[
p\geq p_0 \qquad\text{and}\qquad q_p\geq q_0.
\]
We then set $q:=q_p$. Condition~\eqref{eq:Lp_Lq_closure_q_condition} holds with equality. It remains only to verify Condition~\eqref{eq:Lp_Lq_closure_growth_condition}.

Substituting the definition of $q_p$, the desired inequality becomes
\[
\delta \left( 1+\frac{d(p-1)}2 \right) +\eta \leq p+\frac2d.
\]
Equivalently,
\begin{align}\label{eq:energy_exponent_rearranged}
\left( 1-\frac{d\delta}{2} \right)p \geq \delta\left(1-\frac d2\right) +\eta-\frac2d.
\end{align}
Suppose first that $\delta<2/d$. Then $1-\frac{d\delta}{2}>0$, and the left-hand side of Estimate~\eqref{eq:energy_exponent_rearranged} tends to $+\infty$ as $p\to\infty$. Hence, after increasing $p$ if necessary, Estimate~\eqref{eq:energy_exponent_rearranged} holds. This proves the claim in the subcritical case.

\medskip

Suppose instead that $\delta=2/d$. Then the coefficient of $p$ in Estimate~\eqref{eq:energy_exponent_rearranged} vanishes, and the condition reduces to
\[
0 \geq \frac2d\left(1-\frac d2\right) +\eta-\frac2d = \eta-1.
\]
Thus Condition~\eqref{eq:Lp_Lq_closure_growth_condition} holds precisely when $\eta\leq1$. Since $p$ may again be chosen arbitrarily large, we may simultaneously ensure $p\geq p_0$ and $q_p\geq q_0$.
\end{proof}

\subsection{Global continuation}

We now use the finite-horizon estimates obtained above to exclude finite-time blowup. Since the initial data in Theorem~\ref{thm:main_theorem_2} are bounded, the auxiliary energy exponents need not coincide with those used in the local theory. By Proposition~\ref{prop:choice_energy_exponents}, we may choose $p$ and $q$ sufficiently large that the corresponding $L^p$- and $L^q$-bounds dominate the continuation norms appearing in Theorem~\ref{thm:main_theorem_1}.

\begin{theorem}[Global continuation]\label{theorem:global_continuation}
Suppose that the assumptions of Theorem~\ref{thm:main_theorem_2} hold, and let $(\mathbf u,\mathbf k)$ be the corresponding maximal nonnegative classical solution on $[0,T_{\rm max})$. Suppose further that Conditions~\eqref{eq:global_ratio_division_free} and~\eqref{eq:global_h_growth_uniform} hold for some $\delta,\eta\geq0$.

Assume either
\begin{align}\label{eq:global_continuation_subcritical_condition}
0\leq\delta<\frac2d,
\end{align}
or
\begin{align}\label{eq:global_continuation_critical_condition}
\delta=\frac2d, \qquad \eta\leq1.
\end{align}
Then
\[
T_{\rm max}=\infty.
\]
Consequently, the unique maximal nonnegative classical solution is global.

More precisely, let $p_d>d$ and $\sigma_i>1$ denote the exponents appearing in Theorem~\ref{thm:main_theorem_1}. Then there exist finite exponents
\[
p\geq p_d, \qquad q\geq\max_{1\leq i\leq n}\sigma_i,
\]
satisfying
\[
q\geq1+\frac{d(p-1)}2, \qquad \delta q+\eta\leq p+\frac2d,
\]
such that for every finite $T>0$ there exists a constant $C_T>0$ satisfying
\begin{align}\label{eq:global_continuation_finite_time_bound}
\sup_{0\leq t\leq T} \left( \sum_{i=1}^n\norm{u_i(t)}_{L^p(\T^d)}^p + \sum_{i=1}^n\norm{k_i(t)}_{L^q(\T^d)}^q \right) + \sum_{i=1}^n \int_0^T \norm{\grad u_i(t)^{p/2}}_{L^2(\T^d)}^2 \dt \leq C_T.
\end{align}
\end{theorem}

\begin{proof}

Let $p_d>d$ and $\sigma_i>1$ be the exponents associated with the maximal mild solution in Theorem~\ref{thm:main_theorem_1}, and set
\[
\sigma_{\rm max} := \max_{1\leq i\leq n}\sigma_i.
\]
We apply Proposition~\ref{prop:choice_energy_exponents} with
\[
p_0:=\max\{2,p_d\}, \qquad q_0:=\sigma_{\rm max}.
\]
Under either Condition~\eqref{eq:global_continuation_subcritical_condition} or Condition~\eqref{eq:global_continuation_critical_condition}, there exist finite $p$ and $q$ such that
\[
p\geq p_d, \qquad q\geq\sigma_{\rm max},
\]
and
\[
q\geq1+\frac{d(p-1)}2, \qquad \delta q+\eta\leq p+\frac2d.
\]
Since
\[
u_{i0},k_{i0}\in L^\infty(\T^d),
\]
the initial data belong to $L^p(\T^d)$ and $L^q(\T^d)$ for these choices of exponents.

\medskip

Suppose, for contradiction, that
\[
T_{\rm max}<\infty.
\]
Fix $S<T_{\rm max}$. By Theorem~\ref{thm:main_theorem_2}, $(\mathbf u,\mathbf k)$ is classical on $[0,S]$, and hence Lemma~\ref{lemma:Lp_Lq_loop_closure} applies. In particular,
\[
H(t) := Y(t)+\lambda Z(t)
\] 
satisfies Estimate~\eqref{eq:Lp_Lq_closure_H_inequality} on $[0,S]$. The proof of Lemma~\ref{lemma:Lp_Lq_loop_closure} gives explicitly 
\[
H(t) \leq \left( H(0)+C_{11}t \right)e^{C_{11}t}, \qquad 0\leq t\leq S,
\]
where $C_{11}>0$ depends only on the fixed structural quantities, the chosen exponents $p,q$, and the initial masses, but not on $S$. Since $S<T_{\rm max}<\infty$, it follows that
\[
\sup_{0\leq t<S}H(t) \leq \left( H(0)+C_{11}T_{\rm max} \right)e^{C_{11}T_{\rm max}}.
\]
The right-hand side is independent of $S$. Since $S<T_{\rm max}$ was arbitrary, we conclude that
\begin{align}\label{eq:global_energy_uniform_before_Tmax}
\sup_{0\leq t<T_{\rm max}} \left( \sum_{i=1}^n\norm{u_i(t)}_{L^p(\T^d)}^p + \sum_{i=1}^n\norm{k_i(t)}_{L^q(\T^d)}^q \right) <\infty.
\end{align}
Next, since $\T^d$ has finite measure and $p\geq p_d$, H{\"o}lder's inequality gives
\[
\norm{u_i(t)}_{L^{p_d}(\T^d)} \leq \abs{\T^d}^{\frac1{p_d}-\frac1p} \norm{u_i(t)}_{L^p(\T^d)}.
\]
Similarly, since $q\geq\sigma_i$ for every $i$,
\[
\norm{k_i(t)}_{L^{\sigma_i}(\T^d)} \leq \abs{\T^d}^{\frac1{\sigma_i}-\frac1q} \norm{k_i(t)}_{L^q(\T^d)}.
\]
Consequently, Estimate~\eqref{eq:global_energy_uniform_before_Tmax} implies
\[
\sup_{0\leq t<T_{\rm max}} \left( \max_{1\leq i\leq n} \norm{u_i(t)}_{L^{p_d}(\T^d)} + \max_{1\leq i\leq n} \norm{k_i(t)}_{L^{\sigma_i}(\T^d)} \right) <\infty.
\]
This contradicts the continuation alternative~\eqref{eq:continuation_alternative} of Theorem~\ref{thm:main_theorem_1}. Therefore,
\[
T_{\rm max}=\infty.
\]

\medskip

Finally, now that global existence has been established, Lemma~\ref{lemma:Lp_Lq_loop_closure} may be applied on any finite interval $[0,T]$. This gives Estimate~\eqref{eq:global_continuation_finite_time_bound} for every finite $T>0$, and the proof is complete.
\end{proof}

\begin{remark}
The estimate in Theorem~\ref{theorem:global_continuation} is a finite-time-horizon bound, and the constant $C_T$ may grow with $T$. Thus the theorem excludes blow-up at every finite time and yields a global classical solution, but it does not by itself imply that the solution remains uniformly bounded as $t\to\infty$. Uniform-in-time boundedness will require the stronger structural condition considered in the following subsection.
\end{remark}

\subsection{Uniform-in-time boundedness}

We now strengthen the global-continuation result under the special case $\delta=0$. In this regime, Condition~\eqref{eq:global_ratio_division_free} reduces, after adjusting the constant $M$ if necessary, to the assumption
\begin{align}\label{eq:uniform_ratio_condition}
g_i(\mathbf{z})\leq M h_i(\mathbf{z}), \qquad \mathbf{z}\in[0,\infty)^n, \qquad i=1,\ldots,n.
\end{align}
The significance of Condition~\eqref{eq:uniform_ratio_condition} is that the spatial-map equation itself immediately provides a uniform-in-time pointwise bound for each spatial map $k_i$. This removes the time-dependent coupling through $Z(t)$ from the $L^p$-energy estimate for $u_i$, leaving a dissipative differential inequality that can be controlled uniformly in time.

\begin{theorem}[Uniform-in-time boundedness]\label{theorem:uniform_in_time_boundedness}
Suppose that the assumptions of Theorem~\ref{theorem:global_continuation} hold, and assume in addition that Condition~\eqref{eq:uniform_ratio_condition} holds. Then, for every $i=1,\ldots,n$,
\begin{align}\label{eq:uniform_k_Linfty}
\sup_{t\geq0} \norm{k_i(t)}_{L^\infty(\T^d)} <\infty.
\end{align}
Moreover, for every finite $p\geq2$,
\begin{align}\label{eq:uniform_u_Lp}
\sup_{t\geq0} \norm{u_i(t)}_{L^p(\T^d)} <\infty.
\end{align}
Consequently,
\begin{align}\label{eq:uniform_u_Linfty}
\sup_{t\geq0} \norm{u_i(t)}_{L^\infty(\T^d)} <\infty.
\end{align}
In particular, there exists a constant $C>0$, independent of time, such that
\begin{align}\label{eq:uniform_full_Linfty}
\sup_{t\geq0}
\left( \max_{1\leq i\leq n} \norm{u_i(t)}_{L^\infty(\T^d)} + \max_{1\leq i\leq n} \norm{k_i(t)}_{L^\infty(\T^d)} \right) \leq C.
\end{align}
\end{theorem}

\begin{proof}
Since $\delta=0<2/d$, Theorem~\ref{theorem:global_continuation} already gives $T_{\rm max}=\infty$.  Thus, the maximal nonnegative classical solution is defined for every $t\geq0$.

\medskip

We first prove the uniform bound for the spatial maps. For each $i$, the Duhamel formula gives
\begin{align}
k_i(t,x) &= k_{i0}(x) e^{-\int_0^t h_i(\mathbf{u}(\xi,x))\dxi} + \int_0^t e^{-\int_s^t h_i(\mathbf{u}(\xi,x))\dxi} g_i(\mathbf{u}(s,x)) \ds.
\end{align}
Using Condition~\eqref{eq:uniform_ratio_condition}, we obtain
\begin{align}\label{eq:uniform_k_Duhamel_pre}
k_i(t,x) &\leq k_{i0}(x) e^{-\int_0^t h_i(\mathbf{u}(\xi,x))\dxi} + M \int_0^t e^{-\int_s^t h_i(\mathbf{u}(\xi,x))\dxi} h_i(\mathbf{u}(s,x)) \ds. 
\end{align}
For almost every fixed $x$, the mapping
\[
s\mapsto e^{-\int_s^t h_i(\mathbf{u}(\xi,x))\dxi}
\]
is absolutely continuous, with
\begin{align}
\int_0^t e^{-\int_s^t h_i(\mathbf{u}(\xi,x))\dxi} h_i(\mathbf{u}(s,x)) \ds = 1- e^{-\int_0^t h_i(\mathbf{u}(\xi,x))\dxi}.
\end{align}
Substituting this identity into Estimate~\eqref{eq:uniform_k_Duhamel_pre} gives the pointwise estimate
\[
k_i(t,x) \leq M+ \left( k_{i0}(x)-M \right) e^{-\int_0^t h_i(\mathbf{u}(\xi,x))\dxi} \leq \max\{k_{i0}(x),M\}.
\]
Therefore,
\begin{align}\label{eq:uniform_k_explicit_bound}
\sup_{t\geq0} \norm{k_i(t)}_{L^\infty(\T^d)} \leq \max\left\{ \norm{k_{i0}}_{L^\infty(\T^d)},M \right\} =:K_i.
\end{align}
This proves Estimate~\eqref{eq:uniform_k_Linfty}.

\medskip

The uniform bound for $k_i$ immediately gives a uniform bound on the divergence of the drift. Indeed,
\[
\grad\cdot\mathbf b_i = \sum_{j=1}^n (\Delta W_{ij})*k_j,
\]
and therefore, by Young's convolution inequality,
\begin{align}
\norm{\grad\cdot\mathbf b_i(t)}_{L^\infty(\T^d)} &\leq \sum_{j=1}^n \norm{\Delta W_{ij}}_{L^\infty(\T^d)} \norm{k_j(t)}_{L^1(\T^d)} \nonumber\\
&\leq \abs{\T^d} \sum_{j=1}^n \norm{\Delta W_{ij}}_{L^\infty(\T^d)} K_j.
\end{align}
Thus there exists a constant $B_i>0$, independent of time, such that
\begin{align}\label{eq:uniform_div_b}
\sup_{t\geq0} \norm{\grad\cdot\mathbf b_i(t)}_{L^\infty(\T^d)} \leq B_i.
\end{align}

\medskip

\noindent We next establish uniform $L^p$-bounds for $u_i$. Fix any finite $p\geq2$ and define
\[
Y_i(t) := \norm{u_i(t)}_{L^p(\T^d)}^p, \qquad G_i(t) := \norm{\grad u_i(t)^{p/2}}_{L^2(\T^d)}^2.
\]
The classical energy identity~\eqref{eq:Lp_classical_energy_identity}, together with Estimate~\eqref{eq:uniform_div_b}, gives
\[
\frac1pY_i'(t) + \frac{4D_i(p-1)}{p^2}G_i(t) \leq \frac{p-1}{p} B_iY_i(t).
\]
After adjusting the constants, there exist $c_1,C_1>0$, independent of time, such that
\begin{align}\label{eq:uniform_Lp_energy_pre}
Y_i'(t)+c_1G_i(t) \leq C_1Y_i(t).
\end{align}
By conservation of mass and Lemma~\ref{lemma:mass_dependent_nash},
\begin{align}\label{eq:uniform_Nash_use}
G_i(t) \geq c_2Y_i(t)^\alpha-C_2, \qquad \alpha := 1+\frac{2}{d(p-1)} >1,
\end{align}
where the constants are independent of time. Combining Estimate~\eqref{eq:uniform_Nash_use} with Estimate~\eqref{eq:uniform_Lp_energy_pre}, we find constants $c_3,C_3,C_4>0$ independent of time such that
\begin{align}\label{eq:uniform_Lp_dissipative_pre}
Y_i'(t)+c_3Y_i(t)^\alpha \leq C_3Y_i(t)+C_4. 
\end{align}
Since $\alpha>1$, the decay via $Y_i^\alpha$ controls the linear and constant growth terms; we may apply Young's inequality for products to therefore deduce that
\[
\sup_{t\geq0}Y_i(t)\leq R_i<\infty,
\]
for some $R_i>0$ indepndent of time, and hence
\[
\sup_{t\geq0} \norm{u_i(t)}_{L^p(\T^d)} <\infty.
\]
Since $p\geq2$ was arbitrary, this proves Estimate~\eqref{eq:uniform_u_Lp}. Note carefully that since $\alpha \to 1$ as $p\to\infty$, we cannot yet conclude the uniform $L^\infty$-bound. 

\medskip

To this end, fix $p>d$. From the preceding argument, there exists $M_{i,p}>0$ such that
\begin{align}\label{eq:uniform_fixed_p_bound}
\sup_{t\geq0} \norm{u_i(t)}_{L^p(\T^d)} \leq M_{i,p}.
\end{align}
Moreover, Estimate~\eqref{eq:uniform_k_explicit_bound} gives a uniform bound on the drift itself:
\begin{align}\label{eq:uniform_b_bound}
\norm{\mathbf b_i(t)}_{L^\infty(\T^d)} &\leq \sum_{j=1}^n \norm{\grad W_{ij}}_{L^\infty(\T^d)} \norm{k_j(t)}_{L^1(\T^d)} \leq \abs{\T^d} \sum_{j=1}^n \norm{\grad W_{ij}}_{L^\infty(\T^d)} K_j =:B_i^{(0)} 
\end{align}
for every $t\geq0$. For $t\geq1$, we restart the mild formulation at time $t-1$ so that
\begin{align}\label{eq:uniform_sliding_mild}
u_i(t) = S_i(1)u_i(t-1) + \int_{t-1}^t S_i(t-s) \grad\cdot \left( u_i(s)\mathbf b_i(s) \right) \ds.
\end{align}
The regularising property~\eqref{eq:regularizing_property_estimate_v2} gives
\[
\norm{S_i(1)u_i(t-1)}_{L^\infty(\T^d)} \leq C_{p,d,D_i} \norm{u_i(t-1)}_{L^p(\T^d)} \leq C_{p,d,D_i}M_{i,p}.
\]
For the integral term of Equation~\eqref{eq:uniform_sliding_mild}, the regularising Estimate~\eqref{eq:regularizing_property_estimate_v2}, now used only for $0<t-s\leq1$, yields
\begin{align}
\norm{ \int_{t-1}^t S_i(t-s) \grad\cdot \left( u_i(s)\mathbf b_i(s) \right) \ds }_{L^\infty} &\leq C_{p,d,D_i} \int_{t-1}^t (t-s)^{-\frac12-\frac{d}{2p}} \norm{u_i(s)\mathbf b_i(s)}_{L^p(\T^d)} \ds \nonumber\\
&\leq C_{p,d,D_i} M_{i,p}B_i^{(0)} \int_{t-1}^t (t-s)^{-\frac12-\frac{d}{2p}} \ds.
\end{align}
Since $p>d$, there holds $\frac12+\frac{d}{2p}<1$, and therefore
\begin{align}
\int_{t-1}^t (t-s)^{-\frac12-\frac{d}{2p}} \ds = \frac{1}{\frac12-\frac{d}{2p}} < \infty.
\end{align}
Thus there exists a constant $C_i>0$, independent of $t\geq1$, such that
\[
\norm{u_i(t)}_{L^\infty(\T^d)} \leq C_i.
\]
Since Theorem~\ref{theorem:finite_horizon_Linfty} gives uniform boundedness over $t\in[0,1]$, we combine the preceding estimates to conclude that
\[
\sup_{t\geq0} \norm{u_i(t)}_{L^\infty(\T^d)} <\infty,
\]
which is precisely Estimate~\eqref{eq:uniform_u_Linfty}. Together with Estimate~\eqref{eq:uniform_k_explicit_bound}, Estimate~\eqref{eq:uniform_full_Linfty} follows.
\end{proof}

\begin{remark}
The stronger boundedness conclusion above is a direct consequence of the special case $\delta=0$ of the global-continuation assumptions. In the general case $\delta>0$, the spatial-map estimate remains coupled to a positive power of $u_i$, and the argument of Lemma~\ref{lemma:Lp_Lq_loop_closure} gives bounds only on finite time intervals. When $\delta=0$, Condition~\eqref{eq:uniform_ratio_condition} decouples the spatial maps from the magnitude of $u_i$ and gives the uniform estimate~\eqref{eq:uniform_k_explicit_bound}. In particular, if one could deduce uniform boundedness of $k_i$ under weaker conditions, the boundedness of $u_i$ would follow in an identifcal fashion; otherwise, one would need to control $(\mathbf{u},\mathbf{k})$ simultaneously, which introduces additional technical difficulties. 
\end{remark}

\subsection{Proof of Theorem~\ref{thm:main_theorem_3}}

We are now prepared to prove Theorem~\ref{thm:main_theorem_3}.

\begin{proof}[Proof of Theorem~\ref{thm:main_theorem_3}]
Under the stated growth conditions, Theorem~\ref{theorem:global_continuation} gives $T_{\rm max}=\infty$, and hence the unique maximal nonnegative classical solution obtained in Theorem~\ref{thm:main_theorem_2} is global. If, in addition, $\delta=0$, then Condition~\eqref{eq:global_ratio_division_free} reduces to Condition~\eqref{eq:uniform_ratio_condition}, after adjusting the constant $M$ if necessary. Uniform-in-time boundedness then follows from Theorem~\ref{theorem:uniform_in_time_boundedness}.
\end{proof}

\section{Critical growth in the scalar model}

A natural question arising from Theorem~\ref{thm:main_theorem_3} concerns the optimality of the growth conditions on the quotients $g_i/h_i$ for global existence and uniform-in-time boundedness of classical solutions. To investigate this question, we consider a scalar model in which the growth rate of the quotient $g/h$ can be varied independently of the linear stability threshold for the homogeneous state. In Section~\ref{sec:numerical_1}, we numerically investigate the emergence of unbounded solutions as the growth rate is increased. In Section~\ref{sec:numerical_2}, we establish a precise growth threshold for the existence of nonconstant stationary states in the regime where the homogeneous state is linearly unstable. Together, these results motivate a conjecture regarding the critical growth rates for global existence and uniform-in-time boundedness.

\subsection{Numerical investigation of critical growth}\label{sec:numerical_1}

Here, we numerically explore the sharpness of our criteria for global existence, global-in-time boundedness, and the possibility of finite-time blowup of classical solutions. To this end, we consider the following single-species ($n=1$) model
\begin{align}\label{example_scalar_1.0}
    \begin{cases}
        \partial_t u &= D \partial_{x}^2 u +\chi \partial_x ( u \, \partial_x ( W*k ) ), \cr
        \partial_t k &= \frac{\alpha}{\delta} u^{\delta} - \mu k, \qquad\qquad\qquad x \in (-\pi, \pi), \qquad t>0,
    \end{cases}
\end{align}
where all parameters are chosen fixed and strictly positive, with strictly positive initial density $u_0(x)>0$. We fix the homogeneous density $u_\infty \equiv 1$ so that the total mass is $\int_\T u \dx = L = 2\pi$. We focus on the simplest kernel
\[
W := - \cos ( x ),
\]
an attractive potential corresponding to the Kuramoto model of synchronized oscillators~\cite{Carrillo2020}. The parameter $\chi>0$ then dictates the strength of attraction to the gradient of the spatial map $k$. We choose $g(u)=\alpha u^\delta / \delta$ so that $\delta$ has no effect on the minimum value of $\chi$ above which we see aggregations form spontaneously from perturbations of the constant steady state (i.e. the critical $\chi$-value for the formation of aggregations). This will be important since we do not want the linear stability threshold to change as we vary $\delta$.

\medskip

For general $\delta>0$, the uptake function $g(u)=\alpha u^\delta/\delta$ may not possess the regularity at $u=0$ required by Theorem~\ref{thm:main_theorem_2}. However, since $u_0$ is strictly positive, the conclusion of Theorem~\ref{thm:main_theorem_2} holds. To see this, for each $\varepsilon>0$, one may introduce a smooth nonnegative uptake function $g_\varepsilon$ such that $g_\varepsilon(z)=g(z)$ whenever $z\geq\varepsilon$ and $g_\varepsilon(z)\leq g(z)$ for every $z\geq0$. Applying Theorem~\ref{thm:main_theorem_2} to the resulting system and choosing $\varepsilon<\min_{x\in\T}u_0(x)$, continuity of the density ensures that the modification of the uptake function has no effect on the solution for sufficiently small times. This establishes local existence of a classical solution for each $\delta>0$.

Whenever $\delta\in(0,2]$, the classical solutions $(u_\varepsilon,k_\varepsilon)$ of the modified systems are global by Theorem~\ref{thm:main_theorem_3}. Since the growth conditions on $g_\varepsilon$ hold uniformly in $\varepsilon$, the estimates leading to Estimate~\eqref{eq:global_continuation_finite_time_bound} yield, for every finite $T>0$, a constant $C_T>0$, independent of $\varepsilon$, such that
\[
\sup_{t\in[0,T]}\norm{k_\varepsilon(t)}_{L^1(\T)}\leq C_T.
\]
It then follows from Estimate~\eqref{eq:population_positive_lower_bound} that
\[
u_\varepsilon(t,x)\geq \left(\min_{x\in\T}u_0(x)\right)\exp\left(-\chi\norm{\partial_x^2 W}_{L^\infty(\T)}TC_T\right)>0
\]
for every $(t,x)\in[0,T]\times\T$, uniformly in $\varepsilon$. Choosing $\varepsilon$ sufficiently small, the solution $(u_\varepsilon,k_\varepsilon)$ therefore satisfies the original, unmodified system on $[0,T]$. Since $T>0$ was arbitrary, and uniqueness follows by restricting the uptake function to the strictly positive range of the density on each finite time interval, we obtain a unique, global classical solution of System~\eqref{example_scalar_1.0} for every $\delta\in(0,2]$.

For $\delta>2$, however, global existence of classical solutions remains an open question. We therefore investigate this regime numerically, with the aim of determining whether $\delta=2$ appears to be the sharp threshold for global existence for model~\eqref{example_scalar_1.0}, or whether larger values of $\delta$ still accommodate a global solution.

\medskip

For this, we developed a numerical solver specific to model~\eqref{example_scalar_1.0}. We discretise $\mathbb{T}$ using a uniform periodic grid consisting of $N$ cells of width $h=2\pi/N$, with cell centres $x_j$, and denote by $u_j$ and $k_j$ the corresponding cell averages. Since the interaction kernel is made of a single Fourier mode, we can write $(W*k)(x)=-C_k\cos(x)-S_k\sin(x)$, where the coefficients $C_k$ and $S_k$ can be computed exactly for the piecewise constant approximation of $k$ via
\[
C_k=2\sin(h/2)\sum_{j=1}^N k_j\cos(x_j), \qquad S_k=2\sin(h/2)\sum_{j=1}^N k_j\sin(x_j).
\]
Thus the nonlocal interaction can be evaluated with computational complexity $\mathcal{O}(N)$ compared to the typical $\mathcal{O}(N^2)$ for a kernel $W$ with full spectrum (note that this complexity can be reduced to $\mathcal{O}(N \log N)$ by using the fast Fourier transform). Writing $\Phi_j=\chi(W*k)(x_j)$ and $z_{j+1/2}=(\Phi_{j+1}-\Phi_j)/D$, we discretise the population equation using the conservative numerical flux
\[
F_{j+1/2}=\frac{D}{h}\left[B(z_{j+1/2})u_j-B(-z_{j+1/2})u_{j+1}\right], \qquad B(z)=\frac{z}{e^z-1}, \quad B(0)=1,
\]
assuming a constant flux and a linear potential between adjacent cell centres. In particular, for a fixed spatial map, this discretisation preserves the discrete equilibrium relation $u_j\propto e^{-\Phi_j/D}$. Given a time step $\tau>0$, we first integrate the spatial map equation exactly with the population density held fixed, and subsequently update the population density implicitly using the updated spatial map. More precisely,
\begin{align*}
k_j^{n+1}=e^{-\mu\tau}k_j^n+\frac{\alpha}{\mu\delta}(1-e^{-\mu\tau})(u_j^n)^\delta,\qquad
u_j^{n+1}=u_j^n+\frac{\tau}{h}\left(F_{j-1/2}^{n+1}-F_{j+1/2}^{n+1}\right).
\end{align*}
This yields a first-order, mass-conservative and positivity-preserving scheme. The time step is chosen adaptively by comparing a full step with two successive half steps, using absolute and relative tolerances of $10^{-8}$ and $10^{-3}$, respectively.

To avoid continuing simulations beyond the spatial resolution of the numerical grid, we monitor the concentration of both the population density and the spatial map. Essentially, we want to avoid situations where too much of the mass is concentrated on too small fraction of the available cells. More precisely, for a nonnegative discrete profile $f$ of positive mass, we define the effective number of occupied cells and the maximal fraction of mass contained in a single cell, respectively, by
\[
N_{\mathrm{eff}}(f)=\frac{\| f \|_1^2}{\| f \|_2^2}, \qquad P(f)=\frac{\| f \|_\infty}{\| f \|_1},
\]
where $\| \cdot \|_p$ denotes the $\ell^p$-norm of $f$. We further denote by $N_{1/2}(f)$ the number of adjacent cells around a maximum for which $f_j\geq \max_j f_j/2$. A simulation is terminated whenever
\[
N_{\mathrm{eff}}(f)<10, \qquad N_{1/2}(f)<5, \qquad \text{or} \qquad P(f)>0.25,
\]
for either of the discretised $f=u_N$ or $f=k_N$. When a simulation is terminated at a given resolution, we double the number of cells and rerun the simulation from the same initial data.

For all simulations, we fix $D=1/2$ and $\chi=\alpha=\mu=1$, and initialise the population density using a smooth random perturbation of the homogeneous state, consisting of the first twenty Fourier modes with a maximal perturbation amplitude of $0.02$. The initial population density is discretised using exact cell averages on each grid, and the spatial map is initialised by setting $k_j^0=\alpha(u_j^0)^\delta/(\mu\delta)$. We consider $\delta\in \{2,2.25,2.5,2.6,3,3.5 \}$ and successively refine the spatial grid from $N=2^9$ to $N=2^{15}$.

\begin{figure}[ht!]
    \centering
    \includegraphics[width=0.95\linewidth]{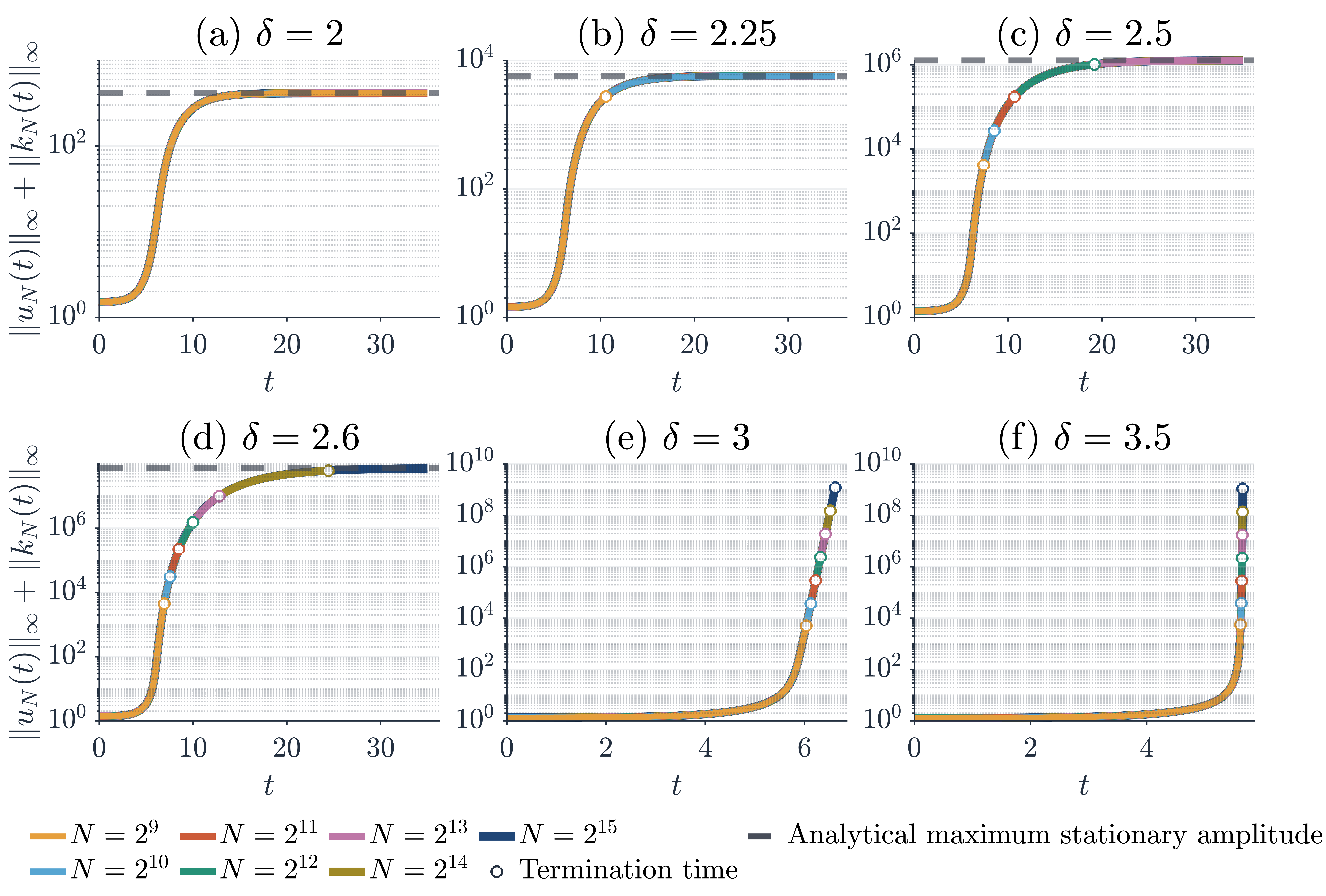}
    \caption{Trajectories of the $L^\infty(\T)$-norm of the approximate solution $(u_N, k_N)$ on a grid of size $N$, plotted in log-scale. We modify only the parameter $\delta$ in each panel. The colored lines correspond to the discretisation size; some solutions are terminated at some $t<T=35$, whenever too much mass occupies too few cells. A full description of the scheme and interpretation is found in subsection~\ref{sec:numerical_1}.}
    \label{fig:finite_time_blowup}
\end{figure}

Figure~\ref{fig:finite_time_blowup} depicts the results of the numerical simulations as the grid is refined across the suite of $\delta$ values. We plot the evolution of $\norm{u_N(t)}_\infty+\norm{k_N(t)}_\infty$ on a logarithmic scale, up to the final time $T=35$ or until the simulation is terminated, where $u_N$, $k_N$ denote the approximate solution on a grid of size $N$. 

For $\delta=2$, the numerical solutions appear to remain uniformly bounded in time, approaching a nonconstant stationary state. While global existence of classical solutions in this case follows from Theorem~\ref{thm:main_theorem_3}, uniform-in-time boundedness is not established by our results. Increasing $\delta$ to $2.25$, $2.5$, and $2.6$, we observe qualitatively similar behaviour, although increasingly fine spatial discretisations are required to resolve the concentrated profiles. In particular, for $\delta=2.6$, we require a discretisation of $N=2^{15}$ to resolve the long-time behaviour. These observations suggest that both global existence and uniform-in-time boundedness may hold beyond the sufficient conditions established here.

When $\delta=3$, the numerical solutions no longer appear to saturate. Interestingly, successive doublings of the spatial resolution result in approximately constant increments in the maximal resolved simulation time. This behaviour is consistent with solutions becoming unbounded in infinite time, while remaining bounded on every finite time interval.

Finally, for $\delta=3.5$, successive grid refinements yield progressively smaller increments in the maximal resolved simulation time, suggesting that these times accumulate at a finite value. This behaviour is consistent with finite-time blowup. Together, these observations suggest that $\delta=3$ might be the critical exponent separating uniformly bounded solutions from those exhibiting unbounded growth. At the critical threshold $\delta=3$, solutions may blow up in infinite time, depending on the initial data and the value of $\kappa$.

\subsection{Characterisation of stationary states}\label{sec:numerical_2}

The numerical observations suggest a qualitative change in the behaviour of solutions to model~\eqref{example_scalar_1.0} at $\delta=3$. We now show that this exponent agrees with a precise threshold for the existence of nonconstant stationary states whenever the homogeneous state is linearly unstable. At a stationary state, the spatial map satisfies $k=\alpha \rho^\delta/(\mu\delta)$, and so the entire stationary problem reduces to
\begin{align}\label{eq:example_scalar_1.0_stationary}
0 = \partial_x^2 \rho + \frac{\kappa}{\delta}\partial_x\left(\rho\,\partial_x(W*\rho^\delta)\right), \qquad \int_\mathbb{T}\rho\dx= L,
\end{align}
where we denote $\kappa:=\alpha\chi/(\mu D)>0$. We first note that the homogeneous state $\rho_\infty\equiv1$ is linearly unstable whenever $\kappa>2/L$, independent of $\delta$. In this regime, we establish the following result.

\begin{proposition}[Critical growth for nonconstant stationary states]\label{prop:sharp_proposition}
Assume that $\kappa>2/L$. Then for each $\delta\in(0,3)$, there exists a unique (up to translation) nonconstant, nonnegative stationary state satisfying problem~\eqref{eq:example_scalar_1.0_stationary}. Moreover, no such state exists for any $\delta\geq3$.
\end{proposition}
\begin{proof}
    We provide the key steps here, with technical details provided in Appendix \ref{app2}. We employ a similar approach to that used in~\cite{carrillo2020long} to characterise the stationary states of the Kuramoto model. Integrating the stationary equation~\eqref{eq:example_scalar_1.0_stationary} once gives
\[
\partial_x \rho + \frac{\kappa}{\delta} \rho \partial_x ( W* \rho^\delta ) = C,
\]
for some constant $C\in\mathbb{R}$. Using the integrating factor $e^{\tfrac{\kappa}{\delta} W* \rho^\delta}$, this can equivalently be written as
\[
\partial_x \left( \rho e^{\tfrac{\kappa}{\delta} W* \rho^\delta} \right) = C e^{\tfrac{\kappa}{\delta} W* \rho^\delta}.
\]
Integrating over $\mathbb{T}$ and applying periodicity of $\rho$ yields
\[
0 = C \int_\mathbb{T} e^{\tfrac{\kappa}{\delta} W* \rho^\delta} \, \dd x,
\]
and so $C=0$. Consequently, we integrate once more to deduce that $\rho e^{\tfrac{\kappa}{\delta} W* \rho^\delta} = C_0$ for some constant $C_0$; the mass constraint then implies that any stationary state must satisfy
\[
\rho(x)=\frac{L\exp\left(-\tfrac{\kappa}{\delta}(W*\rho^\delta)(x)\right)}{\int_\mathbb{T}\exp\left(-\tfrac{\kappa}{\delta}(W*\rho^\delta)(y)\right)\dy},
\]
and so every nonnegative stationary state is strictly positive. Using the cosine addition formula, we may write
\[
(W*\rho^\delta)(x)=-C_\delta(\rho)\cos(x)-S_\delta(\rho)\sin(x),
\]
where
\[
C_\delta(\rho):=\int_\mathbb{T}\rho^\delta(y)\cos(y)\dy,\qquad S_\delta(\rho):=\int_\mathbb{T}\rho^\delta(y)\sin(y)\dy.
\]
By translation invariance, we may assume without loss of generality that $S_\delta(\rho)=0$ and $C_\delta(\rho)\geq0$. Setting $a:=\kappa C_\delta(\rho)/\delta$, we therefore deduce that every stationary state, up to translation, belongs to the one-parameter family
\begin{align}\label{eq:single_parameter_family}
\rho_a(x)=\frac{e^{a\cos(x)}}{I_0(a)},\qquad a\geq0,
\end{align}
where $I_n$ denotes the modified Bessel function of the first kind of order $n$, defined as
\[
I_n(z):=\frac{1}{2\pi}\int_{-\pi}^{\pi}e^{z\cos(\theta)}\cos(n\theta)\,{\rm d}\theta.
\]
Substituting~\eqref{eq:single_parameter_family} into the expression for $C_\delta$ yields
\[
C_\delta(\rho_a)=\int_\mathbb{T}\rho_a^\delta(x)\cos(x)\dx=L\frac{I_1(\delta a)}{I_0^\delta(a)}.
\]
Hence nonconstant stationary states correspond precisely to positive solutions of the scalar equation
\begin{align}\label{eq:scalar_relation_key}
Q_\delta(a):=\frac{I_1(\delta a)}{\delta aI_0^\delta(a)}=\frac{1}{\kappa L}.
\end{align}
In particular, we have separated the dependence on $\delta$ and $\kappa$. As established in Lemma~\ref{lem:bessel_properties} of the Appendix, the map $Q_\delta$ satisfies
\[
\lim_{a\to0^+}Q_\delta(a)=\frac12,\qquad Q_\delta(a)\sim\frac{(2\pi)^{(\delta-1)/2}}{\delta^{3/2}}a^{(\delta-3)/2}\quad\text{as }a\to\infty.
\]
These limits ultimately follow from standard properties of Bessel functions. Moreover, $Q_\delta$ is strictly decreasing for $\delta\in(0,2]$, possesses precisely one critical point (a strict maximum) for $\delta\in(2,3)$, and is strictly increasing for $\delta\geq3$. Since $\kappa>2/L$, we have $1/(\kappa L)<1/2$, and consequently~\eqref{eq:scalar_relation_key} admits precisely one positive solution for $\delta\in(0,3)$ and no positive solution for $\delta\geq3$.
    
\end{proof}

\begin{figure}
    \centering
    \includegraphics[width=0.75\linewidth]{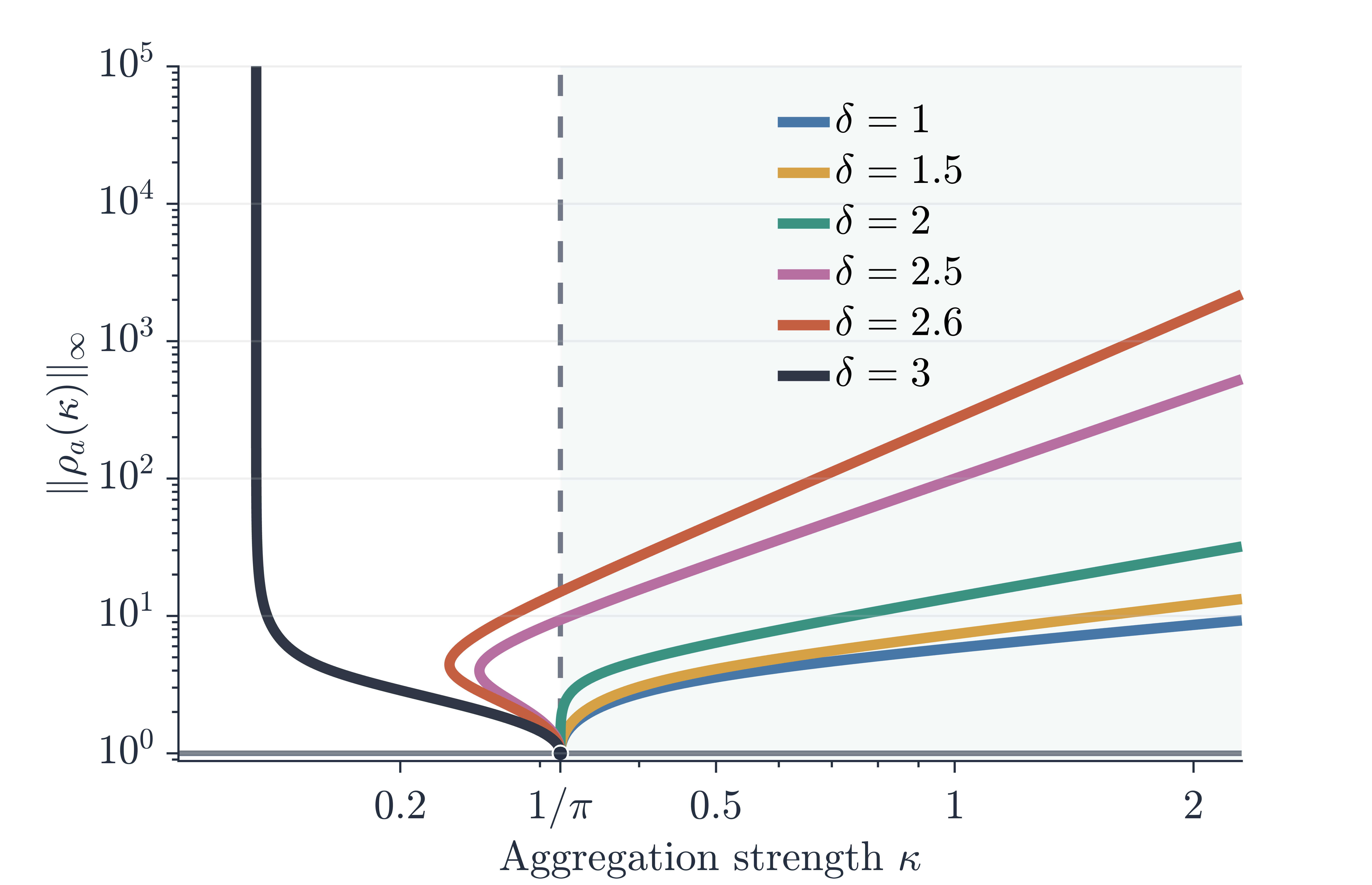}
    \caption{Bifurcation diagrams of nonconstant stationary states for several values of $\delta$, obtained by parameterising~\eqref{eq:scalar_relation_key} with respect to $a>0$. All branches bifurcate from the homogeneous state at $\kappa=1/\pi$. When $\kappa > 1/\pi$, there is a unique (up to translation) nonconstant stationary state for each $\delta \in (0,3)$; for $\delta \geq 3$, no nonconstant stationary state exists.}
    \label{fig:stationary_bifurcation}
\end{figure}

The stationary branches obtained by parameterising~\eqref{eq:scalar_relation_key} are depicted in Figure~\ref{fig:stationary_bifurcation}. While the case $\delta=1$ recovers the classical Kuramoto stationary problem, increasing $\delta$ gives rise to increasingly concentrated stationary states. In particular, for $\delta\geq3$, no nonconstant stationary states exist in the regime where the homogeneous state is linearly unstable.

\medskip

Together, the numerical observations and Proposition~\ref{prop:sharp_proposition} suggest that there is room to improve the growth condition on $\delta$ appearing in Theorem~\ref{thm:main_theorem_3}, at least in the scalar setting considered here. While we consider only one spatial dimension, we conjecture that $\delta=1+2/d$ is the critical exponent for the natural extension of System~\eqref{example_scalar_1.0} to $\T^d$. More precisely, we conjecture that classical solutions remain uniformly bounded in time for each $\delta<1+2/d$, that global existence holds at $\delta=1+2/d$ but solutions may become unbounded in infinite time, and that finite-time blowup is possible whenever $\delta>1+2/d$. This motivates the more general question of whether the conditions for global existence and boundedness established in Theorem~\ref{thm:main_theorem_3} can be relaxed, and how such improvements may depend on the structure of the uptake and decay functions. The analytical results, numerical observations, and conjectured behaviour of solutions to System~\eqref{example_scalar_1.0} are summarised in Table~\ref{tab:critical_growth_summary}.

\begin{table}[htbp]
\centering
\small
\setlength{\tabcolsep}{5pt}
\renewcommand{\arraystretch}{1.4}
\begin{tabular}{lcccc}
\hline
 & $0<\delta\leq2$ & $2<\delta<3$ & $\delta=3$ & $\delta>3$ \\
\hline
Local existence
    & Yes$^{\rm A}$
    & Yes$^{\rm A}$
    & Yes$^{\rm A}$
    & Yes$^{\rm A}$ \\
Global existence
    & Yes$^{\rm A}$
    & Yes$^{\rm C}$
    & Yes$^{\rm C}$
    & Not guaranteed$^{\rm C}$ \\
Uniform boundedness
    & Yes$^{\rm C}$
    & Yes$^{\rm C}$
    & Not guaranteed$^{\rm C}$
    & Not guaranteed$^{\rm C}$ \\
Nonconstant stationary states
    & Yes$^{\rm A}$
    & Yes$^{\rm A}$
    & No$^{\rm A}$
    & No$^{\rm A}$ \\
\hline
Numerical observations
    & Bounded
    & Bounded
    & \shortstack{Infinite-time\\blowup}
    & \shortstack{Finite-time\\blowup} \\
\hline
\end{tabular}
\caption{Summary of the analytical results, numerical observations, and conjectured behaviour for System~\eqref{example_scalar_1.0} in one spatial dimension with $\kappa>2/L$ and strictly positive initial population density. Superscripts $\rm A$ and $\rm C$ denote analytical results and conjectures, respectively. Nonconstant stationary states, whenever they exist, are unique up to translation. The numerical observations refer to the particular parameter values and initial data considered in Section~\ref{sec:numerical_1}; the corresponding blowup behaviour is suggested by the numerical results but is not established analytically.}
\label{tab:critical_growth_summary}
\end{table}

\section{Discussion}

We have established regions of local and global existence, as well as global boundedness, for a multi-species system of nonlocal advection-diffusion equations coupled via ODEs representing either spatial memory or stigmergy. The underlying motivation comes from the fact that many biological systems interact indirectly: either by modifying the landscape temporarily (stigmergy) or through remembering areas where they have encountered others (spatial memory) \cite{pottslewis2019, wangsalmaniw2022}. 

Our results establish the regularity of a range of existing models in the mathematical biology literature (Section \ref{sec:biol}) putting them on a rigorous footing. 
We also highlight cases where global existence and/or boundedness cannot be rigorously established. Often, spatial dimension is key for establishing regularity. For example, we show that the model from \cite{pottslewis2016} exists globally in $d=1$ spatial dimensions, but requires a particular condition on the memory constant ($m_i>0$ in Equation \ref{eq:pottslewis2016}) to establish existence in $d=2$, and we cannot establish global existence at all for $d=3$. We also cannot establish global boundedness in this case for any $d$. However, our results do allow us to establish global existence and boundedness for any dimension $d$ if we put a type of `carrying capacity' onto the $k_i$-equation, given by the constant $K_i$ in Equation (\ref{eq:KCC}). Overall, this gives concrete guidance for how to set up systems of the general type in Equation (\ref{eq:main_model_unmodified}) for future biological modelling problems, to ensure they are suitably well-posed.

A primary open question emerging from our analysis is the sharpness of the growth conditions for global existence in Theorem~\ref{thm:main_theorem_3} and the characterization of uniform-in-time boundedness for $\delta>0$. In our numerical experiments, where $d=n=1$, solutions appear to remain uniformly bounded and converge to concentrated stationary profiles for $\delta$ up to $2.6$, with markedly different behaviour observed for $\delta\geq3$. Our analytical characterization of stationary states provides additional related insights: whenever $\kappa>2/L$, nonconstant stationary states exist for each $\delta\in(0,3)$, but not for $\delta\geq3$. Together, these observations motivate our conjecture that $\delta=1+2/d$ is the critical exponent for the scalar power-law model with constant decay. In particular, this example provides evidence that both global existence and uniform-in-time boundedness may hold for growth rates beyond those covered by our general theory. Determining to what extent the conditions in Theorem~\ref{thm:main_theorem_3} can be relaxed in the multi-species setting, and what role the decay functions play in determining the critical growth rates, remains an interesting direction for future work.

Several natural structural extensions of System~(\ref{eq:main_model_unmodified}) also warrant further investigation. First, as noted in Remark~\ref{remark}, adding linear diffusion $\varepsilon_i \Delta k_i$ ($\varepsilon_i > 0$) to the spatial-map equations yields a multi-species chemotaxis-type system. While diffusion on $k_i$ simplifies local regularity via parabolic smoothing, it destroys the explicit pointwise Duhamel representation used in Section~\ref{sec:global_cont_and_boundedness}, necessitating alternative energy or maximal-regularity frameworks to establish global boundedness. Second, introducing a fast-relaxation parameter $\varepsilon > 0$ via $\varepsilon \partial_t k_i = g_i({\bf u}) - h_i({\bf u}) k_i$ connects System~(\ref{eq:main_model_unmodified}) to the multi-species nonlocal aggregation-diffusion equation~(\ref{eq:main_model_quasieq}) in the limit $\varepsilon \rightarrow 0$ (and, via second-order moment expansions of $W_{ij}$, to multi-species Cahn-Hilliard models). Whilst there are already various existence results that pertain to the case $g_i({\bf u})=a_iu_i$, $h_i({\bf u})=b_i$ (for constants $a_i, b_i>0$) in the $\varepsilon \rightarrow 0$ limit \cite{giunta2022local,jungel2022nonlocal,giuntaetal2026positivity}, examples away from this situation have, to our knowledge, yet to be explored.

\section*{Acknowledgements}

Y.S. acknowledges support from the Leverhulme Trust through an Early Career Fellowship (ECF-2025-084). Y.S. also thanks the Institute of Mathematics of the Polish Academy of Sciences (IMPAN) for their hospitality during the Simons Semester, during which part of this work was undertaken. This work was partially supported by the Simons Foundation grant (award no. SFI-MPS-T-Institutes-00010825) and from State Treasury funds as part of a task commissioned by the Minister of Science and Higher Education under the project ``Organization of the Simons Semesters at the Banach Center - New Energies in 2026-2028'' (agreement no. MNiSW/2025/DAP/491).

\section*{AI declaration}

During the preparation of this work, the authors used generative AI tools (ChatGPT and Gemini) to review the mathematical arguments and computations, to review the numerical implementation, and to assist in manuscript organisation and exposition. The authors take full responsibility for the correctness, originality, and final content of the manuscript.

\section*{Competing interests}

The authors declare no competing interests. The funding organisations had no role in the conduct of the research, the preparation of the manuscript, or the decision to submit it for publication.

\newpage
\appendix

\section{Auxiliary Results}\label{sec:appendix_1}

Here we collect some technical proofs and other results used in the main manuscript. We include them here for completeness.

\subsection{Technical proofs}

\begin{proof}[Proof of Proposition~\ref{prop:linear_divergence_energy_regularity}]
Let $\{e_m\}_{m=1}^\infty$ be an orthonormal basis of $L^2(\mathbb T^d)$ consisting of eigenfunctions of $-\Delta$, and let
\[
-\Delta e_m=\lambda_m e_m, \qquad \lambda_m\geq0.
\]
Denote by $P_N$ the orthogonal projection onto the finite-dimensional space
\[
V_N:=\Span\{e_1,\ldots,e_N\}.
\]
We seek
\[
u_N(t)=\sum_{m=1}^N a_m^N(t)\, e_m
\]
satisfying
\begin{align}\label{eq:linear_divergence_galerkin}
\int_{\mathbb T^d} \partial_tu_N(t)\, \varphi_N \dx + D \int_{\mathbb T^d} \nabla u_N(t)\cdot\nabla\varphi_N \dx = - \int_{\mathbb T^d} F(t)\cdot\nabla\varphi_N \dx 
\end{align}
for every $\varphi_N\in V_N$, together with
\[
u_N(0)=P_Nu_0.
\]
This is a finite-dimensional linear system whose forcing coefficients belong to $L^2(0,T)$, and hence it has a unique absolutely continuous solution on $[0,T]$, see, e.g., \cite[Sec. 7.1.2, Thm. 1]{Evans1997}.

\medskip

Taking $\varphi_N=u_N(t)$ in~\eqref{eq:linear_divergence_galerkin} gives
\[
\frac12 \frac{\dd}{\dt} \norm{u_N(t)}_{L^2}^2 + D \norm{\nabla u_N(t)}_{L^2}^2 = - \int_{\mathbb T^d} F(t)\cdot\nabla u_N(t) \dx.
\]
By the Cauchy--Schwarz and Young inequalities,
\begin{align*}
\abs{\int_{\mathbb T^d}F(t)\cdot\nabla u_N(t)\dx} &\leq \norm{F(t)}_{L^2} \norm{\nabla u_N(t)}_{L^2} \\ &\leq \frac{D}{2} \norm{\nabla u_N(t)}_{L^2}^2 + \frac{1}{2D} \norm{F(t)}_{L^2}^2.
\end{align*}
Consequently,
\[
\frac{\dd}{\dt} \norm{u_N(t)}_{L^2}^2 + D
\norm{\nabla u_N(t)}_{L^2}^2 \leq \frac{1}{D} \norm{F(t)}_{L^2}^2.
\]
Integrating over $(0,t)$ and using
\[
\norm{P_Nu_0}_{L^2}\leq\norm{u_0}_{L^2}
\]
yields
\begin{align}\label{eq:linear_divergence_galerkin_bound}
\norm{u_N(t)}_{L^2}^2 + D \int_0^t \norm{\nabla u_N(s)}_{L^2}^2 \ds \leq \norm{u_0}_{L^2}^2 + \frac{1}{D} \int_0^t \norm{F(s)}_{L^2}^2 \ds.
\end{align}
Thus the sequence $\{u_N\}_{N\geq1}$ is bounded in $L^\infty(0,T;L^2(\mathbb T^d)) \cap L^2(0,T;H^1(\mathbb T^d))$. 

\medskip

Moreover, for every $\varphi\in H^1(\mathbb T^d)$ there holds
\begin{align*}
\abs{ \left\langle \partial_tu_N,\varphi \right\rangle } &= \abs{ - D \int_{\mathbb T^d} \nabla u_N\cdot\nabla P_N\varphi \dx - \int_{\mathbb T^d} F\cdot\nabla P_N\varphi \dx } \\ &\leq \left( D\norm{\nabla u_N}_{L^2} + \norm{F}_{L^2} \right) \norm{\varphi}_{H^1}.
\end{align*}
Here we used that $P_N$ is bounded on $H^1(\mathbb T^d)$. Hence $\{\partial_t u_N\}_{N\geq1}$ is bounded in $L^2(0,T;H^{-1}(\mathbb T^d))$.

\medskip

After passing to a subsequence, there exists a limit function $\widetilde u$ such that
\begin{align*}
u_N &\stackrel{*}{\rightharpoonup} \widetilde u &&\text{in } L^\infty(0,T;L^2(\mathbb T^d)), \\
u_N &\rightharpoonup \widetilde u &&\text{in } L^2(0,T;H^1(\mathbb T^d)), \\
\partial_tu_N &\rightharpoonup \partial_t\widetilde u &&\text{in } L^2(0,T;H^{-1}(\mathbb T^d)),
\end{align*}
as $N\to\infty$. Passing to the limit in the time-integrated form of Equation~\eqref{eq:linear_divergence_galerkin} gives Equation~\eqref{eq:linear_divergence_weak_form} with $u$ replaced by $\widetilde u$, together with the initial condition
\[
\widetilde u(0)=u_0.
\]

\medskip

Finally, the Lions--Magenes lemma for the Hilbert triple
\[
H^1(\mathbb T^d)\hookrightarrow L^2(\mathbb T^d) \hookrightarrow H^{-1}(\mathbb T^d)
\]
implies that every function $v$ satisfying
\[
v\in L^2(0,T;H^1(\mathbb T^d)), \qquad \partial_tv\in L^2(0,T;H^{-1}(\mathbb T^d))
\]
has a representative in $C([0,T];L^2(\mathbb T^d))$. It also gives the Lions--Magenes identity
\[
\frac12 \frac{\dd}{\dt} \norm{v(t)}_{L^2}^2 = \left\langle \partial_tv(t),v(t) \right\rangle
\]
for almost every $t\in(0,T)$. Consequently, $\widetilde u\in C([0,T];L^2(\mathbb T^d))$. 

\medskip 

We now show that the weak solution is unique. Indeed, if $w$ is the difference of two solutions with the same initial datum and forcing, then
\[
\partial_tw-D\Delta w=0, \qquad w(0)=0.
\]
Testing by $w$ and using the Lions--Magenes identity above gives
\[
\frac12 \norm{w(t)}_{L^2}^2 + D \int_0^t \norm{\nabla w(s)}_{L^2}^2 \ds =0,
\]
and hence $w\equiv0$.

\medskip

Finally, testing the weak equation against each eigenfunction $e_m$ shows that
\[
\frac{\dd}{\dt} (\widetilde u(t),e_m)_{L^2} + D\lambda_m (\widetilde u(t),e_m)_{L^2} = - \int_{\mathbb T^d} F(t)\cdot\nabla e_m \dx.
\]
Solving this scalar equation yields the Fourier coefficients of Equation~\eqref{eq:linear_divergence_mild}. Therefore, $\widetilde u$ coincides with the mild solution $u$. Passing to the limit inferior in Equation~\eqref{eq:linear_divergence_galerkin_bound} gives Estimate~\eqref{eq:linear_divergence_energy_bound}, completing the proof.
\end{proof}

Next we prove the nonnegativity result.

\begin{proof}[Proof of Proposition~\ref{prop:bounded_drift_nonnegativity}]
Let
\[
u^-:=\max\{-u,0\}.
\]
Since $u\in L^2(0,T;H^1(\mathbb T^d))$, there holds
\[
u^-\in L^2(0,T;H^1(\mathbb T^d)),
\qquad
\nabla u^-=-\chi_{\{u<0\}}\nabla u,
\]
where $\chi_V$ is the indicator function acting on the set $V$. Under the assumed regularity of $u$, we may use $-u^-$ as a test function in Equation~\eqref{eq:bounded_drift_weak_form} to find that
\begin{align}\label{eq:bounded_drift_negative_part}
\frac12\frac{\dd}{\dt} \norm{u^-(t)}_{L^2(\mathbb T^d)}^2 + D\norm{\nabla u^-(t)}_{L^2(\mathbb T^d)}^2 = - \int_{\mathbb T^d} u^-(t,x)\mathbf b(t,x)\cdot\nabla u^-(t,x) \dx
\end{align}
for almost every $t\in(0,T)$.

\medskip

By H{\"o}lder's inequality and Young's inequality for products,
\begin{align*}
\left| \int_{\mathbb T^d} u^-\mathbf b\cdot\nabla u^- \dx \right| &\leq \norm{\mathbf b(t)}_{L^\infty} \norm{u^-(t)}_{L^2} \norm{\nabla u^-(t)}_{L^2} \\ &\leq \frac{D}{2} \norm{\nabla u^-(t)}_{L^2}^2= + \frac{1}{2D} \norm{\mathbf b(t)}_{L^\infty}^2 \norm{u^-(t)}_{L^2}^2.
\end{align*}
Consequently,
\begin{align*}
\frac{\dd}{\dt} \norm{u^-(t)}_{L^2}^2 + D\norm{\nabla u^-(t)}_{L^2}^2 \leq \frac{1}{D} \norm{\mathbf b(t)}_{L^\infty}^2 \norm{u^-(t)}_{L^2}^2.
\end{align*}
Since $u_0\geq0$, we have $\norm{u^-(0)}_{L^2}=0$.  Gronwall's inequality therefore yields $\norm{u^-(t)}_{L^2}^2=0$ for every $t\in[0,T]$. Hence $u^-=0$ almost everywhere, and the conclusion follows.
\end{proof}

\begin{proof}[Proof of Lemma~\ref{lemma:mass_dependent_nash}]
If $m=0$, then the nonnegativity of $u$ implies $u=0$ almost everywhere and both conclusions are immediate. We therefore assume $m>0$.

In the following, we write $L^p(\T^d)=L^p$ whenever there is no ambiguity. Recall the standard Nash inequality on the torus: there exists a constant $C>0$, depending only on $d$ and $\T^d$, such that every $f\in H^1(\T^d)\cap L^1(\T^d)$ satisfies
\begin{align}\label{eq:standard_torus_nash}
\norm{f}_{L^2} \leq C \left[ \norm{\grad f}_{L^2}^{\frac{d}{d+2}} \norm{f}_{L^1}^{\frac{2}{d+2}} + \norm{f}_{L^1}
\right].
\end{align}
Set
\[
f:=u^{p/2}, \qquad Y:=\norm{u}_{L^p}^p, \qquad G:=\norm{\grad u^{p/2}}_{L^2}.
\]
Then
\[
\norm{f}_{L^2}=Y^{1/2}, \qquad \norm{f}_{L^1} = \norm{u}_{L^{p/2}}^{p/2}.
\]
Since $p\geq2$, interpolation between $L^1(\T^d)$ and $L^p(\T^d)$ gives
\begin{align}\label{eq:interpolation_p_over_2}
\norm{u}_{L^{p/2}} \leq \norm{u}_{L^1}^{\frac1{p-1}} \norm{u}_{L^p}^{\frac{p-2}{p-1}} = m^{\frac1{p-1}} Y^{\frac{p-2}{p(p-1)}}.
\end{align}
Raising Relation~\eqref{eq:interpolation_p_over_2} to the power $p/2$ yields
\begin{align}\label{eq:f_L1_bound}
\norm{f}_{L^1} \leq m^{\frac{p}{2(p-1)}} Y^{\frac{p-2}{2(p-1)}}.
\end{align}
Substituting Estimate~\eqref{eq:f_L1_bound} into Estimate~\eqref{eq:standard_torus_nash}, we obtain
\begin{align}\label{eq:nash_after_interpolation}
Y^{1/2} \leq C \left[ G^{\frac{d}{d+2}} m^{\frac{p}{(p-1)(d+2)}} Y^{\frac{p-2}{(p-1)(d+2)}} + m^{\frac{p}{2(p-1)}} Y^{\frac{p-2}{2(p-1)}} \right].
\end{align}

When $p=2$, the powers of $Y$ on the right-hand side vanish, and Estimate~\eqref{eq:mass_dependent_nash_upper} follows directly from the standard Nash inequality. We therefore assume $p>2$.

For the first term on the right-hand side of Estimate~\eqref{eq:nash_after_interpolation}, define
\[
r := \frac{(p-1)(d+2)}{2(p-2)}. 
\]
Its conjugate exponent is
\[
r' = \frac{(p-1)(d+2)}{d(p-1)+2}.
\]
Since
\[
\frac{p-2}{(p-1)(d+2)}r = \frac12,
\]
Young's inequality gives, for every $\varepsilon>0$,
\begin{align}\label{eq:mixed_term_final}
C G^{\frac{d}{d+2}} m^{\frac{p}{(p-1)(d+2)}} Y^{\frac{p-2}{(p-1)(d+2)}} \leq \varepsilon Y^{1/2} + C_\varepsilon G^{\frac{d(p-1)}{d(p-1)+2}}.
\end{align}
For the second term, since $(p-2)/(p-1)<1$, another application of Young's inequality gives
\begin{align}\label{eq:lower_order_Y_absorption}
C m^{\frac{p}{2(p-1)}} Y^{\frac{p-2}{2(p-1)}} \leq \varepsilon Y^{1/2} + \widetilde C_\varepsilon.
\end{align}
Choosing $\varepsilon>0$ sufficiently small in Estimates~\eqref{eq:mixed_term_final} and~\eqref{eq:lower_order_Y_absorption}, and absorbing the corresponding terms into the left-hand side of Estimate~\eqref{eq:nash_after_interpolation}, gives
\[
Y^{1/2} \leq C \left( 1+ G^{\frac{d(p-1)}{d(p-1)+2}} \right).
\]
Squaring and adjusting the constant yields
\[
Y \leq C \left( 1+ G^{\frac{2d(p-1)}{d(p-1)+2}} \right),
\]
which proves Estimate~\eqref{eq:mass_dependent_nash_upper}.

\medskip

To obtain Estimate~\eqref{eq:mass_dependent_nash_damping}, set
\[
\mu := \frac{2d(p-1)}{d(p-1)+2}.
\]
so that Estimate~\eqref{eq:mass_dependent_nash_upper} gives $Y\leq C(1+G^\mu)$. Consequently,
\[
Y^{2/\mu} \leq C(1+G^2),
\]
and hence
\[
G^2 \geq cY^{2/\mu}-C.
\]
Since
\[
\frac2\mu = 1+\frac{2}{d(p-1)},
\]
Estimate~\eqref{eq:mass_dependent_nash_damping} follows.
\end{proof}

\subsection{Properties of \texorpdfstring{$Q_\delta (a)$}{}}
\label{app2}

We conclude with some key properties of the map $Q_\delta (a)$ introduced in Equation~\eqref{eq:scalar_relation_key} of subsection~\ref{sec:numerical_2}. We prove the following Lemma. 

\begin{lemma}\label{lem:bessel_properties}
For $\delta>0$, consider
\[
Q_\delta(a):=\frac{I_1(\delta a)}{\delta a I_0^\delta(a)},\qquad a>0
\]
as defined in Equation~\eqref{eq:scalar_relation_key} of the main text. Then
\[
\lim_{a\to0^+}Q_\delta(a)=\frac12,\qquad Q_\delta(a)\sim\frac{(2\pi)^{(\delta-1)/2}}{\delta^{3/2}}a^{(\delta-3)/2}\quad\text{as }a\to\infty.
\]
Moreover, the following hold:
\begin{enumerate}
\item If $\delta\in(0,2]$, then $Q_\delta$ is strictly decreasing.
\item If $\delta\in(2,3)$, then $Q_\delta$ possesses precisely one critical point, which is a strict global maximum.
\item If $\delta\geq3$, then $Q_\delta$ is strictly increasing.
\end{enumerate}
\end{lemma}

\begin{proof}
The asymptotic behaviour of $Q_\delta$ follows directly from the standard asymptotic expansions of the modified Bessel functions. In particular, as $z\to0^+$, we have
\[
I_0(z)=1+\frac{z^2}{4}+\mathcal{O}(z^4),\qquad I_1(z)=\frac{z}{2}+\frac{z^3}{16}+\mathcal{O}(z^5),
\]
while, as $z\to\infty$,
\[
I_n(z)\sim\frac{e^z}{\sqrt{2\pi z}}.
\]
Substitution into the definition of $Q_\delta$ yields the desired asymptotic relations.

To study the monotonicity of $Q_\delta$, we introduce the function $r(a):=I_1(a)/I_0(a)$. From the differential identities $I_0'=I_1$ and $I_1'=I_0-I_1/a$, we deduce that
\begin{align}\label{eq:bessel_ratio_ode}
    r'=1-r^2-\frac{r}{a}.
\end{align}
Moreover, $0<r<1$ and $r'>0$ for all $a>0$, the latter following from the strict log-convexity of $I_0$, which is an immediate consequence of the Cauchy--Schwarz inequality applied to its integral representation.
Now, setting $f_\delta(a):=I_1(\delta a)/(\delta a)$, the modified Bessel equation yields
\[
f_\delta''+\frac3a f_\delta'-\delta^2 f_\delta=0.
\]
Substituting $f_\delta=I_0^\delta Q_\delta$ into this equation and using Equation~\eqref{eq:bessel_ratio_ode}, we obtain
\[
Q_\delta''+\left(2\delta r+\frac3a\right)Q_\delta'=\delta Q_\delta\left[(\delta-3)(1-r^2)+2r'\right].
\]
Multiplying by the integrating factor $a^3I_0^{2\delta}$ and using~\eqref{eq:bessel_ratio_ode} once more, we arrive at the identity
\begin{align}\label{eq:bessel_monotonicity_identity}
    \left(a^3I_0^{2\delta}Q_\delta'\right)'=\delta a^3I_0^{2\delta}Q_\delta(1-r^2)\left(\delta-1-F\right),
\end{align}
where
\[
F(a):=\frac{2r(a)}{a(1-r^2(a))}.
\]
We claim that $F$ is strictly increasing, with $F(0^+)=1$ and $F(+\infty)=2$. The limits follow from the asymptotic expansions
\[
r(a)=\frac a2-\frac{a^3}{16}+\mathcal{O}(a^5)\quad\text{as }a\to0^+,\qquad r(a)=1-\frac1{2a}+\mathcal{O}(a^{-2})\quad\text{as }a\to\infty.
\]
Differentiating $F$ and employing~\eqref{eq:bessel_ratio_ode}, we find that
\[
F'=\frac{2}{a(1-r^2)}\left(1+r^2-F\right).
\]
Furthermore, near $a=0$, we have
\[
F(a)=1+\frac{a^2}{8}+\mathcal{O}(a^4),\qquad 1+r^2(a)=1+\frac{a^2}{4}+\mathcal{O}(a^4),
\]
and hence $F<1+r^2$ for sufficiently small $a>0$. If there were a first point $a_*>0$ at which equality holds, then $F'(a_*)=0$, whereas $(1+r^2)'(a_*)=2r(a_*)r'(a_*)>0$, contradicting the definition of $a_*$. Consequently, $F<1+r^2$ for all $a>0$, and therefore $F'>0$.
Finally, let $H_\delta(a):=a^3I_0^{2\delta}(a)Q_\delta'(a)$ and notice that $H_\delta(0^+)=0$. Since $F$ is strictly increasing from $1$ to $2$, we deduce from~\eqref{eq:bessel_monotonicity_identity} that $H_\delta'<0$ whenever $\delta\in(0,2]$, and $H_\delta'>0$ whenever $\delta\geq3$. This establishes assertions (i) and (iii).
When $\delta\in(2,3)$, there exists a unique $a_c>0$ such that $F(a_c)=\delta-1$. Consequently, $H_\delta'>0$ on $(0,a_c)$ and $H_\delta'<0$ on $(a_c,\infty)$. Since $H_\delta(0^+)=0$, it follows that $H_\delta$ possesses at most one positive zero. On the other hand, since $Q_\delta$ is initially increasing and $\lim_{a\to\infty}Q_\delta(a)=0$, its derivative must change sign. Thus, $H_\delta$ possesses precisely one positive zero, at which $Q_\delta'$ changes sign from positive to negative, establishing assertion (ii).
\end{proof}

\newpage

\bibliographystyle{plain}
\bibliography{references}

\end{document}